\documentclass[12pt]{amsart}
\usepackage[margin=1.2in]{geometry}
\usepackage{amsmath,amssymb,amsthm,mathtools}
\usepackage{graphicx}
\usepackage[dvipsnames]{xcolor}
\usepackage{booktabs}
\usepackage[colorlinks=true,linkcolor=blue!50!black,citecolor=blue!50!black,urlcolor=blue!50!black]{hyperref}
\usepackage{enumitem}

\newtheorem{theorem}{Theorem}[section]
\newtheorem{proposition}[theorem]{Proposition}
\newtheorem{lemma}[theorem]{Lemma}
\newtheorem{corollary}[theorem]{Corollary}
\theoremstyle{definition}

\newtheorem{assumption}[theorem]{Assumption}

\theoremstyle{remark}
\newtheorem{remark}[theorem]{Remark}

\newcommand{\R}{\mathbb{R}}
\newcommand{\Z}{\mathbb{Z}}
\newcommand{\N}{\mathbb{N}}

\newcommand{\I}{\mathcal{I}}
\newcommand{\src}[1]{\textcolor{gray}{[source: #1]}}
\title[SWIMLS collocation for boundary value problems]{Collocation with singular-weight moving
least squares for boundary value problems: parity, stability and resonances}
\author{David Figueiras-Garcia}
\address{Independent researcher, Seattle, Washington, USA}
\email{d.figueiras.garcia@gmail.com}
\date{Draft of \today}

\begin{document}

\begin{abstract}
We use singular-weight interpolating moving least squares (SWIMLS) with Hermite--Birkhoff data
(arXiv:2612.08061) as the trial space of a collocation method for second-order boundary value problems.
The unknowns are nodal values and first derivatives; an optional ``embedded'' variant stores the
second derivative given by the equation, so that the equation holds exactly at every node. With
compactly supported weights and two collocation points per interval the system is square and banded,
with no quadrature or mesh. Under a stability hypothesis that we reduce to unit-grid
conditions and a condition at each end, we prove that the nodal error is $-h^{m-1}\beta v+O(h^m)$
with an explicit constant $\beta$ that vanishes for even degree $m$ and symmetric collocation
points, so symmetric points give $O(h^{2\lfloor m/2\rfloor})$. We give a counting condition for the support at
the ends that, where it binds, predicts the smallest working support in our tests, and prove
locality and stability: on the infinite grid for constant coefficients through a Fourier criterion,
and on a finite interval through an exact factorization into two half-line problems, which exposes a
winding-number obstruction that no square end treatment can remove. At grid-scale boundary layers,
Gauss points have no symbol singularity at $\theta=0,\pi$ for any $\omega>0$ with our supports. In
the experiments the method reaches the round-off floor with few unknowns: on a disk, degree $6$
reaches an error of $10^{-10}$ $9$ to $17$ times faster than cubic finite elements with $54$ to
$120$ times fewer unknowns, and up to about twice as slow as quartic elements (higher-order and
$p$-version elements are faster on this smooth problem); the construction extends to three
dimensions with high observed rates; in our tests strong-form Galerkin on the same trial space does not
pay for its quadrature, and one deferred-correction step gains an order.
\end{abstract}

\maketitle

\section{Introduction}\label{sec:intro}
Meshfree collocation methods discretize a differential equation in strong form at scattered
points, with no mesh and no quadrature: Kansa's unsymmetric radial basis function (RBF)
collocation \cite{Kansa1990}, its symmetric Hermite--Birkhoff counterpart
\cite{Fasshauer1997}, local RBF finite differences \cite{FornbergFlyer2015}, and moving
least squares (MLS) collocation as in the finite point method \cite{Onate1996}; generalized MLS
approximates derivatives directly from nodal values \cite{MirzaeiSchabackDehghan2012}. Compact MLS
stencils aim at high order on small neighbourhoods \cite{TraskMaxeyHu2016}, as do compact
(Mehrstellenverfahren-type) RBF finite difference formulas on scattered nodes
\cite{WrightFornberg2006}; the embedded variant below pursues the same goal through the nodal data
of an interpolating trial space. Moving least squares fits with derivative degrees of freedom
at the nodes appear in a meshless method for thin beams \cite{AtluriChoKim1999} and, with
singular weights, in Hermite-type MLS approximation \cite{KomargodskiLevin2006}, from which the
interpolation theory of \cite{paper1} starts.
Their analysis is usually about
consistency; stability, and with it the treatment of boundaries, is either assumed, obtained
by oversampling \cite{Schaback2007,LingSchaback2008} or by solving an overdetermined collocation
system by least squares \cite{HuChenHu2011}, or left to experiment. On a uniform grid with compact support our scheme is a banded Hermite (compact)
difference scheme for $(y,y')$, a relative of Collatz's Hermitian methods \cite{Collatz1960} and of compact difference schemes
\cite{Lele1992};
its stability analysis through end conditions and roots of the characteristic equation is in
the spirit of Kreiss's theory for difference approximations of boundary value problems
\cite{Kreiss1972}. Mesh-based
collocation is the opposite case: orthogonal spline collocation with $C^1$ piecewise
polynomials is the subject of a classical convergence theory, including superconvergence at the
nodes \cite{deBoorSwartz,DouglasDupont1974,BialeckiFairweather2001,AscherMattheijRussell1995}.

This paper puts a meshfree trial space with Hermite data under a theory of that second kind, in
one dimension on uniform grids.
The trial space is the singular-weight interpolating MLS approximant of
\cite{paper1}: with weights $|x-x_i|^{-\alpha}$ times a compactly supported bump, it
interpolates Hermite--Birkhoff data at the nodes and reproduces polynomials of degree $m$. Its
unknowns are those of Hermite spline collocation, the nodal values $y_i$ and derivatives
$y'_i$; in the \emph{embedded} variant the approximant also interpolates the second derivative
that the equation defines at each node, at no cost in unknowns. With two collocation points
per interval the system is square and banded, with $6$--$16$ non-zero entries per row in 1-D.

\paragraph{Contributions.}
\begin{enumerate}[label=(\arabic*)]
\item A collocation method on the SWIMLS Hermite--Birkhoff trial space, in two variants
  (Hermite data; data plus the equation-defined second derivative), with compactly supported
  weights and a counting condition at the ends that, where it binds, predicts the smallest
  working support exactly (Sections~\ref{sec:scheme} and~\ref{sec:A1A2}).
\item The parity theorem: under Assumptions~\ref{ass:local}--\ref{ass:det} the nodal error is
  $-h^{m-1}\beta v+O(h^m)$, with $\beta=0$ for even $m$ at symmetric points; so any symmetric pair,
  not only Gauss points, gives error $O(h^{2\lfloor m/2\rfloor})$, while asymmetric points leave the
  $h^{m-1}$ term in general, also for even $m$ (Section~\ref{sec:parity}).
\item Locality (exact finite range) and stability on the infinite grid for constant coefficients
  through a Fourier criterion (Section~\ref{sec:A1A2}).
\item For symmetric collocation points, winding number zero when the symbol is invertible
  ((S1)--(S2)), and equivalent half-line problems at the two ends when the end rules are mirror
  images (Proposition~\ref{prop:symmetric}).
\item Stability on a finite interval: an exact factorization $A=\operatorname{diag}(I,B')D$
  that removes the double zero of the symbol, Silbermann's criterion for the banded
  remainder, an index obstruction that no square closure removes, and the role of
  least-squares closures (Section~\ref{sec:finite}).
\item Interior resonances at grid-scale layers ($\theta=0,\pi$), reduced for symmetric points to
  scalar functions of one point, with the unsafe points for the supports used here
  (Section~\ref{sec:resonance}).
\item Practical rules (Section~\ref{sec:rules}) and experiments (Section~\ref{sec:numerics}):
  orders and floors, layers, closures and meshes in 1-D; a comparison with Galerkin
  discretizations on the same trial space; Poisson problems on a square and a disk against
  finite differences and finite elements of degree $2$--$8$ and the $p$-version; Poisson
  problems on a cube and a ball.
\end{enumerate}

\paragraph{Related work.} The interpolation side (exactness for Hermite--Birkhoff data, the
role of the singular weight, the literature on interpolating and generalized MLS) is in
\cite{paper1}; see also \cite{LancasterSalkauskas1981,Levin1998,MirzaeiSchabackDehghan2012}. Galerkin
methods on MLS spaces need quadrature \cite{BelytschkoLuGu1994,AtluriZhu1998}, whose integration cells
should respect the supports of the shape functions \cite{DolbowBelytschko1999}; according to
\cite{ChenHillmanRuter2013}, Gauss and nodal integration are not variationally consistent, and the
variationally consistent integration introduced there restores consistency. Our comparison asks whether that effort pays on the SWIMLS space.
Meshfree collocation for boundary value problems with
singular-weight interpolating MLS goes back to \cite{Netuzhylov2006}, where the interpolation
property enforces Dirichlet conditions and convergence is studied on a model problem; see also
\cite{Netuzhylov2008} on enforcing boundary conditions with interpolating MLS. The full account
\cite{NetuzhylovThesis} uses compactly supported singular weights $\|x-x_i\|^{-\alpha}$ with nodal
values as data, collocates the equations in strong form at the nodes, imposes Neumann conditions by
collocating the normal derivative of the approximant, reduces second-order ordinary differential
equations to first-order systems, studies convergence numerically, and treats the ends by enlarging
the support near the boundary or by adding points outside the domain. Our scheme differs in its
Hermite--Birkhoff nodal data (nodal derivatives that the approximant itself reproduces) and in its
analysis of the order, of the support needed at the ends and of stability. Difference operators
derived from interpolating MLS with singular weights at the nodes of a grid are studied in
\cite{Sonar2005,NetuzhylovSonarYomsatieankul2007}; the second paper reports that one-sided weights at
the boundary make the local systems very ill conditioned, with large errors near the boundary,
cures this with ghost points outside the domain, and solves a Laplace problem on the unit square
with these operators.
The closest construction with the same nodal data is the Shepard--Taylor operator, which
blends one Taylor polynomial per node with a normalized singular weight
\cite{Farwig1986,DellAccioDiTommasoSurvey}, and, with compact supports and general local
spaces, the partition of unity method \cite{BabuskaMelenk1997}. There each node supplies its own
polynomial, so the order is set by the jet carried at the node; in SWIMLS one polynomial is fitted
to the data of all nodes in the support, so Hermite data already give degree $m$.
Section~\ref{sec:shepard} quantifies the difference for collocation. Multinode Shepard
operators, which blend local interpolating polynomials on small stencils of nodes, have also
been used as collocation methods for elliptic problems in two dimensions
\cite{DellAccioDiTommasoFrancomano2024}.
Boundary closures of difference schemes are classically analysed by normal modes
\cite{GKS1972}, and the asymptotic spectra of the quasi-Toeplitz matrices that boundary conditions produce
are studied in \cite{BeamWarming1993}; our finite-interval analysis is the block Toeplitz counterpart for a
collocation matrix, after a factorization specific to Hermite data
\cite{Silbermann1981,BoettcherSilbermann1999,GohbergFeldman1974}.

\section{SWIMLS and the collocation scheme}\label{sec:scheme}

\paragraph{Problem.} We consider
\begin{equation}\label{eq:bvp}
  Ly := p\,y'' + q\,y' + r\,y = f \ \text{on } [a,b],\qquad
  \alpha_1 y(a) + \beta_1 y'(a) = \gamma_1,\quad \alpha_2 y(b)+\beta_2 y'(b)=\gamma_2,
\end{equation}
with smooth coefficients, $p\neq0$ (the coefficient $q$ appears only as $q(x)$; in subscripts
$q$ is a derivative order), and assume that \eqref{eq:bvp} is uniquely solvable with a
smooth solution ($y\in C^{m+3}$ suffices below). Without loss of generality $a=0$.

\paragraph{SWIMLS with Hermite data.} We recall the interpolant of \cite{paper1} in the form
used here. Nodes $x_j$ carry data $d_{j,q}$, $q\in D$, meant as $y^{(q)}(x_j)$. At a point $x$
a polynomial $P\in\Pi_m$ (degree $\le m$) is fitted by weighted least squares to all data,
\[
  P_x=\operatorname*{arg\,min}_{P\in\Pi_m}\sum_j w(x-x_j)\sum_{q\in D}\delta^{2q}
  \bigl(P^{(q)}(x_j)-d_{j,q}\bigr)^2,\qquad
  w(t)=|t|^{-\alpha}\,\varpi(t/\delta),
\]
with $\varpi(t)=\exp\bigl(1-1/(1-t^2)\bigr)$ for $|t|<1$ and $\varpi(t)=0$ for $|t|\ge1$,
$\alpha\in2\N$, $\delta=ch$, and $P_x(x)$ is the value at $x$. The factors $\delta^{2q}$ make
the fit invariant under the scaling $x\mapsto x/h$, as in \cite{paper1}; the implementation
fits in the scaled basis $((t-x)/\delta)^e$ with the data $\delta^qd_{j,q}$, which is the same
thing. The bump $\varpi$ is $C^\infty$
with compact support, so a node enters only the fits within distance $\delta$; the support
size $c$ is discussed in Sections~\ref{sec:A1A2} and~\ref{sec:rules}. The Gaussian-damped
weight $|t|^{-\alpha}e^{-(t/\delta)^2}$ of earlier experiments is the comparison
(Remark~\ref{rem:gaussweight}). This defines a linear map
$\I_hd(x)=\sum_{j,q}\phi_{j,q}(x)\,d_{j,q}$. The singularity of the weight makes $\I_h$
interpolating: by the exactness rule of \cite{paper1}, in one dimension a node carrying the
complete Hermite data $\{0,\dots,k\}$ has all its data reproduced when $\alpha>k$. $\I_h$
reproduces polynomials of degree $\le m$ and is $C^\infty$ where the local fits are
unisolvent. We use the exact derivatives of
$\I_hd$, not the ``diffuse'' derivatives of the local fit; they are computed stably in projector
form (\cite{paper1}; implementation \texttt{hbmls.SWIMLS1D}). There are two variants:
\begin{itemize}
\item \emph{Hermite}: $D=\{0,1\}$, $\alpha=2$; the unknowns are $y_j$ and $y'_j$.
\item \emph{Embedded}: $D=\{0,1,2\}$, $\alpha=4$, with the second derivative defined by the
  equation,
  \begin{equation}\label{eq:embedded}
    d_{j,2} = \bigl(f(x_j) - q(x_j)\,y'_j - r(x_j)\,y_j\bigr)/p(x_j).
  \end{equation}
  The unknowns are still $y_j$ and $y'_j$, and the approximant satisfies the differential
  equation exactly at every node. Because of the term $f/p$ the map from the nodal unknowns to the
  approximant is affine. We write $\I_h^0$ for its linear part, with the slot
  $-(qy'_j+ry_j)/p(x_j)$, so that the approximant is $\I_h^0Z+\I_h(0,0,(f/p)(x_j))$; differences
  of nodal vectors (Lemma~\ref{lem:patterns}, Theorem~\ref{thm:parity}) are reconstructed with
  $\I_h^0$. For the Hermite variant $\I_h^0=\I_h$.
\end{itemize}

\paragraph{Notation relative to \cite{paper1}.} There the fit is written as
$J_x(p)=\sum_iw_i(x)\sum_s(\lambda_{i,s}(p)-y_{i,s})^2$ over $p\in\Pi_m$, with weights
$w_i=\rho_i|x-x_i|^{-\alpha}$ and functionals $\lambda_{i,s}=q_{i,s}(D)|_{x_i}$ given by symbols
$q_{i,s}$. Here $m$, $\alpha$ and $\delta$ have the same meaning, $\rho_i$ is the bump
$\varpi(\cdot/\delta)$, and in one dimension the symbols are $\xi^q$, so $\lambda_{j,q}$ is
the derivative of order $q\in D$ at $x_j$, with datum $d_{j,q}=y_{j,s}$ and the scaling factor
$\delta^{2q}$ absorbed in the row weight. The letter $q$ is therefore a derivative order here and a
symbol there; the operator $\Theta$ and the degree variable $\mu$ of the proofs in \cite{paper1} do not occur
in this paper.

\paragraph{Collocation.} Let $x_i=ih$, $i=0,\dots,N$, $h=(b-a)/N$ (so $n=N+1$ nodes; tables
and figures are indexed by $n$), and choose two points per
interval, $\xi_{i,k}=x_i+s_kh$ with $0<s_1<s_2<1$, the same in every interval unless stated
otherwise. The unknowns are $Z=(y_i,y'_i)_{i=0}^N$, $2N+2$ in all. The equations are the two
boundary conditions, imposed exactly on $(y_0,y'_0)$ and $(y_N,y'_N)$, and the $2N$
collocation equations
\begin{equation}\label{eq:colloc}
  L(\I_hZ)(\xi_{i,k}) = f(\xi_{i,k}),\qquad i=0,\dots,N-1,\ k=1,2,
\end{equation}
where for the embedded variant $\I_hZ$ includes the slot \eqref{eq:embedded}. We write
$A_hZ^h=F_h$ for this square system and $Z^*=(y(x_i),y'(x_i))_i$ for the exact nodal data.
With more than two points per interval (Section~\ref{sec:rules}), \eqref{eq:colloc} is solved
by least squares with the boundary rows as constraints. No quadrature and no mesh are involved:
the only geometric input is the set of nodes and collocation points.

\begin{remark}[Grid units]\label{rem:gridunits}
For the analysis we multiply the collocation rows by $h^2/p$ and use $b_j=hy'_j$ as the
second unknown at each node. In these units the entries of the collocation rows are $O(1)$, and
the model operator $y''+\lambda y$ appears with $\lambda=rh^2/p$.
\end{remark}

\section{The parity theorem}\label{sec:parity}

\subsection{The unit grid}
Let $\I$ be SWIMLS on the infinite grid $\Z$ with $\delta=c$ (same $m$, $\alpha$, $D$), and
$\Phi_q(s)$, $q\in D$, the shape functions of node $0$; node $j$ has shape functions
$\Phi_q(s-j)$.

\begin{lemma}[Scaling and translation]\label{lem:scaling}
On the infinite grid $h\Z$ with $\delta=ch$, $\phi_{j,q}(x)=h^q\,\Phi_q(x/h-j)$.
\end{lemma}
\begin{proof}
The change of variables $x=hs$ multiplies every weight by $h^{-\alpha}$, which does not change
the weighted least-squares solution, and turns a datum of order $q$ into $h^q$ times a datum
of order $q$ on the unit grid. A shift by one node maps the grid to itself.
\end{proof}

\begin{lemma}[Reflection]\label{lem:reflection}
Let $\sigma\in\frac12\Z$ and $(R_\sigma g)(s)=g(2\sigma-s)$. Then $\I R_\sigma=R_\sigma\I$,
where $R_\sigma$ acts on data by $(R_\sigma d)_{j,q}=(-1)^qd_{2\sigma-j,q}$.
\end{lemma}
\begin{proof}
$s\mapsto2\sigma-s$ maps $\Z$ onto itself. The weights are even, $\Pi_m$ is invariant, and a
datum of order $q$ changes sign by $(-1)^q$, as the derivative of a reflected function does.
Hence the least-squares functional at $2\sigma-s$ for the data $d$ equals the one at $s$ for
$R_\sigma d$, term by term, and so do the evaluated minimisers.
\end{proof}

We use three reference functions on the unit grid: the \emph{leading error kernel}
\[
  \kappa(s)=\bigl[\I\bigl((\cdot-s)^{m+1}\bigr)\bigr]''(s),\qquad s\notin\Z,
\]
where $\I$ acts on the exact data of the polynomial; the \emph{odd pattern} $O(s)=\psi_1''(s)$,
where $\psi_1=\I(\text{values }0,\text{ slopes }1)$; and the \emph{even pattern}, $E\equiv1$ for
the Hermite variant and $E(s)=1-\psi_2''(s)$,
$\psi_2=\I(\text{values }0,\text{ slopes }0,\text{ second derivatives }1)$, for the embedded
variant.

\begin{lemma}[Periodicity and parity]\label{lem:parity}
$\kappa$, $O$ and $E$ are $1$-periodic, and
\[
  \kappa(1-s)=(-1)^{m+1}\kappa(s),\qquad O(1-s)=-O(s),\qquad E(1-s)=E(s).
\]
\end{lemma}
\begin{proof}
Periodicity follows from Lemma~\ref{lem:scaling} with $h=1$ ($\kappa$ uses the polynomial
centred at $s$, which moves with $s$). For the parities apply Lemma~\ref{lem:reflection}
with $\sigma=\frac12$. Since $R_{1/2}(\cdot-(1-s))^{m+1}=(-1)^{m+1}(\cdot-s)^{m+1}$, we get
$\I((\cdot-s)^{m+1})(t)=(-1)^{m+1}\I((\cdot-(1-s))^{m+1})(1-t)$; two derivatives in $t$ give
the factor $(-1)^2$, and we set $t=s$. The data of $\psi_1$ are mapped to minus themselves, so
$\psi_1$ and $\psi_1''$ are odd about $\frac12$; the data of $\psi_2$ are mapped to themselves.
\end{proof}

\subsection{Assumptions}

\begin{assumption}[Locality]\label{ass:local}
The unit-grid local problems are uniformly solvable, and the shape functions and their first
two derivatives decay exponentially: $|\Phi_q^{(r)}(s)|\le Ce^{-\gamma|s|}$, $r\le2$,
uniformly for $s$ in a neighbourhood of the collocation points modulo $1$. On the finite grid
the shape functions coincide with those of the infinite grid up to
$Ce^{-\gamma\,\mathrm{dist}(x,\{a,b\})/h}$, in the same scaled sense.
\end{assumption}

\begin{assumption}[Discrete stability]\label{ass:stab}
The entries of $A_h^{-1}$ that map collocation residuals to nodal unknowns ($y_i$ and $y'_i$)
are $O(h)$, and those that map boundary residuals are $O(1)$, uniformly in $h$.
\end{assumption}

\begin{assumption}[Unisolvent patterns]\label{ass:det}
$d_0:=E(s_1)O(s_2)-E(s_2)O(s_1)\neq0$.
\end{assumption}

Assumption~\ref{ass:stab} is the discrete counterpart of a bounded Green's function: a residual
at one collocation point acts as a source of strength $h$. It is the stability that any
convergence statement needs, including the generic order $m-1$. Section~\ref{sec:A1A2} proves
Assumption~\ref{ass:local} for the weights used here and Assumption~\ref{ass:stab} on the
infinite grid; Section~\ref{sec:finite} gives a criterion on a finite interval.
Assumption~\ref{ass:det} concerns the unit grid only and is checked numerically
(through $\det b(0)=d_0$, Section~\ref{sec:finite}, \src{E8, E19}).

\subsection{Two correction patterns}
Let $g:=p\,y^{(m+1)}/(m+1)!$.

\begin{lemma}[Error expansion]\label{lem:expansion}
Let $e=\I_hy-y$, the interpolation error with exact data. Under Assumption~\ref{ass:local},
at collocation points $\xi$,
\[
  (Le)(\xi)=h^{m-1}g(\xi)\,\kappa(\xi/h)+O(h^m)
  +O\bigl(h^{m-1}e^{-\gamma\,\mathrm{dist}(\xi,\{a,b\})/h}\bigr).
\]
\end{lemma}
\begin{proof}
Expand $y(t)=\sum_{k\le m+1}y^{(k)}(\xi)(t-\xi)^k/k!+\rho(t)$ with
$|\rho^{(q)}(t)|\le C|t-\xi|^{m+2-q}$. The terms $k\le m$ are reproduced. By
Lemma~\ref{lem:scaling} the term $k=m+1$ contributes exactly
$h^{m-1}y^{(m+1)}(\xi)\kappa(\xi/h)/(m+1)!$ to $e''(\xi)$, $O(h^m)$ to $e'(\xi)$ and
$O(h^{m+1})$ to $e(\xi)$. The remainder contributes at most
$\sum_{j,q}|\phi_{j,q}''(\xi)|\,|\rho^{(q)}(x_j)|\le C\sum_jh^{q-2}e^{-\gamma|\xi/h-j|}h^{m+2-q}
(1+|\xi/h-j|)^{m+2}=O(h^m)$. Multiply by $p$ and add $qe'+re=O(h^m)$; near the ends use the
second part of Assumption~\ref{ass:local}.
\end{proof}

\begin{lemma}[Patterns]\label{lem:patterns}
Let $G$ and $v$ be smooth and independent of $h$, and let $\I_h$ stand for the linear part $\I_h^0$
of Section~\ref{sec:scheme} (the same for the Hermite variant).
\begin{enumerate}[label=(\roman*)]
\item For the nodal data $W=h^{m-1}(v(x_j),v'(x_j))_j$,
  \[L(\I_hW)(\xi)=h^{m-1}(Lv)(\xi)\,E(\xi/h)+O(h^m).\]
\item For the nodal data $\Delta$ with values $0$ and slopes $h^mG(x_j)$,
  \[L(\I_h\Delta)(\xi)=h^{m-1}p(\xi)G(\xi)\,O(\xi/h)+O(h^m).\]
\end{enumerate}
Within $\lceil c\rceil$ intervals of each end the patterns are those of the end
configurations, which adds in both parts a term $O(h^{m-1})$ supported there.
\end{lemma}
\begin{proof}
(i) For the Hermite variant $\I_hW$ interpolates $h^{m-1}v$, so
$L(\I_hW)=h^{m-1}Lv+O(h^m)$ (by polynomial reproduction $(\I_hv-v)''=O(h)$ for $v\in C^3$, which holds
when $y\in C^{m+3}$), and $E\equiv1$. For the embedded variant the slot
\eqref{eq:embedded} of $W$ is $h^{m-1}(v''-Lv/p)(x_j)$, so
$\I_hW=h^{m-1}\I_hv-h^{m-1}\sum_j\phi_{j,2}(Lv/p)(x_j)$. Since $\phi_{j,2}=h^2\Phi_2(\cdot/h-j)$,
expanding $(Lv/p)(x_j)$ about $x$ and using the decay of $\Phi_2''$ shows that the second
derivative of the last sum is $h^{m-1}(Lv/p)(x)\psi_2''(x/h)+O(h^m)$. Multiplying by $p$ gives
$h^{m-1}Lv\,(1-\psi_2'')+O(h^m)$.
(ii) Similarly, away from the ends, $\bigl[\sum_j\phi_{j,1}h^mG(x_j)\bigr]''(x)=h^{m-1}G(x)\psi_1''(x/h)+O(h^m)$,
while values and first derivatives are $O(h^m)$. For the embedded variant the slope offset also
changes the slot by $-qh^mG/p$, which contributes $O(h^m)$ since $\phi_{j,2}''=O(1)$.
\end{proof}

\subsection{The theorem}

\begin{theorem}[Parity theorem]\label{thm:parity}
Under Assumptions~\ref{ass:local}--\ref{ass:det}, let $(\beta,\zeta)$ solve
\begin{equation}\label{eq:beta}
  \kappa(s_k)=\beta\,E(s_k)+\zeta\,O(s_k),\qquad k=1,2,
\end{equation}
and let $v$ solve $Lv=g$ with homogeneous boundary conditions. Then, uniformly in $i$,
\[
  y^h_i-y(x_i)=-h^{m-1}\beta\,v(x_i)+O(h^m),\qquad
  (y')^h_i-y'(x_i)=-h^{m-1}\beta\,v'(x_i)+O(h^m),
\]
and $\I_hZ^h-y=-h^{m-1}\beta\,v+O(h^m)$ uniformly on $[a,b]$, where near the end nodes $\I_h$ is
the locally enlarged evaluation of Section~\ref{sec:A1A2} whenever $|D|\lceil c\rceil<m+1$.
\end{theorem}
\begin{proof}
Let $\tilde Z=Z^*-W-\Delta$, with $W$ as in Lemma~\ref{lem:patterns}(i) for the function
$\beta v$ and $\Delta$ as in (ii) with $G=\zeta\,g/p$. At a collocation point, by
Lemmas~\ref{lem:expansion} and~\ref{lem:patterns},
\begin{align*}
  L(\I_h\tilde Z)(\xi)-f(\xi)&=(Le)(\xi)-L(\I_hW)(\xi)-L(\I_h\Delta)(\xi)\\
  &=h^{m-1}g(\xi)\bigl[\kappa-\beta E-\zeta O\bigr](\xi/h)+O(h^m),
\end{align*}
and the bracket vanishes by \eqref{eq:beta} because $\xi/h\equiv s_k\pmod1$; near the ends
there is in addition the exponentially localized term of Lemma~\ref{lem:expansion} and the
end term of Lemma~\ref{lem:patterns}, both $O(h^{m-1})$ and supported in $O(1)$ intervals. In the
boundary rows, $Z^*$ satisfies the exact conditions, $W$ the homogeneous ones, and $\Delta$
changes them by $O(h^m)$. Hence $A_h(\tilde Z-Z^h)=\tau$ with
$|\tau_\xi|\le Ch^m+Ch^{m-1}e^{-\gamma\,\mathrm{dist}(\xi)/h}$ in the collocation rows and
$O(h^m)$ in the boundary rows. By Assumption~\ref{ass:stab},
\[
  |\tilde Z-Z^h|\le Ch\sum_\xi|\tau_\xi|+Ch^m
  \le Ch\Bigl(2N h^m+2\sum_{d\ge0}h^{m-1}e^{-\gamma d}\Bigr)+Ch^m=O(h^m).
\]
Since $\Delta=O(h^m)$, $Z^h-Z^*=-W+O(h^m)$. For the global statement write
$\I_hZ^h-y=\I_h^0(Z^h-Z^*)+e$ (the term $f/p$ of the embedded slot cancels in the difference) and use $e=O(h^{m+1})$, the boundedness of $\I_h$ in the scaled
norm $\max(|d_{j,0}|,h|d_{j,1}|,h^2|d_{j,2}|)$ (Assumption~\ref{ass:local} and
Lemma~\ref{lem:bounded}, for the enlarged evaluation near the ends where needed) and
$\I_hW=h^{m-1}\beta v+O(h^{m+1})$.
\end{proof}

\begin{corollary}[Parity rule]\label{cor:parity}
If the collocation points are symmetric, $s_2=1-s_1$, and $m$ is even, then $\beta=0$ and the
nodal and global errors are $O(h^m)$. Otherwise the error is $-h^{m-1}\beta v+O(h^m)$, of exact
order $m-1$ whenever $\beta v\not\equiv0$.
\end{corollary}
\begin{proof}
For even $m$, $\kappa$ is odd about $\frac12$ (Lemma~\ref{lem:parity}), so
$(\kappa(s_1),\kappa(s_2))=\kappa(s_1)(1,-1)$, while $(E(s_1),E(s_2))=E(s_1)(1,1)$ and
$(O(s_1),O(s_2))=O(s_1)(1,-1)$. By Assumption~\ref{ass:det},
$d_0=-2E(s_1)O(s_1)\neq0$, so $O(s_1)\ne0$ and \eqref{eq:beta} has the unique solution
$\beta=0$, $\zeta=\kappa(s_1)/O(s_1)$.
\end{proof}

\begin{remark}[Not Gauss-point superconvergence]
For orthogonal spline collocation the extra order at the nodes is tied to collocation at Gauss
points \cite{deBoorSwartz}. The same pattern of orders as here, $p$ for even and $p-1$ for odd
spline degree $p$, is reported, in $L^2$, for isogeometric collocation at Greville points
\cite{MontardiniSangalliTamellini2017}, a method introduced in \cite{AuricchioEtAl2010}. Here it comes from the reflection symmetry of
the SWIMLS error kernel and holds for \emph{every} symmetric pair, subject to
Assumption~\ref{ass:det}. Even for even $m$ the gain needs both the oddness of $\kappa$ and the
odd pattern $O$: the slope offset $\Delta$ absorbs the odd residual. The proof also gives the
generic order $m-1$ with its constant $\beta$, which matches the measured errors
(Section~\ref{sec:numerics}).
\end{remark}

\begin{remark}[Non-uniform grids]\label{rem:nonuniform}
On a smoothly graded grid the configuration around each interval is symmetric up to $O(h)$,
and the even-$m$ gain persists (spacing ratios up to $9$ in our experiments; fitted orders
$3.9$--$4.3$ for $m=4,5$ and $6.0$--$6.2$ for $m=6$, with the exception below). On randomly
jittered nodes $\beta_i$ is no longer zero, yet even $m$ keeps an order close to $m$ on
average. A heuristic explanation: to first order in the
node displacements $\varepsilon_k$, $\beta_i\approx\sum_ka_k\varepsilon_{i+k}$, and translation
invariance gives $\sum_ka_k=0$. So $\beta_i$ is a discrete derivative of the displacement
field, and its contribution $h\sum_i\beta_iG(x,x_i)$ to the error telescopes (we verified
$\sum_ka_k=0$ numerically, \src{E15}; a proof along these lines is not written out). With the
supports of Table~\ref{tab:support}, jitter of $\pm0.3h$ costs a constant factor (median $3$--$21$
over eight node sets, at most $76$), with median fitted orders $3.5$--$4.1$ for $m=4,5$ and
$5.5$ for $m=6$; small
compact supports are more sensitive to irregular nodes than the Gaussian weight (median factor
$1$--$14$, against a Gaussian at $c=2$ whose rows are several times wider, Remark~\ref{rem:gaussweight}, so not at equal cost; \src{E15 with \texttt{SWIMLS\_WEIGHT=gauss}}). The smallest support of the table, $c=1.25$ for the embedded variant with $m=4$,
loses its order on graded meshes (fitted order $2.6$); $c=1.5$ restores it (order $4.0$--$4.1$,
\src{E24}).
\end{remark}

\begin{remark}[More points per interval]\label{rem:lsparity}
With more than two points per interval and least squares, \eqref{eq:beta} becomes an
overdetermined fit of $\kappa(s_k)$ by $E$ and $O$, and for symmetric point sets and even $m$
the fit again has $\beta=0$. A proof needs a least-squares version of
Assumption~\ref{ass:stab}. Experiments with four Gauss points agree with this picture (order
$5.2$--$6.7$ for $m=6$ on the Robin problem before the floor, both variants, \src{E4}). Oversampling an asymmetric pair with a third point
does not give a symmetric set, and with the bump weight it does not restore the even-$m$ order
(Section~\ref{sec:modes}). The least-squares version of the theorem is open.
\end{remark}

\begin{remark}[Deferred correction, heuristic]\label{rem:defcorr}
Deferred correction goes back to \cite{Pereyra1967}; for a general framework of its accuracy results
see \cite{Skeel1982}. Because the leading term is explicit, one correction step can raise the order; this is an
observation on the tests below, not a proved result. Solve for $y_h$,
estimate $y^{(m+1)}$ at the nodes from the computed $y_i,y'_i$ (a local least-squares fit of
degree $m+3$ to $y_i$ and $y'_i$ on the nearest $2\lfloor(m+3)/2\rfloor+5$ nodes, eleven for $m=3$, the stencil shifted inward at the
ends, differentiated $m+1$ times),
solve $Lv_h=p\,y^{(m+1)}/(m+1)!$ with homogeneous boundary conditions and the same matrix, and
set $y_c=y_h+h^{m-1}\beta v_h$. On the Robin problem this turns order $2$ into $3$ (Hermite $m=3$,
Gauss points) or more ($(\frac13,\frac23)$, and embedded $m=3$ at Gauss points: pre-asymptotic
orders up to $5.8$, falling to $4.2$ and $3.4$ on the finest grids), order $4$
into $5$ ($m=5$, Gauss points), and order $m-1$ into $m$ at the asymmetric points $(0.15,0.55)$
for $m=4,6$; at $n=129$ the corrected error is $7$--$10^5$ times smaller ($7$--$560$ where the
order rises by one), at the cost of one extra right-hand side. \src{E25} The estimate of
$y^{(m+1)}$ amplifies any non-smooth part of the $O(h^m)$ remainder by $h^{-(m+1)}$, so the gain
relies on a smooth expansion of the error beyond the leading term, which we have not proved.
\end{remark}

\section{Locality and stability on the infinite grid}\label{sec:A1A2}

\subsection{Locality}
Work on a unit grid $J$, either $J=\Z$, $J=\{0,1,\dots\}$ or $J=\{0,\dots,N\}$ with $N\ge m$,
with $\delta=c$, data orders $D=\{0,\dots,k\}$ ($k=1$ Hermite, $k=2$ embedded) and $\alpha$ even.
The weight is the compactly supported bump
\[
  W_j(s)=|s-j|^{-\alpha}\,\varpi\bigl((s-j)/c\bigr)
\]
so node $j$ enters the local problem at $s$ only if $|j-s|<c$. For an evaluation point $s$ use
the basis $p_e(t)=((t-s)/c)^e$, $e=0,\dots,m$, the rows $a_{j,q}\in\R^{m+1}$ with
$(a_{j,q})_e=c^qp_e^{(q)}(j)=\frac{e!}{(e-q)!}z_j^{e-q}$, $z_j=(j-s)/c$, and the Gram matrix
\[
  G(s)=\sum_{j\in J}W_j(s)\sum_{q\in D}a_{j,q}a_{j,q}^T .
\]
Then $\phi_{j,q}(s)=c^q\,e_0^TG(s)^{-1}a_{j,q}W_j(s)$. Derivatives in $s$ are taken with the
basis centre frozen and evaluated at the centre afterwards: with $B_0=G^{-1}A^TW$ and
$D_r=\operatorname{diag}(W_j^{(r)}/W_j)$,
\[
  B_1=B_0D_1(I-AB_0),\qquad B_2=B_0D_2(I-AB_0)-2B_0D_1AB_1,
\]
and, writing $(\cdot)_{j,q}$ for the column of datum $(j,q)$,
\[
  \phi'_{j,q}=c^q\bigl(e_0^TB_1+c^{-1}e_1^TB_0\bigr)_{j,q},\qquad
  \phi''_{j,q}=c^q\bigl(e_0^TB_2+2c^{-1}e_1^TB_1+2c^{-2}e_2^TB_0\bigr)_{j,q}.
\]
(This is also the projector form in which they are evaluated without cancellation
\cite{paper1}.) Note that $B_0D_r=G^{-1}A^T\operatorname{diag}(W_j^{(r)})$ involves
only the derivatives $W_j^{(r)}$, which are bounded away from the node and vanish, with all
their derivatives, at the edge of the support.

With a compact support the local problem can lose unisolvency, so locality now needs a
counting condition. For $\tau\in(0,c)$ let $\mathcal N_\tau(s)=\{j\in J:|j-s|\le c-\tau\}$.

\begin{assumption}[Local unisolvency on a set $S$]\label{ass:norming}
There is $\tau\in(0,c)$ such that $|D|\cdot\#\mathcal N_\tau(s)\ge m+1$ for all $s\in S$.
\end{assumption}
This is the one-dimensional, uniform-grid case of the local norming condition (H3) of
\cite{paper1}, with $c_0=1-\tau/c$; the labels (S1)--(S2) below are unrelated to the
hypotheses (H1)--(H3) there.

For $c\pm s\notin\Z$ the count is easy to read off. In the interior of the grid,
$\#\mathcal N_\tau(s)$ is the number of integers in $(s-c,s+c)$ for small $\tau$, at least
$\lceil2c\rceil-1$; at a node $s=j$ it is $2\lceil c\rceil-1$, which for $c\le1$ is a single
node, so $c>1$ is needed for the trial space to be defined near every node (the solver
itself only evaluates at collocation points and has run with $c=1$ in one case). At the left end, for a point $s\in(0,1)$ of the first interval,
the count is $\lceil s+c\rceil$, which can be much smaller: one-sided supports see about half
as many nodes. For the collocation points the conditions at the two ends read
\begin{equation}\label{eq:endcount}
  |D|\,\lceil s_1+c\rceil\ge m+1,\qquad |D|\,\lceil 1-s_2+c\rceil\ge m+1,
\end{equation}
which coincide for symmetric pairs. For Gauss points ($s_1=0.211$) and the Hermite variant with
$m=4$, $c=1.75$ gives $2\cdot2=4<5$, while $c=2$ gives $2\cdot3=6$; for the embedded variant
with $m=6$, $c=1.75$ gives $3\cdot2=6<7$, while $c=2$ gives $9$. Both values of $c$ satisfy the
interior count, and in the scan behind Table~\ref{tab:support} the smaller one fails at the
ends and the larger one works (\src{E21}). Wherever \eqref{eq:endcount} is the binding
condition (Hermite $m\ge4$, embedded $m\ge6$) it predicts the smallest working $c$ on our
grid of supports exactly; for the other cases the requirement $c>1$ at the nodes binds.
The end count concerns the collocation points. Evaluating the solution elsewhere in the end
interval (for plots or error norms) needs the count for every $s\in(0,s_1)$, i.e.\
$|D|\lceil c\rceil\ge m+1$ with a margin. Among the supports of Table~\ref{tab:support} this
holds for the Hermite variant with $m=3$ and the embedded variant with $m=3,4,5,7$; for the
other seven (Hermite $m=4,\dots,8$, embedded $m=6,8$) Assumption~\ref{ass:norming} fails close
to the end nodes and the local fit loses a uniform lower bound as $s\to0$. It stays non-singular:
the nodes with positive weight still carry at least $m+1$ Hermite data, so no non-zero polynomial
of degree $m$ fits them all with zero error; but the weight of the outermost such node vanishes
smoothly at the edge of its support, and the smallest eigenvalue of the local Gram matrix with it.
In double precision our solver rejects the local fit at $s=10^{-3}$ for all seven, and already at
$s=0.02$ for Hermite $m=6,7,8$ and embedded $m=8$. Where needed we
evaluate the solution with a locally enlarged support (post-processing only; the nodal data
are unchanged). For the $L^2$ errors of Section~\ref{sec:numerics} (8 Gauss points per interval)
this was needed only for the Hermite variant with $m=6$, at the two quadrature points nearest
the ends (\src{Q-E8, Q-E9, Q-E10}). The enlarged operator
still reproduces $\Pi_m$ and satisfies Assumption~\ref{ass:norming} everywhere, so the global
statements below apply to it.

\begin{lemma}[Uniform positive definiteness]\label{lem:pd}
Let Assumption~\ref{ass:norming} hold on a set $S$ that is invariant under integer shifts
($J=\Z$), or a finite union of such sets intersected with $[0,N]$ ($J$ finite). Then there is
$\lambda_0>0$, depending only on $m$, $c$, $\alpha$, $\tau$ and $D$, such that
$G(s)\succeq\lambda_0I$ for all $s\in S\setminus J$. (At a node $G$ is infinite; there the
singular limit of \cite{paper1} applies.)
\end{lemma}
\begin{proof}
For $j\in\mathcal N_\tau(s)$, $W_j(s)\ge w_*:=c^{-\alpha}\varpi(1-\tau/c)>0$. Keeping only these
nodes, $v^TG(s)v\ge w_*|A_\tau(s)v|^2$, where the rows of $A_\tau(s)$ are the $a_{j,q}$,
$j\in\mathcal N_\tau(s)$, $q\in D$. These are Hermite data with consecutive orders at
distinct points, at least $m+1$ of them: a polynomial of degree $\le m$ annihilated by all of
them has at least $m+1$ zeros counting multiplicity and vanishes, so $A_\tau(s)$ has full column
rank. Up to finitely many shapes of $\mathcal N_\tau(s)$ relative to $\lfloor s\rfloor$ (and to
the ends), $A_\tau(s)$ depends continuously on $s$ in a compact set, so
$\sigma_{\min}(A_\tau(s))\ge\sigma_*>0$. Take $\lambda_0=w_*\sigma_*^2$; the other nodes, and the
large weights near a node, only increase $G$.
\end{proof}

\begin{lemma}[Finite range]\label{lem:decay}
Let Assumption~\ref{ass:norming} hold on $S$ as in Lemma~\ref{lem:pd}, and fix $\eta\in(0,\frac12)$.
For $s\in S$ with $\mathrm{dist}(s,\Z)\ge\eta$ and $r=0,1,2$,
\[
  \phi^{(r)}_{j,q}(s)=0\quad\text{for }|j-s|\ge c,\qquad |\phi^{(r)}_{j,q}(s)|\le C,
\]
with $C$ depending on $m,c,\alpha,\tau,\eta,D$.
\end{lemma}
\begin{proof}
Column $(j,q)$ of $B_0$ is $G^{-1}a_{j,q}W_j$: zero outside the support and bounded by
$\lambda_0^{-1}|a_{j,q}|W_j\le C$, since $|s-j|^{-\alpha}\le\eta^{-\alpha}$. The same holds for
$B_0D_r=G^{-1}A^T\operatorname{diag}(W_j^{(r)})$, because $\varpi\in C^\infty$ and
$|s-j|\ge\eta$. The $(m+1)\times(m+1)$ matrices $B_0D_rA$ are therefore bounded, and
$B_1=B_0D_1-(B_0D_1A)B_0$ and
$B_2=B_0D_2-(B_0D_2A)B_0-2(B_0D_1A)B_1$ are bounded with columns vanishing outside the
support.
\end{proof}

\begin{lemma}[Finite versus infinite grid]\label{lem:finite}
Let $J=\{0,\dots,N\}$ and $s\in[0,N]$ with $d=\min(s,N-s)\ge c$. Then
$\phi^{(r),N}_{j,q}(s)=\phi^{(r),\infty}_{j,q}(s)$ for all $j,q$ and $r\le2$, where $\phi^\infty$
refers to $J=\Z$. The same holds with $J=\{0,1,\dots\}$ in place of $\Z$ when $N-s\ge c$.
\end{lemma}
\begin{proof}
$G(s)$ and $A^T\operatorname{diag}(W^{(r)}_j)$ involve only nodes with $|j-s|<c$, and these are
the same in both grids.
\end{proof}

\begin{lemma}[Boundedness up to the nodes]\label{lem:bounded}
If Assumption~\ref{ass:norming} holds for all $s$, then $\sum_{j,q}|\phi^{(r)}_{j,q}(s)|\le C$
for $r=0,1,2$ and all $s$, near and at the nodes included.
\end{lemma}
\begin{proof}
Near a node $j_0$ the weighted problem has one dominant block; its singular limit at $s=j_0$
exists in closed form (an equality-constrained least-squares problem), and the interpolant is
$C^\infty$ up to and across the node \cite{paper1}. Hence the $\phi^{(r)}_{j,q}$ are continuous
on $\R$.
By periodicity ($J=\Z$), or by Lemma~\ref{lem:finite} and the finitely many end configurations
($J$ finite), the Lebesgue-type sum is bounded uniformly in $N$.
\end{proof}
For the supports of Table~\ref{tab:support} the hypothesis holds for the five entries listed
after \eqref{eq:endcount}, and for the other seven with the locally enlarged evaluation near
the end nodes.

\begin{theorem}[Locality]\label{thm:A1}
For the bump weights, $\alpha$ even, $\delta=ch$, let Assumption~\ref{ass:norming} hold on a
neighbourhood of the collocation points, end intervals included. Then
Assumption~\ref{ass:local} holds in the stronger form $\Phi_q^{(r)}(s)=0$ for $|s|\ge c$, and
the finite-grid shape functions coincide with the infinite-grid ones at distance $\ge c$ from
the ends, so only the first and last $\lceil c\rceil$ intervals differ. If
Assumption~\ref{ass:norming} holds for all $s$, the scaled boundedness of $\I_h$ used in the
proof of Theorem~\ref{thm:parity} is Lemma~\ref{lem:bounded}.
\end{theorem}
\begin{proof}
Lemmas~\ref{lem:pd}--\ref{lem:bounded} and the scaling of Lemma~\ref{lem:scaling}.
\end{proof}

\begin{remark}[Gaussian weights]\label{rem:gaussweight}
For the Gaussian-damped weight $|t|^{-\alpha}e^{-(t/\delta)^2}$, which we use as a comparison
in Section~\ref{sec:numerics}, all weights are positive, so Assumption~\ref{ass:norming} holds
automatically, and the same proofs, with the tails estimated, give Gaussian decay
$|\phi^{(r)}_{j,q}(s)|\le C(1+|j-s|)^{m+2}e^{-(j-s)^2/c^2}$ instead of a finite range, and
coincidence of the finite and infinite grids up to $Ce^{-d^2/(2c^2)}$. The price is width: with
$c=2$ and the cutoff of Section~\ref{sec:rules} the 1-D rows have about 70 non-zero entries,
against 6--16 for the bump at the supports of Table~\ref{tab:support}.
\end{remark}

\subsection{Stability on the infinite grid}
Consider constant coefficients with $q=0$ and $r/p=-\mu^2<0$, that is $L=p(d^2/dx^2-\mu^2)$
(for example $-\varepsilon y''+y$), on the infinite grid $h\Z$ with two collocation points per
interval, in the grid units of Remark~\ref{rem:gridunits}:
\[
  \lambda=\frac{rh^2}{p}=-(\mu h)^2 .
\]
A Fourier mode $(y_j,b_j)=(a,b)e^{i\theta j}$ produces at the two collocation points of interval
$i$ the residual $S_\lambda(\theta)(a,b)^Te^{i\theta i}$ with the $2\times2$ symbol
\[
  S_\lambda(\theta)_{k,q}=\sum_{j\in\Z}T_q(s_k-j)\,e^{i\theta j},\qquad
  T_q=\Phi_q''+\lambda\,\Phi_q,
\]
plus, for the embedded variant, $-\lambda\sum_jT_2(s_k-j)e^{i\theta j}$ in the $y$-column. By
Lemma~\ref{lem:decay} the sums are finite, so $S_\lambda$ is a trigonometric polynomial in
$\theta$ (of degree at most $\lceil c\rceil+1$) and a polynomial in $\lambda$.

\begin{lemma}[Small $\theta$]\label{lem:symbol0}
With $v_1=(1,i\theta)^T$ (a smooth mode) and $v_2=(0,1)^T$ (a slope offset),
\[
  S_\lambda v_1=(\lambda-\theta^2)\,\mathbf E+R_1,\qquad S_\lambda v_2=\mathbf O+R_2,
\]
where $\mathbf E=(E(s_1),E(s_2))^T$, $\mathbf O=(O(s_1),O(s_2))^T$,
$|R_1|\le C(\theta^2+|\lambda|)(|\theta|+|\lambda|)$ and $|R_2|\le C(|\theta|+|\lambda|)$.
Consequently $\det S_\lambda(\theta)=(\lambda-\theta^2)d_0+\rho$ with $d_0$ of
Assumption~\ref{ass:det} and $|\rho|\le C(\theta^2+|\lambda|)(|\theta|+|\lambda|)$.
\end{lemma}
\begin{proof}
$v_1$ is the nodal data of $e^{i\theta t}$, for which the scaled operator gives
$(\lambda-\theta^2)e^{i\theta t}$. For the Hermite variant $\I$ reproduces quadratics, so the
interpolation error contributes $O(|\theta|^3)$, and $E\equiv1$. For the embedded variant the
slot carries $-\lambda e^{i\theta j}$ instead of $-\theta^2e^{i\theta j}$; the difference
$(\lambda-\theta^2)e^{i\theta j}$ enters through $\Phi_2$ and gives
$-(\lambda-\theta^2)[\psi_2''(s)+O(|\theta|+|\lambda|)]$, hence $(\lambda-\theta^2)(1-\psi_2'')$ up to
the stated remainder. For $v_2$, $\sum_j\Phi_1''(s-j)=\psi_1''(s)$, and the dependence on
$\theta$ and $\lambda$ is smooth. The determinant is unchanged by the change of basis
($\det[v_1\,v_2]=1$).
\end{proof}

\begin{theorem}[Stability on the infinite grid]\label{thm:A2}
Assume \textup{(S1)} $d_0\neq0$ and \textup{(S2)} $\det S_0(\theta)\neq0$ for
$0<|\theta|\le\pi$. Then there are $a_0,C>0$ such that for $\mu h\le a_0$ the collocation
system on $h\Z$ has, for every bounded residual, a unique bounded solution, and the solution
operator satisfies
\[
  \Bigl|\frac{\partial y_i}{\partial\rho_\xi}\Bigr|\le\frac{Ch}{|p|\,\mu},\qquad
  \Bigl|\frac{\partial y'_i}{\partial\rho_\xi}\Bigr|\le\frac{Ch}{|p|}
\]
for all nodes $i$ and collocation points $\xi$.
\end{theorem}
\begin{proof}
\emph{Inversion.} For $\lambda<0$, (S1) and Lemma~\ref{lem:symbol0} give
$\det S_\lambda(0)=\lambda d_0+O(\lambda^2)\neq0$ for small $|\lambda|$, and (S2) with
continuity gives $\det S_\lambda(\theta)\neq0$ for $\theta_0\le|\theta|\le\pi$,
$|\lambda|\le\lambda_1$. With the estimate below for $|\theta|\le\theta_0$, $S_\lambda^{-1}$ is
analytic on the whole circle, so the inverse is a convolution with an exponentially decaying
kernel: for a unit residual at point $k$ of interval $0$,
\[
  (y_j,b_j)^T=\frac{h^2}{p}\,\frac1{2\pi}\int_{-\pi}^{\pi}S_\lambda(\theta)^{-1}e_k\,e^{i\theta j}\,d\theta .
\]
\emph{Away from $0$.} For $\theta_0\le|\theta|\le\pi$ the entries of $S_\lambda^{-1}$ are
bounded.

\emph{Near $0$.} Write $S_\lambda=TV^{-1}$ with $V=[v_1\,v_2]$, so that $(y,b)=V(c_1,c_2)$,
i.e.\ $y=c_1$ and $b=i\theta c_1+c_2$ with $(c_1,c_2)^T=T^{-1}e_k$. By
Lemma~\ref{lem:symbol0}, with $a=\mu h$ and $|\lambda-\theta^2|=\theta^2+a^2$,
$|\det T|\ge\frac12|d_0|(\theta^2+a^2)$ for $|\theta|\le\theta_0$, $a\le a_0$. The row of
$\operatorname{adj}T$ giving $c_1$ consists of entries of the second column of $T$, which are
$O(1)$; the row giving $c_2$ consists of entries of the first column, which are
$O(\theta^2+a^2)$. Hence $|c_1|\le C/(\theta^2+a^2)$ and $|c_2|\le C$.

\emph{The $y$ rows.}
$|y_j|\le\frac{h^2}{|p|}C\bigl(\int_{-\pi}^{\pi}\frac{d\theta}{\theta^2+a^2}+1\bigr)
\le\frac{Ch^2}{|p|}\bigl(\frac\pi a+1\bigr)\le\frac{Ch}{|p|\mu}$.

\emph{The $y'$ rows.} Split $i\theta c_1=i\theta n_0/((\lambda-\theta^2)d_0)+r(\theta)$, with
$n_0$ the value of the relevant adjugate entry at $\theta=\lambda=0$. Since the adjugate entry
differs from $n_0$ by $O(|\theta|+|\lambda|)$ and
$|1/\det T-1/((\lambda-\theta^2)d_0)|\le C(|\theta|+|\lambda|)/(\theta^2+a^2)$, we get
$|r(\theta)|\le C|\theta|(|\theta|+a^2)/(\theta^2+a^2)\le C$. The leading part gives
$\int_{-\pi}^{\pi}\theta e^{i\theta j}/(\theta^2+a^2)\,d\theta$, which is bounded uniformly in
$j$ and $a\in(0,1]$: over $\R$ it equals $i\pi\,\mathrm{sgn}(j)e^{-a|j|}$, and the tails
$|\theta|>\pi$ are bounded by the Dirichlet test because $\theta/(\theta^2+a^2)$ decreases there.
With $|c_2|\le C$ this gives $|b_j|\le Ch^2/|p|$, i.e.\ $|y'_j|=|b_j|/h\le Ch/|p|$.
\end{proof}

\begin{remark}[Scope of Theorem~\ref{thm:A2}]
A convection term adds $\nu\Phi_q'$ with $\nu=qh/p\to0$, a small perturbation of the same
argument. Conditions (S1)--(S2) concern the unit grid only (they depend on $m,\alpha,c,D,s_1,s_2$,
not on the problem) and are checked numerically: for the supports of Table~\ref{tab:support}
and $m=3,\dots,8$, $\min_\theta|\det S_\lambda(\theta)|/(\theta^2+|\lambda|)$ as $\lambda\to0$
is $1.6$--$5.6$, $2.1$--$4.5$ and $1.3$--$19.9$ for the Hermite variant at $(\frac13,\frac23)$,
Gauss points and $(0.15,0.55)$, and $14.9$--$130$, $1.5$--$2.3$ and $0.56$--$38$ for the
embedded variant at the same points (\src{E10}). Boundaries
are the subject of Section~\ref{sec:finite}, and grid-scale $\lambda$ of
Section~\ref{sec:resonance}.
\end{remark}

\section{Stability on a finite interval}\label{sec:finite}

Theorem~\ref{thm:A2} gives Assumption~\ref{ass:stab} on the infinite grid. On a finite interval
the end rows and the one-sided shape functions near the ends can destroy it
(Section~\ref{sec:modes}). This section reduces finite-interval stability to two
half-line problems through an exact factorization that removes the double zero of the symbol
at $\theta=0$, and identifies a topological obstruction that no end treatment with two points per interval can
repair.

\subsection{Factorization and the stability theorem}

\paragraph{Setting.} Grid units: nodes $0,\dots,N$ ($h=1/N$ on $[0,1]$), the principal part
$y''$ ($\lambda=0$; lower-order terms in Proposition~\ref{prop:lower}), unknowns
$u=(y_0,b_0,\dots,y_N,b_N)$ with $b_j=hy'_j$. The square matrix $A_N$ has the two boundary
rows first and then two collocation rows per interval, scaled by $h^2/p$. The points are
$(s_1,s_2)$ in every interval except at most $k$ intervals at each end, where any
\emph{closure} may be used ($k$ fixed). The boundary rows are those of \eqref{eq:bvp},
$\alpha_\ell y+\beta_\ell y'$ at the two ends (Dirichlet, Neumann or Robin), and we assume
\begin{itemize}
\item[(BC)] the only affine function satisfying both homogeneous boundary conditions is $0$,
  i.e.\ $\alpha_1(\alpha_2+\beta_2)-\beta_1\alpha_2\ne0$ on $[0,1]$ (on $[a,b]$:
  $\alpha_1(\alpha_2(b-a)+\beta_2)-\beta_1\alpha_2\ne0$)
\end{itemize}
(exactly the well-posed cases of $y''=f$).

\paragraph{Hermite differences.} For each interval $i$ let
\[
  z_i=y_{i+1}-y_i-\tfrac12(b_i+b_{i+1}),\qquad g_i=b_{i+1}-b_i ,
\]
and let $D_N$ be the square matrix with the boundary rows of $A_N$ first and then the rows
$z_i,g_i$, $i=0,\dots,N-1$. The map $u\mapsto(z_i,g_i)_i$ is onto $\R^{2N}$ and its kernel is
the nodal data of the affine functions; so (BC) is equivalent to $D_N$ being invertible.
Its inverse is explicit (cumulative sums): $b_j=b_0+\sum_{i<j}g_i$,
$y_j=y_0+\sum_{i<j}\bigl(z_i+\frac12(b_i+b_{i+1})\bigr)$, with $(y_0,b_0)$ fixed by the
boundary rows.

\begin{lemma}[Factorization]\label{lem:factor}
Under Assumption~\ref{ass:local} and \textup{(BC)},
\[
  A_N=\begin{pmatrix}I_2&0\\0&B'_N\end{pmatrix}D_N ,
\]
where the $2N\times2N$ matrix $B'_N$ does not depend on the boundary conditions, and its
entries decay away from the diagonal as fast as the shape functions:
$|(B'_N)_{\xi,\eta}|\le Ce^{-\gamma'|\xi-\eta|}$ in interval units, uniformly in $N$. For the
bump weight (Theorem~\ref{thm:A1}) $B'_N$ is banded: $(B'_N)_{\xi,\eta}=0$ for
$|\xi-\eta|>\lceil c\rceil+1$.
Away from the ends ($\ge k$ intervals) its rows are those of the infinite-grid block Toeplitz
operator with symbol
\[
  b(\theta)=S_0(\theta)\,D(\theta)^{-1},\qquad
  D(\theta)=\begin{pmatrix}e^{i\theta}-1&-\frac12(1+e^{i\theta})\\0&e^{i\theta}-1\end{pmatrix},
\]
up to $Ce^{-\gamma\,\mathrm{dist}}$, and $b$ extends smoothly to $\theta=0$ with
$\det b(0)=d_0=E(s_1)O(s_2)-E(s_2)O(s_1)$.
\end{lemma}

\begin{proof}
Every collocation row annihilates the nodal data of affine functions, also next to the ends:
SWIMLS reproduces polynomials of degree $\le m$ on any grid, $\ell''=0$ for affine $\ell$, and
for the embedded variant the ODE-defined slot is $0$ for them. A row $a$ with this property
factors uniquely as $a=\tilde a\circ(z,g)$; the first two columns of $A_ND_N^{-1}$ vanish in
the collocation rows because they are $A_N$ applied to affine functions. This gives the
block form, and $\tilde a$ involves only $a$, not the boundary rows. Solving
$\tilde a\circ(z,g)=a$ by back-substitution expresses the coefficient of interval $i$ in
$\tilde a$ through tail sums of the entries of $a$ (of $\sum_j a_{y,j}$ and of
$\sum_j(j\,a_{y,j}+a_{b,j})$ over the nodes on one side of $i$). The sums over the two sides
agree because $a$ annihilates the constant and the function $t$, so for each $i$ the tail can
be taken on the side of $i$ away from the centre of the row; it then inherits the decay of $a$
(Assumption~\ref{ass:local}), and vanishes beyond the support of $a$ when $a$ has finite range. On the infinite grid the same computation is the
symbol identity $S_0=b\,D$. Near $\theta=0$, with $v_1,v_2$ of Lemma~\ref{lem:symbol0},
$S_0(\theta)\operatorname{adj}D(\theta)=O(\theta^2)$ entrywise: its first column is
$S_0e_1\,(e^{i\theta}-1)$ and $S_0e_1=O(\theta)$; in its second column the $O(\theta)$ terms
cancel because the affine function $t$ has nodal data $(j,1)$ and zero residual. Dividing by
$\det D=(e^{i\theta}-1)^2$ gives a smooth $b$, and $\det b=\det S_0/\det D\to d_0$ by
Lemma~\ref{lem:symbol0} ($\det S_0\approx-\theta^2d_0$).
\end{proof}

In particular $\det b(\theta)\ne0$ on the whole circle if and only if (S1) and (S2) of
Theorem~\ref{thm:A2} hold: the factorization turns the degenerate symbol $S_0$, with its double
zero at $\theta=0$, into a symbol that is invertible everywhere.

\begin{theorem}[Stability on a finite interval]\label{thm:finite}
Assume \ref{ass:local}, \textup{(BC)}, \textup{(S1)} and \textup{(S2)}, and that the closures are
fixed in grid coordinates: the same collocation fractions (and the same end rule) in the $k$ end
intervals for every $N$, or end configurations that converge to fixed ones as $N\to\infty$.
(Changing only a fixed number of rows would not by itself make the half-line operators below
independent of $N$.)
\begin{enumerate}
\item[(a)] If $\sup_N\|B_N'^{-1}\|_{\ell^2}<\infty$, then Assumption~\ref{ass:stab} holds (for
  $p$ constant, $q=r=0$), for every boundary condition satisfying \textup{(BC)}.
\item[(b)] $B'_N=P_NT(b)P_N+P_NKP_N+W_NLW_N+C_N$, where $K$ and $L$ are compact and do not
  depend on $N$, $\|C_N\|\to0$, $W_N$ reverses the order of the intervals (blockwise flip),
  and, with $b(\theta)=\sum_d\beta_de^{i\theta d}$ ($\beta_d$ the $2\times2$ block of $B'$ in
  block row $i$ and block column $i+d$), $T(b)$ denotes the block matrix
  $(\beta_{j-k})_{k,j\ge0}$ ($k$ the row index) on $\ell^2(\mathbb N;\mathbb C^2)$. Consequently $\{B'_N\}$ is stable if and only if the two half-line
  operators
  \[
    W_+=T(b)+K\qquad\text{and}\qquad W_-=T(\tilde b)+L,\quad \tilde b(\theta)=b(-\theta),
  \]
  are invertible.
\item[(c)] $W_\pm$ are Fredholm with index $\pm\,\operatorname{wind}\det b$. If
  $\operatorname{wind}\det b=0$, each is invertible if and only if its kernel is trivial, i.e.\
  if no decaying solution of the homogeneous half-line problem (a boundary mode) exists at
  that end.
\end{enumerate}
\end{theorem}

\begin{proof}
(a) By Lemma~\ref{lem:factor}, $A_N^{-1}=D_N^{-1}\operatorname{diag}(I_2,B_N'^{-1})$. The matrices
$B'_N$ have uniformly exponentially decaying entries, $|(B'_N)_{\xi,\eta}|\le Ce^{-\gamma|\xi-\eta|}$ in
interval units (Lemma~\ref{lem:factor}), and $M=\sup_N\|B_N'^{-1}\|_{\ell^2}<\infty$; then their inverses decay
exponentially, uniformly in $N$. For real $t$ with $|t|<\gamma$ let $\Lambda_t=\operatorname{diag}(e^{t\xi}I_2)$. The
entries of $E_t=\Lambda_tB'_N\Lambda_t^{-1}-B'_N$ are $(B'_N)_{\xi,\eta}(e^{t(\xi-\eta)}-1)$, so by Schur's test
$\|E_t\|_{\ell^2}\le\delta(t)=2C\sum_{k\in\mathbb Z}e^{-\gamma|k|}(e^{|t||k|}-1)$, which does not depend on $N$ and
tends to $0$ as $t\to0$. Fix $t>0$ with $M\delta(t)\le\frac12$. For both signs of $t$,
$\Lambda_{\pm t}B'_N\Lambda_{\pm t}^{-1}=B'_N(I+B_N'^{-1}E_{\pm t})$ is invertible with inverse of norm at most $2M$, and that
inverse has the entries $(B_N'^{-1})_{\xi,\eta}e^{\pm t(\xi-\eta)}$; hence
$|(B_N'^{-1})_{\xi,\eta}|\le2Me^{-t|\xi-\eta|}$ for all $N$. (For a single matrix this inverse-closedness is
Jaffard's \cite[Prop.~2]{Jaffard1990}; for banded matrices Demko, Moss and Smith
\cite[Thm.~2.4, (2.8)--(2.10), pp.~493--494]{DemkoMossSmith1984} give the rate and the prefactor explicitly in
terms of the bandwidth, $\|B_N'^{-1}\|_{\ell^2}$ and the condition number, which covers the bump weight directly.)
In particular the rows and columns of $B_N'^{-1}$ have uniformly bounded $\ell^1$ norms. The explicit inverse of $D_N$
has exactly the entry pattern of Assumption~\ref{ass:stab}. Write $y_N$ and $b_N$ through
$(y_0,b_0)$ and the cumulative sums; the two boundary rows become a $2\times2$ system for
$(y_0,b_0/h)$ with the matrix $\bigl(\begin{smallmatrix}\alpha_1&\beta_1\\
\alpha_2&\alpha_2+\beta_2\end{smallmatrix}\bigr)$ (exactly, since $Nh=1$), invertible by (BC). Its
right-hand side depends on $g_i$ with weight $O(N)$ (through $y_N$ and $b_N/h$) and on $z_i$
with weight $O(1)$. Hence $\partial y_j/\partial g_i=O(N)$, $\partial y_j/\partial z_i=O(1)$,
$\partial b_j/\partial g_i=O(1)$, $\partial b_j/\partial z_i=O(1/N)$, and $O(1)$ and $O(1/N)$
for the boundary data in $y_j$ and $b_j$ (per unit of the physical data $\gamma_\ell$); for
a Neumann row at the right end $\partial b_j/\partial z_i=0$. Multiplying a column of
$D_N^{-1}$-type entries by a column of $B_N'^{-1}$ with bounded $\ell^1$ norm keeps the
pattern. Returning to physical scaling ($h^2/p$ on the rows, $b=hy'$) gives
Assumption~\ref{ass:stab}.

(b) Rows of $B'_N$ at least $k$ intervals from the ends differ from the Toeplitz rows by the
end effects of Assumption~\ref{ass:local}, at most $Ce^{-\gamma\,\mathrm{dist}}$ times the row
decay; the closures change finitely many rows. $K$ is defined on the half-line grid $\{0,1,\dots\}$: it is the difference between the
half-line matrix (one end only) and $T(b)$, so it does not depend on $N$. The half-line
analogue of Lemma~\ref{lem:finite} (same proof) shows that rows of $B'_N$ in the left half
differ from those of the half-line matrix by $O(e^{-\gamma'N})$, and similarly at the right
end with $L$; these differences go into $C_N$. The entries satisfy
$|K_{\xi\eta}|\le Ce^{-\gamma'(\xi+\eta)}$, so $K$ and $L$ are Hilbert--Schmidt, hence compact. The symbol $b$ is continuous (its Fourier
coefficients decay exponentially). For the bump weight everything is finite:
$b$ is a trigonometric polynomial, $K$ and $L$ have finitely many non-zero entries (in the
first $k+\lceil c\rceil+1$ block rows and columns), and, for closures fixed in grid coordinates,
$C_N=0$ for $N$ larger than twice that (Lemma~\ref{lem:finite}). For end configurations that only
converge to fixed ones, $K$ and $L$ are defined by the limiting configurations; the end rows of
$B'_N$ differ from their limits by $o(1)$ (the row coefficients depend continuously on the
collocation fractions), and these differences, in finitely many rows, also go into $C_N$, so
$\|C_N\|\to0$ still holds, but $C_N$ need not vanish for any finite $N$. The stability criterion for sequences of this form is
Silbermann's theorem \cite{Silbermann1981}: a sequence $T_N(a)+P_NKP_N+W_NLW_N+C_N$ with
continuous symbol $a$, compact $K,L$ and $\|C_N\|\to0$ is stable if and only if $T(a)+K$ and
$T(\tilde a)+L$ are invertible; see \cite[Ch.~2]{BoettcherSilbermann1999} for scalar
symbols and \cite[Ch.~6]{BoettcherSilbermann1999} for matrix symbols. In the other common
convention, $T(a)=(a_{j-k})$ with row index $j$, the roles of $b$ and $\tilde b$ are exchanged;
this exchanges the two operators and leaves the criterion unchanged.

(c) $\det b\ne0$ on the circle by (S1)--(S2). In the standard convention
$T_{\rm std}(a)=(a_{j-k})$ the index is $-\operatorname{wind}\det a$ for continuous
matrix symbols with $\det a\ne0$ on the circle (Gohberg's theorem; see \cite[Ch.~6]{BoettcherSilbermann1999}).
Our $T(b)$ has $\beta_{j-k}$ in row $k$, column $j$, so it is $T_{\rm std}(\tilde b)$
($\tilde b$ has coefficients $\beta_{-d}$), and its index is
$+\operatorname{wind}\det b$, and that of $T(\tilde b)$ is $-\operatorname{wind}\det b$. Compact
perturbations do not change the index. An operator of index $0$ is invertible if and
only if it is injective.
\end{proof}

\begin{lemma}[Decay of kernel elements]\label{lem:kerneldecay}
For the bump weight let $x\in\ell^2(\mathbb N;\mathbb C^2)$ with $(T(b)x+Kx)_k=0$ for all
$k\ge0$, and let $\det b\ne0$ on the circle. Then $|x_j|\le C\,j^{r}\rho_0^j$, where
$\rho_0<1$ is the largest modulus of a zero of $w\mapsto\det\sum_d\beta_dw^{d}$ inside the unit
disc and $r+1$ is the largest order of a zero of modulus $\rho_0$. If the generating function $X$
of the proof has no pole (in particular if that determinant has no zero inside the unit disc),
then $x$ has finite support.
\end{lemma}
\begin{proof}
$K$ has non-zero rows only for $k<k_0$, so $\sum_d\beta_dx_{k+d}=0$ for $k\ge k_0$, a recurrence
with finitely many blocks $\beta_d$, $|d|\le\lceil c\rceil+1$. Multiply by $w^{k}$ and sum
over $k\ge k_0$: with $X(w)=\sum_{j\ge0}x_jw^{j}$, analytic for $|w|<1$, this gives
$B(w)X(w)=F(w)$ with $B(w)=\sum_d\beta_dw^{-d}$ and $F$ a Laurent polynomial collecting the
finitely many terms with $k<k_0$ or $k+d<0$. Hence $X=B^{-1}F$ is rational, and its poles are
zeros of $\det B$. It has none in $|w|<1$ ($X$ is analytic there) and none on $|w|=1$
($\det B(e^{-i\theta})=\det b(\theta)\ne0$), so all poles lie in $|w|>1$, at the points
$w=1/\omega$ with $\det\sum_d\beta_d\omega^d=0$ and $|\omega|<1$, hence in $|w|\ge1/\rho_0$. The
Taylor coefficients of a rational function whose poles, of order $\le r+1$, lie in
$|w|\ge1/\rho_0$ are $O(j^r\rho_0^j)$; if $X$ has no pole it is a polynomial, and $x$ has finite
support. A zero $\omega=e^{i(\theta_r+i\eta)}$ with $|\omega|<1$
has $\eta>0$: kernel elements of $W_+$ are left-end modes, as in Section~\ref{sec:modes}. (For
the Gaussian weight $b$ is analytic in an annulus and the same conclusion follows from a
Wiener--Hopf factorization there \cite{GohbergFeldman1974}.)
\end{proof}

\begin{corollary}[An obstruction no square closure removes]\label{cor:index}
If $\operatorname{wind}\det b\ne0$, then for every square closure in the class of
Theorem~\ref{thm:finite} (two collocation points in every interval, at positions near the ends
that are fixed in grid coordinates or converge to fixed ones) and every boundary condition,
$\{B'_N\}$ is not stable: the half-line operator of positive index has a non-trivial kernel ($W_-$,
at the right end, when the winding number is negative). For closures fixed in grid coordinates
the instability is exponential, $\sigma_{\min}(A_N)\le C\rho^N$ with $\rho<1$.
\end{corollary}
\begin{proof}
Square closures change only $K$ and $L$, and $B'$ does not depend on the boundary conditions.
Say $\operatorname{wind}\det b>0$, so that $W_+$ has index $>0$ and a non-trivial kernel (the
other case is the same at the right end). Then $W_+$ is not invertible, so $\{B'_N\}$ is not
stable by Theorem~\ref{thm:finite}(b); this covers convergent closures. For fixed closures,
by Lemma~\ref{lem:kerneldecay} a kernel element $x$
satisfies $|x_j|\le C\rho^j$ for some $\rho<1$ (or has finite support). Then $\|B'_NP_Nx\|\le C\rho^N\|P_Nx\|$: for
$N$ large the rows near the left end act on $x$ exactly as $W_+$ does ($C_N=0$), the Toeplitz rows see the
truncation only within the band of the last interval, and the right-end rows see entries of
size $\rho^N$. With $u=D_N^{-1}(0,P_Nx)$, $A_Nu=(0,B'_NP_Nx)$ and $\|u\|\ge\|P_Nx\|/\|D_N\|$, so
$\sigma_{\min}(A_N)\le\|D_N\|\,C\rho^N$, with $\|D_N\|\le3$ in the rows $(z,g)$ and the boundary
rows normalized to unit size: an exponential instability, at the rate of the kernel element.
\end{proof}

\begin{proposition}[Symmetric and mirrored points]\label{prop:symmetric}
Write $b_{(s_1,s_2)}$ for the symbol $b$ of Theorem~\ref{thm:finite} with collocation points
$(s_1,s_2)$. Then $\det b_{(1-s_2,1-s_1)}(-\theta)=\det b_{(s_1,s_2)}(\theta)$, so mirroring the
points reverses the sign of $\operatorname{wind}\det b$. For a symmetric pair, $s_2=1-s_1$,
$\det b$ is real on the circle; under \textup{(S1)--(S2)} it has no zero on the circle, hence constant sign, so
$\operatorname{wind}\det b=0$, and for mirror-image closures $W_+$ and $W_-$ are equivalent, so
injectivity needs to be checked at one end only.
\end{proposition}
\begin{proof}
The reflection $t\mapsto1-t$ (Lemma~\ref{lem:reflection}) maps interval $i$ to interval $-i$,
the nodal data $(y_j,b_j)$ to $(y_{1-j},-b_{1-j})$, and point $s_k$ of an interval to $1-s_k$,
so the collocation rows for $(s_1,s_2)$ become those for $(1-s_2,1-s_1)$ with the two rows
exchanged. The Hermite differences of interval $i$ go to those of interval $-i$ up to the signs
$z_i\mapsto-z_{-i}$, $g_i\mapsto g_{-i}$. Hence
$b_{(s_1,s_2)}(\theta)=J\,b_{(1-s_2,1-s_1)}(-\theta)\,\Sigma$ with $J$ the exchange of the two
rows and $\Sigma=\operatorname{diag}(-1,1)$, and $\det J\det\Sigma=1$. For a symmetric pair this
gives $\det b(\theta)=\det b(-\theta)=\overline{\det b(\theta)}$, the Fourier coefficients being
real, so $\det b$ is real, and a real function without zeros on the circle has winding number
$0$. The same reflection conjugates $W_+$ into $W_-$ when the closures are mirror images.
Numerically, $\max|\operatorname{Im}\det b|/\max|\det b|\le2\cdot10^{-13}$ for Hermite $m=4,5,6$
and embedded $m=6$ at $(\frac13,\frac23)$, Gauss points and $(0.1,0.9)$, and
$\det b_{(0.7,0.9)}(-\theta)=\det b_{(0.1,0.3)}(\theta)$ to six digits.
\end{proof}

\begin{remark}[Rectangular closures]
A least-squares closure adds rows, so it is not a compact perturbation of a square sequence and
the corollary does not apply. Extra collocation rows in the end interval that carries the
kernel can remove it, provided they act injectively on the whole half-line kernel: a kernel of
dimension $d$ needs at least $d$ independent conditions. An extra row at the other end does not. For Hermite $m=5$ at
$(0.1,0.3)$ ($\operatorname{wind}=-1$, kernel at the right end) and the Robin problem in
physical scaling, $\sigma_{\min}$ of the collocation matrix at $N=8,16,32,64,128$ is
$2.7\cdot10^{-3}$, $9.1\cdot10^{-6}$, $3.0\cdot10^{-9}$, $1.7\cdot10^{-10}$, $5.5\cdot10^{-12}$
with no closure, nearly the same with an extra point in the first interval, but
$0.54$, $0.41$, $0.33$, $0.24$, $0.18$ with an extra point at the midpoint of the last
interval (\src{E23}; here the winding number is $-1$ and one row sufficed). For comparison, symmetric Gauss points give $0.67$, $0.49$, $0.35$, $0.25$,
$0.18$ at the same $N$ (the decay, roughly like $N^{-1/2}$, comes from the physical scaling), so
this closure is as well conditioned as symmetric points. It is the closure that made that
configuration stable in Section~\ref{sec:modes}.
\end{remark}

\paragraph{Numerical illustration.} Bump weight, supports of Table~\ref{tab:support}.
\begin{itemize}
\item \emph{Factorization.} $|A_N-\operatorname{diag}(I,B'_N)D_N|\le6\cdot10^{-14}$. The
  matrices $B'_N$ for Dirichlet--Dirichlet and Dirichlet--Neumann agree to $10^{-11}$, interior
  blocks of $B'_N$ equal the Fourier coefficients of $b$ to $10^{-10}$, and $B'_N$ is banded:
  for these configurations ($c\le2$) its entries at interval distance $\ge2$ are at round-off
  level ($\le3\cdot10^{-12}$). \src{E19}
\item \emph{Stable cases.} Here $\sigma_{\min}(B'_N)$, the quantity in
  Theorem~\ref{thm:finite}(a), is constant from $N=16$ to $512$: $1.39$ (embedded $m=4$, Gauss),
  $1.48$ (embedded $m=6$, Gauss), $0.624$ (embedded $m=5$, $(0.15,0.55)$), $1.38$ (Hermite $m=4$,
  $(\frac13,\frac23)$), $0.543$ (Hermite $m=5$, $(0.15,0.55)$), $0.362$ (embedded $m=5$,
  $(0.1,0.3)$); so is $\|B_N'^{-1}\|_\infty$ ($1.02$, $0.97$, $1.61$, $1.01$, $3.16$, $3.44$). The entry pattern of
  Assumption~\ref{ass:stab} holds with constants independent of $N$.
\item \emph{Index obstruction.} $\operatorname{wind}\det b=-1$ for Hermite $m=5,\dots,8$ at
  $(0.1,0.3)$, and $0$ for every $m$ at Gauss points, $(\frac13,\frac23)$ and $(0.15,0.55)$, and
  for the embedded variant at $(0.1,0.3)$. For Hermite $m=5$ at $(0.1,0.3)$,
  $\sigma_{\min}(B'_N)$ falls from $1.4\cdot10^{-6}$ at $N=16$ to $1.1\cdot10^{-11}$ at $N=32$
  ($N=64$ is at round-off), i.e.\ like $e^{-0.73N}$, matching the decay $0.733$ of the right-end
  root $\theta=-0.733i$ of $\det S_0$ (Section~\ref{sec:modes}); a fit of
  $\sigma_{\min}/\sigma_{\max}$ of the full collocation matrix over $n=9,\dots,41$ gives $0.57$,
  which includes the growth of $\sigma_{\max}$ and pre-asymptotic sizes (\src{E13, E19}). Symmetric points in the last two intervals at each end
  do not change this ($3.3\cdot10^{-10}$ at $N=32$), as Corollary~\ref{cor:index} predicts.
\item \emph{Index map.} Over the $171$ point pairs on a $0.05$ grid, the embedded variant has winding
  number $0$ for every pair ($m=4,5$). The sampled test of \src{E19} leaves three pairs (embedded $m=4$:
  $(0.05,0.10)$, $(0.90,0.95)$, $(0.05,0.95)$) unclassified, because $\min|\det b|$ falls below its cutoff
  $10^{-3}$ there; a certificate covers all pairs: $\det b$ is a trigonometric polynomial
  $\sum_kc_ke^{ik\theta}$, and $|c_0|>\sum_{k\ne0}|c_k|$ excludes zeros on the circle and gives
  winding number $0$. It holds for all $171$ pairs for $m=4$ and $m=5$. The check is rigorous: at the
  exact points $s=i/20$ the shape-function derivatives are enclosed in interval arithmetic ($60$ digits),
  $\det S$ is formed as a Laurent polynomial, $(e^{i\theta}-1)^2$ is divided out exactly, and the
  margin $|c_0|-\sum_{k\ne0}|c_k|$ is bounded below. The smallest margins lie in
  $[0.000802118807645,\,0.000802118807646]$ ($m=4$) and $[0.005004991437477,\,0.005004991437478]$
  ($m=5$), attained at the mirror pairs $(0.05,0.10)$ and $(0.90,0.95)$; the computed margin enclosures are narrower than
  $10^{-39}$, and the printed bounds are rounded outward (\src{E32}). Pairs off the grid are not classified. For the Hermite variant non-zero winding numbers occur
  only when both points lie on the same side of $\frac12$ (not for all such pairs); mirroring the
  points flips the sign and symmetric pairs always give $0$
  (Proposition~\ref{prop:symmetric}).
\item \emph{Index-$0$ cases.} Theorem~\ref{thm:finite}(c) leaves injectivity of $W_\pm$ to be
  checked. It is a finite computation on $W_\pm$ itself, with no boundary row: a candidate kernel
  element is a free finite prefix followed by a combination of the decaying solutions of the
  recurrence of Lemma~\ref{lem:kerneldecay}, and the end rows must have full column rank on these
  candidates (the analogue of the GKS determinant; the prefix is needed, since a finite-support vector,
  e.g.\ in the null space of an extreme block, is not a combination of decaying modes). Done for four
  recommended configurations at the end of this section (\src{E31}); in addition
  $\sigma_{\min}(B'_N)$ above would decay exponentially for fixed closures if a half-line kernel
  existed (Corollary~\ref{cor:index}); for symmetric points and mirrored closures one end suffices
  (Proposition~\ref{prop:symmetric}).
\item \emph{Lower-order term.} See Proposition~\ref{prop:lower}.
\end{itemize}

\begin{proposition}[Variable coefficients]\label{prop:lower}
Let $p,q,r$ be smooth on $[0,1]$ with $p\ne0$, let \textup{(BC)} hold and let the continuous
problem $Ly=py''+qy'+ry=0$ with the homogeneous boundary conditions have only the trivial
solution. If the principal part is stable in the sense of Theorem~\ref{thm:finite}(a)
($\sup_N\|B_N'^{-1}\|<\infty$) and the support radius near the ends is a fixed smooth profile in
grid coordinates (see the proof; this includes the single support of Table~\ref{tab:support}), then Assumption~\ref{ass:stab} holds for the full operator,
for all $N\ge N_0$.
\end{proposition}
\begin{proof}
This is the collective-compactness argument \cite{Anselone1971,Vainikko1976} (the theorem used below is \cite[Ch.~I, Thm.~5.1]{Anselone1967}); we give the
steps. Scaling row $\xi$ by $h^2/p(\xi)$ makes the principal part exactly the matrix $A_N(0)$
of the constant-coefficient case, so $A_N=A_N(0)+M_N$, where $M_N$ collects $(q/p)\,h\,\Phi'$ and
$(r/p)\,h^2\Phi$ (and, for the embedded variant, the corresponding terms of the ODE-defined
slot). Identify a vector of nodal values with its SWIMLS interpolant and work in
$C^1[0,1]$. Let $G_N=A_N(0)^{-1}$ restricted to residuals with zero boundary data. By
Theorem~\ref{thm:finite}(a) its entries have the pattern of Assumption~\ref{ass:stab}, so
$G_N$ maps $\ell^\infty$ residuals (in physical scaling) to interpolants bounded in $C^1$. They
are also bounded in $C^2$: for any $x$, the row $Z\mapsto h^2(\I_hZ)''(x)$ annihilates affine
data, so as in Lemma~\ref{lem:factor} it factors as $\tilde a_x\circ(z,g)$ with
$\|\tilde a_x\|_1\le C$ uniformly in $x$ (finite range and Lemma~\ref{lem:bounded} for
$r=2$), while $(z,g)=B_N'^{-1}(h^2\rho/p)$ is $O(h^2)$ for a bounded residual $\rho$ (the
$\ell^\infty$ bound on $B_N'^{-1}$ from the proof of Theorem~\ref{thm:finite}(a)). Hence
$K_N=-G_NM_N$ maps bounded sets of $C^1$ into sets bounded in $C^2$, which are relatively compact
in $C^1$, uniformly in $N$: $\{K_N\}$ is collectively compact. By consistency (the interpolation
estimates of Section~\ref{sec:parity}) and stability (Theorem~\ref{thm:finite}(a) and Lemma~\ref{lem:expansion} applied to the nodal
data of $f$), $K_Nf\to Kf=-G[(q f'+rf)/p]$ for
$f\in C^1$, where $G$ is the Green's operator of $y''$ with the given boundary conditions.
$I-K$ is injective because the continuous problem has only the trivial solution, and $K$ is
compact, so $I-K$ is invertible; by Anselone's theorem $(I-K_N)^{-1}$ exists and is bounded
uniformly for $N\ge N_0$. Finally $A_N^{-1}=(I-K_N)^{-1}G_N$ on residuals with zero boundary
data, and $(I-K_N)^{-1}$ maps the image of a unit residual, of $C^1$ size $O(h)$ by
Assumption~\ref{ass:stab} for $A_N(0)$, to one of the same size, which is the pattern of
Assumption~\ref{ass:stab}; the boundary data are treated the same way.

\emph{Consistency of $K_N$, embedded variant.} For $u\in C^{m+1}[0,1]$ let $Z(u)$ be its nodal data,
$Z(u)=(u(x_j),hu'(x_j))_j$.
The embedded slot of the full operator at a node is $d_{j,2}=-(qu'+ru)(x_j)/p(x_j)$, which equals
$u''(x_j)-(Lu/p)(x_j)$, so
by linearity $\I_h(u,u',d_2)=\I_h(u,u',u'')-\I_h(0,0,(Lu/p)_j)$. The first term reproduces $u$ with
$O(h^{m+1-r})$ in the $r$-th derivative, $r\le2$ (polynomial reproduction and Lemma~\ref{lem:bounded}); in
the second, $(\I_h(0,0,w_j))''(\xi_{i,k})=\chi''(s_k)\,w(\xi_{i,k})+O(h)$ with $\chi''=\sum_j\phi''_{j,2}$ the
unit-grid sum that defines $E(s)=1-\chi''(s)$ in Section~\ref{sec:parity}. Hence, in physical scaling and in
the interior, $A_NZ(u)=E(s_k)(Lu)(\xi_{i,k})+O(h)$ and $A_N(0)Z(u)=E(s_k)\,p\,u''(\xi_{i,k})+O(h)$, that is
$M_NZ(u)=E(s_k)(qu'+ru)(\xi_{i,k})+O(h)$: the factor $E(s_k)$ appears because the lower-order terms also
change the embedded slot. Let $v$ solve $pv''=qu'+ru$ with the homogeneous boundary conditions. The same
expansion gives $A_N(0)Z(v)=E(s_k)(qu'+ru)(\xi_{i,k})+O(h)$ in the interior, with the same factor, so the two
residuals $M_NZ(u)$ and $A_N(0)Z(v)$ differ by $O(h)$ in the interior and by $O(1)$ on a fixed number of
end rows (where the end patterns differ from $E$). Assumption~\ref{ass:stab} for $A_N(0)$ (entries $O(h)$)
turns $N$ residuals of size $O(h)$ and a fixed number of size $O(1)$ into an $O(h)$ error in the nodal
values and slopes, so $G_NM_NZ(u)=Z(v)+O(h)$, i.e.\ $K_NZ(u)\to-Z(v)$ and $Ku=-G[(qu'+ru)/p]$ as
claimed; the argument does not need $E(s_k)\ne0$, since the factor cancels. This is the smooth-data
consistency step for the collective-compactness argument. For the Hermite variant there is no slot and
$E\equiv1$.

\emph{A globally $C^2$ reconstruction.} The compactness argument needs $\I_hZ\in C^2$ with bounds that
are uniform in $x$ and $N$. In the interior the radius is constant and this is Lemma~\ref{lem:bounded}. Near
the ends the supports are enlarged where unisolvency requires it. For the proof the radius is a fixed
smooth profile in grid coordinates, $\delta(x)=h\,c(x/h)$ with $c\in C^\infty$, $c$ at least the required end
count, $c\equiv c_0$ for $x/h\ge k$ and mirrored at the right end. Then in the unit coordinate $s=x/h$ the
shape functions near each end are fixed $C^\infty$ functions of $s$; differentiating $\I_hZ(x)$ includes the
dependence of $\delta$ on $x$, which contributes terms of the same order $h^{-r}$ by scaling, and the bounds of
Lemma~\ref{lem:bounded} for $r\le2$ hold uniformly in $N$ (finitely many end configurations, as in
Lemma~\ref{lem:finite}). The single support of Table~\ref{tab:support}, used in all 1-D experiments except
the rows with the boundary rule in Table~\ref{tab:rule1d}, is of this form: take $c\equiv c_0$ except on
$[0,s_1-\varepsilon)$ next to each end, where $c$ is enlarged smoothly as in the evaluation of
Section~\ref{sec:A1A2} ($s_1+c_0$ is not an integer, so the end count still holds on $[s_1-\varepsilon,s_1]$ for
small $\varepsilon$). Since $c$ is constant near every collocation point, the shape functions and their
derivatives there, and hence $A_N$, are those of the single support; the enlargement changes only $\I_hZ$
between an end node and the first collocation point, which the proof uses but the matrix does not. The
pointwise selection of the radius by the unisolvency test (the boundary rule of Section~\ref{sec:numerics})
can jump, and $\I_hZ$ need not then be $C^1$: for that rule, used in 2-D and 3-D and in the rule rows of
Table~\ref{tab:rule1d}, the proposition is not proved, and extending it needs a further argument.

\emph{Step (i): $K_Nf\to Kf$ for every $f\in C^1$.} Put $K_Nf=-\I_hG_NM_NZ_N(f)$ with $Z_N(f)=(f(x_j),hf'(x_j))_j$.
Throughout this step the data are in grid scaling: node $j$ carries $(y_j,hy'_j)$, and for the embedded
variant also $h^2d_{j,2}$, and the shape functions $\phi_{j,k}$ multiply these scaled data, so that
$\sum_j|\phi^{(r)}_{j,k}|\le Ch^{-r}$ for $r\le2$ and every $k$ (Lemma~\ref{lem:bounded}; finite range,
$|x_j-x|\le Ch$). The interpolation operator is bounded on $C^1$ uniformly in $N$: since the shape functions
reproduce constants, $\sum_j\phi_{j,0}'(x)=0$, so
$(\I_hZ_N(f))'(x)=\sum_j\phi_{j,0}'(x)\,(f(x_j)-f(x))+\sum_j\phi'_{j,1}(x)\,hf'(x_j)$, and both sums are at
most $C\|f'\|_\infty$; the value is bounded by $C\|f\|_{C^1}$ in the same way. The residual
\[
  \rho=M_NZ_N(f)=\frac qp\,(\I_hZ_Nf)'+\frac rp\,\I_hZ_Nf\;\Bigl[\,+\,\frac Lp\,\I_h\bigl(0,0,h^2w\bigr),\quad
  w_j=-\frac{qf'+rf}{p}(x_j)\Bigr]
\]
at the collocation points, the bracket for the embedded variant only (the change of the embedded slot), is
bounded by $C\|f\|_{C^1}$: the first two terms by the above, and the bracket because
$\sum_j|\phi^{(r)}_{j,2}|\,h^2|w_j|\le Ch^{2-r}\|w\|_\infty\le C\|f\|_{C^1}$ for $r\le2$. Then $G_N$ maps $\rho$ to an
interpolant bounded in $C^1$ (indeed in $C^2$),
so $\|K_N\|_{C^1\to C^1}\le C$ with $C$ independent of $N\ge N_0$. For $g\in C^{m+1}$ the consistency paragraph gives $K_Ng\to Kg$
in $C^1$. It gives the nodal values and slopes of $K_Ng$ within $O(h)$ of those of $Kg=-v$. To pass to
$C^1$: $K_Ng=-\I_hG_NM_NZ_N(g)$ is bounded in $C^2$ uniformly in $N$ (shown above for the outputs of
$G_N$ on bounded residuals), so on each interval its derivative differs from its value at a node by
at most $Ch$; together with the convergence of the nodal slopes and the uniform continuity of $v'$
this gives $(K_Ng)'\to(Kg)'$ uniformly, and the values follow in the same way. (A comparison with a
full-jet interpolant of $v$ is not needed: for the embedded variant the reconstruction from
$(v_j,hv'_j)$ omits the second-derivative slot, whose value coefficients are $O(h^2)$, which would
give only $O(h)$ in $C^1$.) Given $f\in C^1$ and $\varepsilon>0$, take $g\in C^{m+1}$ with $\|f-g\|_{C^1}\le\varepsilon$
(density). Then $\|K_Nf-Kf\|\le\|K_N(f-g)\|+\|K_Ng-Kg\|+\|K(g-f)\|\le(C+\|K\|)\varepsilon+o(1)$, so
$\limsup_N\|K_Nf-Kf\|_{C^1}\le(C+\|K\|)\varepsilon$ for every $\varepsilon$. This is the pointwise convergence required by Anselone's theorem.

\emph{Step (ii): the $C^1$ size of the image of a unit residual.} Let $e$ be a residual vector with one non-zero
entry, of size $1$ in physical scaling, and $(z,g)=B_N'^{-1}(h^2e/p)$; since $B_N'^{-1}$ is bounded in $\ell^\infty$,
$\|(z,g)\|_\infty\le Ch^2$. Let $Z=(y_j,hy_j')_j=A_N(0)^{-1}e$ (zero boundary data). By Assumption~\ref{ass:stab} all
$|y_j|$ and $|y_j'|$ are $O(h)$. For $x$ in an interval next to a node $j$ the value row annihilates affine data and,
by the factorization of Lemma~\ref{lem:factor},
$$(\I_hZ)(x)=y_j+(x-x_j)\,y_j'+\tilde a_x\circ(z,g),\qquad (\I_hZ)'(x)=y_j'+h^{-1}\,\tilde a'_x\circ(z,g),$$
with $\|\tilde a_x\|_1,\|\tilde a_x'\|_1\le C$ uniformly in $x$ (finite range and Lemma~\ref{lem:bounded}, as in the $C^2$ bound).
Hence $\|\I_hZ\|_\infty\le O(h)+O(h^2)$ and $\|(\I_hZ)'\|_\infty\le O(h)+h^{-1}O(h^2)=O(h)$: the image has $C^1$ norm $O(h)$,
which is what is needed and is not implied by the entrywise nodal bounds alone, since those do not control $\I_hZ$ between nodes.
Since $(I-K_N)^{-1}$ is bounded on $C^1$ uniformly in $N$, $(I-K_N)^{-1}\I_hZ$ has $C^1$ norm $O(h)$, so its nodal values and slopes,
which are bounded by the $C^1$ norm, are $O(h)$; this is Assumption~\ref{ass:stab} for $A_N$. The $C^2$ bound uses
Lemma~\ref{lem:bounded}; for supports with $|D|\lceil c\rceil<m+1$ it applies to the locally enlarged evaluation of Section~\ref{sec:A1A2}.

What the proof does not cover is the pointwise (jumping) radius of the boundary rule, as stated above.
\end{proof}
Numerically, for $\lambda=-\mu^2/N^2$ (constant coefficients) and Gauss points,
$N^{-2}\|A_N^{-1}\|_\infty$ converges as $N$ grows, for $\mu=1,10,30$ and both variants
(\src{E19}); variable $p,q,r$ are not covered by this check.

\begin{remark}[Finite $\lambda$]\label{rem:finite-lower}
For fixed $\lambda<0$ (a layer resolved at the grid scale, Section~\ref{sec:resonance}) no
factorization is needed, and $S_\lambda$ is invertible on the circle when there is no real-axis or
complex crossing. But $A_N(\lambda)$ is not of the form of (b) with $b=S_\lambda$: its
collocation part is $2N\times2(N+1)$, and each boundary row shifts the block structure by one.
Indeed $\operatorname{wind}\det S_\lambda=+1$ for stable schemes (embedded $m=4$ and Hermite
$m=5$ at Gauss points, Hermite $m=4$ at $(\frac13,\frac23)$, $\lambda=-0.5,-2$; $\sigma_{\min}(A_N)$
constant in $N$). The half-line collocation operator then has index $+1$, its kernel being the
decaying discrete solution, and adding the boundary row brings the index to $0$. The criterion
is invertibility of the \emph{bordered} half-line operators [boundary row; $T(S_\lambda)+K$] at
each end, with the boundary rows now mattering. The coarse-grid blow-ups of
Section~\ref{sec:modes} sit at the right end: kernels of the bordered right-end operator at
particular $\lambda$. We state this criterion without proof.
\end{remark}

\paragraph{The half-line test on recommended configurations.} For Gauss points (symmetric, so
$\operatorname{wind}\det b=0$ under (S1)--(S2)) and the supports of Table~\ref{tab:support} we tested the
criterion of Theorem~\ref{thm:finite}(c) directly on $W_+=T(b)+K$, acting on the interval
differences $(z,g)$, with no boundary row (\src{E31}). A kernel element satisfies the interior
recurrence $\sum_d\beta_dx_{k+d}=0$ in every row block $k\ge k_0$ beyond the end effects, so it is a
free finite prefix (the first $P=k_0+W+2$ blocks, $W$ the half-bandwidth of $B'$; this also holds any
finite-support part, such as a vector in the null space of an extreme block) followed by a
combination of the decaying solutions $x_j=w^{j-P}v$, $\sum_d\beta_dw^{d+W}v=0$, $0<|w|<1$. The rows of
$W_+$ that can act on this candidate space (the first $P+W$ row blocks; the later ones vanish on it,
to $10^{-15}$) have full column rank in all four cases, with smallest singular values $1.48$
(embedded $m=6$), $1.39$ (embedded $m=4$), $1.40$ (Hermite $m=4$) and $1.18$ (Hermite $m=6$),
computed in an orthonormal basis of the candidate space in the $\ell^2$ norm of the half-line
sequence; the candidate spaces have dimension $10$, $9$, $10$ and $16$, with $2$, $1$, $2$ and $4$
decaying solutions, numerically simple (smallest pairwise distance about $0.031$) and with $|w|\le0.17$; a repeated
root could be defective and need polynomial-times-exponential solutions, which the test does not
build, so it reports such a case as inconclusive. Also the sampled $\min_\theta|\det b(\theta)|$ is $5.3$ for the embedded
variant with $m=6$, which supports (S1) and (S2) numerically, and the finite-section evidence of
Theorem~\ref{thm:finite}(a), $\sigma_{\min}(B'_N)$ constant from $N=16$ to $512$ (\src{E19}), agrees.
This is a numerical form of the half-line criterion for these four configurations, not a proof for
every configuration.

\subsection{Boundary modes and closures}\label{sec:modes}
On a coarse grid, asymmetric points can produce isolated blow-ups. For $-\varepsilon y''+y=f$,
$\varepsilon=10^{-3}$, $n=17$, the Hermite variant with $m=5$ has nodal error
$2.3\cdot10^{7}$ at points $(0.15,0.3)$ and $3.0\cdot10^4$ at $(0.15,0.35)$, against
$10^{-2}$-size errors for most pairs (a scan over pairs on a $0.05$ grid, \src{E10}). The
smallest singular vector of the finite matrix is concentrated at one end and decays into the
interior, and mirroring the points moves it to the other end. With the bump weight at the
supports of Table~\ref{tab:support} the embedded variant shows no such blow-ups on this scan;
at $(0.15,0.55)$ its errors at $n=9,17,33$ are $4.8\cdot10^{-2}$, $4.3\cdot10^{-3}$,
$4.8\cdot10^{-4}$. (With the Gaussian weight it has an error of $6.2\cdot10^2$ at $n=17$; \src{E12 with \texttt{SWIMLS\_WEIGHT=gauss}}.)

\paragraph{Normal-mode picture.} A complex root $\theta=\theta_r+i\eta$ of
$\det S_\lambda(\theta)$ is a mode $e^{i\theta_rj}e^{-\eta j}$: it lives at the left end
if $\eta>0$ and at the right end if $\eta<0$. Besides the smooth roots, the scheme has
spurious ones. A boundary instability of GKS type \cite{GKS1972} occurs when the rows at an
end admit such a mode. The observations fit this picture quantitatively (\src{E13, E19}):
\begin{itemize}
\item Hermite, $m=5$, points $(0.1,0.3)$ is unstable \emph{as $h\to0$}. Its interior is
  stable, but $\det S_0$ has the right-end root $\theta=-0.733i$, and
  $\sigma_{\min}(B'_N)$ collapses at $0.73$ per node (Section~\ref{sec:finite}).
\item Embedded, $m=5$, points $(0.15,0.55)$: at $\lambda=0$ its only spurious root in
  $|\eta|\le4$ is a sawtooth root at the left end, strongly damped ($\eta=+2.79$); at the
  $\lambda$ of the $n=17$ grid the roots with $|\eta|=2.0$ are the discrete layer modes
  ($\sqrt{3.91}\approx1.98$), not spurious ones, and the near-null vector of that grid decays
  from the right end at $1.7$ per node. Nothing grows.
\item For symmetric points the spurious roots come in $\pm\eta$ pairs with $|\eta|\ge3.2$
  (Hermite $m=4$ and embedded $m=6$ at $(\frac13,\frac23)$).
\end{itemize}
At $\lambda=0$ Theorem~\ref{thm:finite} turns this picture into a theorem; at finite $\lambda$
it rests on the criterion of Remark~\ref{rem:finite-lower}, which we have not proved.

\paragraph{Two mechanisms.} Coarse-grid resonances can also come from the \emph{interior}:
at finite $\lambda$ the symbol can be exactly singular at $\theta=0$ (a constant mode) or
$\theta=\pi$ (a sawtooth mode) when a collocation point lies in the unsafe set of
Section~\ref{sec:resonance}. The two are distinguishable through the near-null vector, which
is localized at one end for a boundary mode and spread over the whole interval for an
interior one. No end closure can remove an interior resonance.

\paragraph{Closures.} We compared closures on the layer problem for every $n$ from $9$ to
$65$, and on the Robin problem up to $n=257$, against symmetric points everywhere (bump
weight, \src{E12}). Square closures replace the points in one or two end intervals by
symmetric ones or mirror the point set in one half; rectangular ones add the interval midpoint
in the first and last one or three intervals, or everywhere (``oversampling'').
\begin{itemize}
\item \emph{Embedded variant at $(0.15,0.55)$, $m=4,6$.} No closure is needed: there are no
  spikes, the errors are $19$--$80$ times those of symmetric points, with or without a
  closure, and the order is that of an asymmetric pair ($3$ for $m=4$, about $5$ for $m=6$,
  as the parity theorem predicts). Oversampling does not restore the even-$m$ order (with the Gaussian weight an order of
  $6.1$ is observed for $m=6$ up to $n=257$, \src{E12 with \texttt{SWIMLS\_WEIGHT=gauss}}; the
  least-squares fit of Remark~\ref{rem:lsparity} predicts $\beta\ne0$ for this asymmetric
  triple, so this was presumably pre-asymptotic).
\item \emph{Hermite variant at $(0.1,0.3)$, $m=5$} ($\operatorname{wind}\det b=-1$). Every
  square closure fails, with errors up to $10^{14}$, as Corollary~\ref{cor:index} predicts;
  mirroring halves reduces but does not remove the growth. One extra row in each end interval
  restores convergence (order $3.9$, at most $38$ times the symmetric reference), the same in
  three end intervals $21$ times, and oversampling everywhere $7.9$ times.
\end{itemize}
The recommendation is therefore: symmetric points (best for both accuracy and stability);
if asymmetric points are unavoidable, check the winding number, and if it is not zero add a
least-squares row at the end that carries the kernel, or oversample everywhere.

\section{Grid-scale layers: interior resonances}\label{sec:resonance}

Theorem~\ref{thm:A2} concerns $\lambda\to0$. At finite $\lambda$, which matters for boundary
layers of grid size, the symbol can be exactly singular on the real axis: $\det S_\lambda(0)$
or $\det S_\lambda(\pi)$ vanishes at an isolated $\lambda^*$, and the scheme then has a
resonance at the corresponding layer width. This section reduces such singularities, for
symmetric points, to scalar functions of one point, computes the unsafe points for the
supports of Table~\ref{tab:support}, and confirms the prediction with layer solves. We write
$\omega=\varepsilon/h^2=-1/\lambda$ for the model $-\varepsilon y''+y$; the slot
\eqref{eq:embedded} is then $y_i/\omega$ in grid units.

\paragraph{Why sampling misses them.} At $\theta=0$ and $\theta=\pi$ the determinant of the
symbol is real, so it can pass through zero at an isolated $\lambda^*$; a margin sampled on a
$\lambda$ grid then only shows small values nearby. Crossings are found reliably by bracketing
sign changes of the real functions $\det S_\lambda(0)$ and $\det S_\lambda(\pi)$ in $\lambda$.

\paragraph{The constant mode.} Let $\psi_r(s)=\sum_j\Phi_r(s-j)$ ($\psi_0\equiv1$; $\psi_1,\psi_2$ are the functions of
Section~\ref{sec:parity}), the
unit-grid interpolant of the datum ``order $r$ equal to $1$ at every node''. For the embedded
variant the data $(a,b,a/\omega)$ at every node give $u=a(1+\psi_2/\omega)+b\psi_1$ and residual
$-\omega u''+u=a\,R_a+b\,R_b$ with
\[
  R_a=E+\frac{\psi_2}{\omega},\quad E=1-\psi_2'',\qquad
  R_b=\psi_1-\omega\,O,\quad O=\psi_1'' ,
\]
so $\det S(0)=R_a(s_1)R_b(s_2)-R_a(s_2)R_b(s_1)$. Here $E$ and $O$ are exactly the even and
odd patterns of the parity theorem; for the Hermite variant $R_a\equiv1$. By
Lemma~\ref{lem:reflection}, $\psi_2$ and $E$ are even and $\psi_1$, $O$ odd about $s=\frac12$.

\paragraph{The sawtooth mode.} Let $\tilde\psi_r(s)=\sum_j(-1)^j\Phi_r(s-j)$ be the
antiperiodic sums. The data $(-1)^j(a,b,a/\omega)$ give the residuals
\[
  \tilde R_a=(\tilde\psi_0-\tilde\psi_2'')-\omega\tilde\psi_0''+\tilde\psi_2/\omega,\qquad
  \tilde R_b=\tilde\psi_1-\omega\tilde\psi_1''
\]
(without the $\tilde\psi_2$ terms for the Hermite variant), and
$\det S(\pi)=\tilde R_a(s_1)\tilde R_b(s_2)-\tilde R_a(s_2)\tilde R_b(s_1)$. The reflection
about $\frac12$ now also flips $(-1)^j$, so the parities swap: $\tilde R_a$ is odd and
$\tilde R_b$ even.

\begin{proposition}[Real-axis resonances of symmetric pairs]\label{prop:constant}
For a symmetric pair $(s,1-s)$ with \textup{(S1)} (that is, $E(s)O(s)\ne0$, since
$d_0=-2E(s)O(s)$ for a symmetric pair; this excludes the common-zero cases $E=\psi_2=0$ and
$\psi_1=O=0$, in which $R_a$ or $R_b$ would vanish for every $\omega>0$),
\[
  \det S(0)=-2R_a(s)R_b(s),\qquad \det S(\pi)=2\tilde R_a(s)\tilde R_b(s).
\]
Hence $S$ is singular at $\theta=0$ or $\theta=\pi$ for some $\omega>0$ if and only if $s$ lies
in the unsafe set
\[
  U=\{E\psi_2<0\}\cup\{\psi_1O>0\}\cup\{s:\tilde R_a(s;\omega)=0\text{ or }
  \tilde R_b(s;\omega)=0\text{ for some }\omega>0\}
\]
(the first set is empty for the Hermite variant), and then at $\omega=-\psi_2/E$,
$\omega=\psi_1/O$, or a positive root of $\tilde R_b$ (linear in $\omega$) or of
$\omega\tilde R_a=-\omega^2\tilde\psi_0''+\omega(\tilde\psi_0-\tilde\psi_2'')+\tilde\psi_2$
(quadratic in $\omega$; without the $\tilde\psi_2$ terms for the Hermite variant). Real
crossings at $0<\theta<\pi$ are not covered by this exact criterion; they are excluded only
numerically, by a sampled margin.
\end{proposition}
\begin{proof}
By the parities, $R_a(1-s)=R_a(s)$, $R_b(1-s)=-R_b(s)$, $\tilde R_a(1-s)=-\tilde R_a(s)$ and
$\tilde R_b(1-s)=\tilde R_b(s)$; insert these into the two determinants. $R_a=E+\psi_2/\omega$
vanishes for some $\omega>0$ iff $E\psi_2<0$, and $R_b=\psi_1-\omega O$ iff $\psi_1O>0$.
\end{proof}

The unsafe set is a unit-grid quantity: it depends on the variant, $m$, the weight and $c$,
not on the problem, and it is computed once from the unit-grid sums $\psi_r$, $\tilde\psi_r$
and their second derivatives.
Table~\ref{tab:unsafe} lists it for the supports of Table~\ref{tab:support}. (Table~\ref{tab:unsafe} applies the endpoint criterion at each sampled $s$ in floating point: the
single-point residuals at $\theta=0$ by their signs, and at $\theta=\pi$ by the positive real roots
of the polynomials $\omega\,\tilde R_a$ (a quadratic for the embedded variant) and $\tilde R_b$, with
coefficients below $10^{-14}\max(1,\|c\|_\infty)$ treated as zero; $d_0\ne0$
at every sampled $s$, smallest $|d_0|=7.6\cdot10^{-8}$ (\src{E22}). The bands are bands of sampled
points; the criterion between samples and at interior $\theta$ is not certified.) Every unsafe
set is a union of at most two narrow bands of sampled points (width at most $0.06$, except about
$0.12$ for the embedded variant with $m=3$), and Gauss points and
$(\frac13,\frac23)$ are safe for every entry. Direct bracketing of $\det S_\lambda(0)$ and
$\det S_\lambda(\pi)$ confirms the prediction at the centre of every band and at the safe
points.

\begin{table}[ht]
\centering\small
\caption{Unsafe points $s\in(0,\frac12)$ for symmetric pairs $(s,1-s)$, bump weight, supports of
Table~\ref{tab:support}: sampled bands, $s$ from $0.005$ to $0.495$ at spacing $0.0025$, endpoint
the linear and quadratic factors tested for positive roots in floating point at each sample. Gauss points ($s=0.211$) and
$(\frac13,\frac23)$ are safe throughout.}\label{tab:unsafe}
\begin{tabular}{@{}lll@{}}
\toprule
$m$ & Hermite & embedded \\
\midrule
3 & $[0.167,0.202]$ ($\theta=0,\pi$) & $[0.372,0.495]$ ($\theta=0,\pi$) \\
4 & $[0.110,0.127]$ ($\theta=\pi$) & $[0.167,0.187]$ ($\theta=0,\pi$) \\
5 & none & $[0.435,0.462]$ ($\theta=0,\pi$) \\
6 & $[0.120,0.147]$ ($\theta=\pi$) & none \\
7 & none & $[0.127,0.135]\cup[0.442,0.495]$ ($\theta=0$) \\
8 & none & $[0.047,0.050]\cup[0.097,0.145]$ ($\theta=0,\pi$) \\
\bottomrule
\end{tabular}
\end{table}

\paragraph{Asymmetric pairs.} For pairs $(s_1,s_2)$ on a grid of spacing $0.025$ and
$\omega\in[10^{-4},10^4]$, the embedded variant with $m=6$ has no real-axis crossing at all,
and with $m=4$ a pair crosses exactly when one of its points lies in the band of
Table~\ref{tab:unsafe} ($s_1=0.175$ or $s_2=0.825$). We have not proved this rule for
asymmetric pairs.

\paragraph{Layer solves.} With $n=65$ and $\varepsilon=\omega h^2$ swept over
$[0.5,1.5]\,\omega^*$, the error relative to Gauss points at the same $\omega$ peaks at $580$
(embedded $m=4$, $s=0.177$, $\omega^*=0.12$), $75$ (Hermite $m=4$, $s=0.119$), $5.8\cdot10^3$
(embedded $m=5$, $s=0.449$, $\omega^*=0.032$) and $5.0\cdot10^3$ (Hermite $m=6$, $s=0.134$),
against at most $0.12$ for the safe pair $(0.3,0.7)$ with $m=6$.

\begin{remark}[Gaussian weights]\label{rem:gaussresonance}
The unsafe sets depend on the weight. With the Gaussian-damped weight and $c=2$ the embedded
variant has the sign structure $\psi_1>0$, $O<0$ and single zeros $s_\psi<s_E$ of $\psi_2$
and $E$ on $(0,\frac12)$ ($s_\psi=0.352$--$0.356$, $s_E\approx0.42$, verified on a grid for
$m=3,\dots,8$), so its unsafe set is the whole band $[s_\psi,\frac12)$: the constant mode for
$s\in(s_\psi,s_E)$ and the sawtooth mode for $s\ge0.425$. There the criterion
$s_1<s_\psi<1-s_\psi<s_2$ is sharp for asymmetric pairs too: for $(0.15,0.55)$ and $m=4,6$, layer solves
near the predicted $\omega^*$ are $9\cdot10^{10}$--$3\cdot10^{11}$ times worse than at Gauss points (\src{E18 with
\texttt{SWIMLS\_WEIGHT=gauss}}). The Hermite
variant has no constant-mode resonance with that weight ($R_a\equiv1$ and $\psi_1O<0$). The
bump weight at small supports thus trades one wide band for narrow ones, with much milder
amplification.
\end{remark}

\begin{remark}[Scope]
Proposition~\ref{prop:constant} covers the real axis $\theta\in\{0,\pi\}$; complex $\theta$
(the boundary modes of Section~\ref{sec:modes}) and other real $\theta$ are checked
numerically through the margin.
\end{remark}

\section{Practical rules}\label{sec:rules}

The analysis of Sections~\ref{sec:parity}--\ref{sec:resonance} translates into a short list of
rules. Every condition below concerns the unit grid only, so it can be checked once for a
choice of $(m,\alpha,c,s_1,s_2)$ and the weight, independently of the problem.

\begin{table}[ht]
\centering\small
\caption{Supports $c=\delta/h$ for the bump weight in 1-D, and non-zero entries per
collocation row. On a $0.25$ grid starting at $1.25$, the smallest $c$ that works in the
solver (all four test cases solve with a finite error; the failures below it are local fits
rejected by the double-precision solver, reported as such) is the smallest that meets the end
count \eqref{eq:endcount} at Gauss points, for both variants and $m=3,\dots,8$. The
within-a-factor-two choice that E21 also prints is a different criterion and is not used here. The table takes that value, except for the embedded variant with
$m=5$ ($c=1.5$, $8$--$80$ times more accurate in every test of the archived run; the largest
factor, at the round-off floor on the Robin problem with $n=257$, depends on the machine: a rerun
elsewhere gave $13$) and $m=7$ ($c=2.25$, up to $7$ times
more accurate near the round-off floor); Hermite $m=6$ gains a similar factor at $c=3.5$ only at
the floor ($n=257$) and is kept at $3$. \src{E21}}\label{tab:support}
\begin{tabular}{@{}lcccccc@{}}
\toprule
$m$ & 3 & 4 & 5 & 6 & 7 & 8 \\
\midrule
Hermite, $c$ (non-zeros) & 1.25 (6) & 2.0 (8) & 2.0 (8) & 3.0 (12) & 3.0 (12) & 4.0 (16) \\
embedded, $c$ (non-zeros) & 1.25 (6) & 1.25 (6) & 1.5 (6) & 2.0 (8) & 2.25 (10) & 2.0 (8) \\
\bottomrule
\end{tabular}
\end{table}

\begin{enumerate}[label=\textbf{R\arabic*.},leftmargin=*]
\item \emph{Degree, variant and support.} Use $m\ge3$, so that the second derivative of the
  approximant is not flat at the nodes, and even $m$ to benefit from the parity rule. Use a
  compactly supported weight; with the bump, take $c$ from Table~\ref{tab:support}, or in
  general the smallest $c>1$ that meets the end count \eqref{eq:endcount}, which is necessary
  and in our tests sufficient on uniform grids. A support that meets the interior count but not
  the end count fails at the ends. On non-uniform grids take one step more where the count is
  tight (embedded $m=4$: $c=1.5$; Remark~\ref{rem:nonuniform}). The embedded variant ($\alpha=4$, data $y,y',y''$ with $y''$ from the
  equation) costs nothing in unknowns, needs a smaller support, and is $3.3$--$7.7$ times more
  accurate than the Hermite variant on the Robin problem and $1.2$--$3.3$ times on the layer
  problem once the layer is resolved (Section~\ref{sec:numerics}).
\item \emph{Collocation points.} Use a symmetric pair $s_2=1-s_1$; any symmetric pair gives
  an error $O(h^m)$ for even $m$ under Assumptions~\ref{ass:local}--\ref{ass:det}
  (Corollary~\ref{cor:parity}; at even $m$ this is $\beta=0$), Gauss points are not needed; an
  asymmetric pair leaves an $h^{m-1}$ term in general. Avoid
  the unsafe set $U$ of Proposition~\ref{prop:constant}, which for the bump weight consists of
  narrow sampled bands (Table~\ref{tab:unsafe}); Gauss points and $(\frac13,\frac23)$ are safe for
  every entry of Table~\ref{tab:support} (no singularity at $\theta=0,\pi$ for any $\omega>0$; other
  $\theta$ only by sampled margins). For another weight or support, recompute $U$ from the
  unit-grid sums of Section~\ref{sec:resonance}.
\item \emph{Stability checks.} Check (S1)--(S2) and $\operatorname{wind}\det b=0$ on the unit
  grid (Theorems~\ref{thm:A2} and~\ref{thm:finite}); both are inexpensive. Symmetric pairs satisfying (S1)--(S2) have winding number $0$
  (Proposition~\ref{prop:symmetric}); pairs with both
  points on one side of $\frac12$ often have a non-zero winding number in the Hermite variant
  and are then unstable for every square end treatment (Corollary~\ref{cor:index}).
\item \emph{Ends.} With symmetric points satisfying (S1)--(S2) the winding number is $0$, and with
  mirror-image closures the two ends are equivalent (Proposition~\ref{prop:symmetric}), and no boundary trouble was observed. If asymmetric points
  are unavoidable, check the winding number; if it is not zero, enough extra least-squares rows
  in the end interval that carries the kernel (at least its dimension, acting injectively on the
  half-line kernel; one row sufficed in the example of Section~\ref{sec:modes}) remove the obstruction, and oversampling
  everywhere (three points per interval) brings the error within $8$ times that of symmetric
  points (Section~\ref{sec:modes}). Oversampling does not restore the even-$m$ order of an
  asymmetric pair.
\item \emph{Arithmetic.} Evaluate $\phi'$ and $\phi''$ in projector form, with the complete QR
  factorisation of the weighted local matrix. With the bump weight no cutoff is needed: rows
  outside the support vanish exactly. (With the Gaussian weight, drop a node's rows only when
  $w\,(1+|z|)^{2m}$ is below about $10^{-32}$, $z$ the scaled distance; a weight-only cutoff
  drops influential far rows.) Past the round-off floor the error grows, roughly like
  $\varepsilon_{\rm mach}h^{-2}$, because the $O(h^{-2})$ entries of each collocation row cancel
  almost completely; keeping the matrix entries in extended precision removes the growth
  (Section~\ref{sec:numerics}). For the embedded variant with $m=6$ the float64 error is
  $6.0\cdot10^{-12}$ at $n=257$ and $9.5\cdot10^{-12}$ at $n=513$; with the same entries
  computed in 40-digit arithmetic and kept in long double it is $3.3\cdot10^{-15}$ and
  $6.9\cdot10^{-15}$. \src{E14}
\end{enumerate}

\section{Numerical experiments}\label{sec:numerics}

\paragraph{Setting.} Unless stated otherwise: the bump weight with the supports of
Table~\ref{tab:support}, Gauss points, uniform nodes, and the maximum nodal error. The 1-D
problems are a Robin problem with variable coefficients and a smooth solution, and the layer
problem $-\varepsilon y''+y=f$ with layers at both ends. The 2-D experiments solve
$\Delta u=f$ with $u=\sin(2x+1)\cosh y$ on the square $[0,1]^2$ and the unit disk, with
compact supports given by a tensor-product bump of half-width $1.75h$ ($m=4$) or $2.25h$
($m=6$), enlarged near the boundary. All experiments are scripts in the repository
\cite{swimlsbvps} (release arxiv-v1, tagged at submission); the source of every number is tagged: E$k$ refers to its
folder \texttt{experiments/} and Q-E$k$ to its folder \texttt{numerics/}.

\paragraph{The 1-D test problems.} \emph{Robin:} $(1+x)y''+xy'-2y=f$ on $[0,1]$ with
$y(0)-y'(0)=-3$ and $y(1)+y'(1)=e(2\sin3+3\cos3)$, $f$ chosen so that the exact solution is
$y=e^x\sin3x$ (variable coefficients, a Robin condition at each end). \emph{Layer:}
$-\varepsilon y''+y=f$ on $[0,1]$ with $y(0)=2$, $y(1)=0$ and the exact solution
$y=\bigl(e^{-x/\sigma}+e^{-(1-x)/\sigma}\bigr)/\bigl(1+e^{-1/\sigma}\bigr)+\cos\pi x$,
$\sigma=\sqrt\varepsilon$, which has a boundary layer of width $\sigma$ at each end; $\varepsilon=10^{-3}$
unless stated. (\texttt{swimls\_bvp/problems.py}: \texttt{problem\_robin}, \texttt{problem\_layer}.)

\paragraph{The boundary rule.} Near the boundary a point may see too few nodes (for interpolating
MLS this is noted in \cite[Sec.~2.7]{NetuzhylovThesis}, where the support is enlarged near the boundary
or points are added outside the domain, and in \cite{NetuzhylovSonarYomsatieankul2007}, which adds ghost
points). The rule enlarges
the support of an evaluation point, for all its rows at once (so that every row stays exact on
$\Pi_m$), by the factor $1.15$ starting from the support $\delta$ of Table~\ref{tab:support} (2-D: $1.75h$ or
$2.25h$), as long as its local least-squares fit has fewer than $1.5\dim\Pi_m$ rows, is rank
deficient, or has a local Gram matrix of condition number above $10^{8}$, up to $4\delta$. For a circular
bump the radius grows; for the tensor bump only the half-widths along the axes in which the support
crosses the boundary of the bounding box of the domain (both if none does). The basis scale stays
$\delta$. The rule is used in 2-D and 3-D throughout; in 1-D the end count of Table~\ref{tab:support}
makes it unnecessary for collocation, and ``single support'' below means that it is not applied
(\src{Q-E9}). It selects the radius pointwise, so the reconstruction is not smooth across the points where
the radius jumps (Proposition~\ref{prop:lower} covers the single support, not this rule).

\subsection{Orders and the parity rule}
Table~\ref{tab:orders} shows the nodal errors. Even $m$ gives order $m$ and odd $m$ order
$m-1$ (\src{E4}, $m=3,\dots,8$, Gauss and $(\frac13,\frac23)$; with four Gauss points and least
squares the same up to $m=7$, while for $m=8$ the errors reach a floor near $10^{-10}$, about
$1000$ times above that of the square system, before order $8$ shows), and
asymmetric points give order $m-1$ for every $m$ (\src{E7}): the parity rule. The predicted
leading term $-h^{m-1}\beta v$ matches the measured error wherever $\beta\ne0$: the relative
deviation decreases with $h$ before the round-off floor, to $0$--$11\%$ at the finest grid
($35\%$ for Hermite $m=5$ at $(\frac13,\frac23)$, still decreasing); and $\beta$ vanishes to
$3\cdot10^{-13}$ at symmetric points for even $m$ (\src{E8}). On the Robin problem the embedded variant is $3.3$--$4.3$ ($m=4$) to
$7.4$--$7.7$ ($m=6$) times more accurate than the Hermite variant at equal $n$, on the layer problem
$1.2$--$3.3$ times once the layer is resolved (on the coarsest grids it can be up to $4$ times
worse); its approximant satisfies the equation exactly at the nodes, where the
residual of the Hermite variant stays at $7\cdot10^{-7}$ (\src{E2}).

\begin{table}[ht]
\centering\small
\caption{Nodal errors, bump weight, Gauss points, supports of Table~\ref{tab:support}. The
order is the last one before the round-off floor. \src{E1}}\label{tab:orders}
\begin{tabular}{@{}lrrrrrr@{}}
\toprule
 & $n=17$ & $n=33$ & $n=65$ & $n=129$ & $n=257$ & order \\
\midrule
\multicolumn{7}{@{}l}{\emph{Robin problem}}\\
OSC (cubic) & $3.6\cdot10^{-6}$ & $2.2\cdot10^{-7}$ & $1.4\cdot10^{-8}$ & $8.7\cdot10^{-10}$ & $5.4\cdot10^{-11}$ & 4.0 \\
Hermite $m=4$ & $1.8\cdot10^{-5}$ & $1.0\cdot10^{-6}$ & $6.0\cdot10^{-8}$ & $3.6\cdot10^{-9}$ & $2.3\cdot10^{-10}$ & 4.0 \\
Hermite $m=6$ & $3.3\cdot10^{-7}$ & $5.3\cdot10^{-9}$ & $8.4\cdot10^{-11}$ & $2.2\cdot10^{-11}$ & $1.2\cdot10^{-10}$ & 6.0 \\
embedded $m=4$ & $4.5\cdot10^{-6}$ & $2.8\cdot10^{-7}$ & $1.8\cdot10^{-8}$ & $1.1\cdot10^{-9}$ & $1.4\cdot10^{-10}$ & 4.0 \\
embedded $m=6$ & $4.3\cdot10^{-8}$ & $7.2\cdot10^{-10}$ & $1.1\cdot10^{-11}$ & $1.9\cdot10^{-12}$ & $6.0\cdot10^{-12}$ & 6.0 \\
embedded $m=8$ & $7.1\cdot10^{-11}$ & $2.8\cdot10^{-13}$ & $2.7\cdot10^{-13}$ & $5.9\cdot10^{-12}$ & $1.7\cdot10^{-11}$ & 7.7 \\
\multicolumn{7}{@{}l}{\emph{layer, $\varepsilon=10^{-3}$}}\\
OSC (cubic) & $1.3\cdot10^{-3}$ & $8.8\cdot10^{-5}$ & $5.2\cdot10^{-6}$ & $3.2\cdot10^{-7}$ & $2.0\cdot10^{-8}$ & 4.0 \\
Hermite $m=4$ & $5.8\cdot10^{-3}$ & $8.9\cdot10^{-4}$ & $6.7\cdot10^{-5}$ & $3.4\cdot10^{-6}$ & $1.3\cdot10^{-7}$ & 4.7 \\
Hermite $m=6$ & $7.3\cdot10^{-4}$ & $7.1\cdot10^{-5}$ & $2.6\cdot10^{-6}$ & $4.9\cdot10^{-8}$ & $6.1\cdot10^{-10}$ & 6.3 \\
embedded $m=4$ & $4.3\cdot10^{-3}$ & $4.1\cdot10^{-4}$ & $2.7\cdot10^{-5}$ & $1.7\cdot10^{-6}$ & $1.1\cdot10^{-7}$ & 4.0 \\
embedded $m=6$ & $1.3\cdot10^{-3}$ & $6.1\cdot10^{-5}$ & $1.2\cdot10^{-6}$ & $1.5\cdot10^{-8}$ & $2.3\cdot10^{-10}$ & 6.1 \\
embedded $m=8$ & $4.9\cdot10^{-5}$ & $7.0\cdot10^{-7}$ & $3.8\cdot10^{-9}$ & $1.3\cdot10^{-11}$ & $8.8\cdot10^{-14}$ & 8.2 \\
\bottomrule
\end{tabular}

\end{table}

\begin{figure}[ht]
\centering
\includegraphics[width=\textwidth]{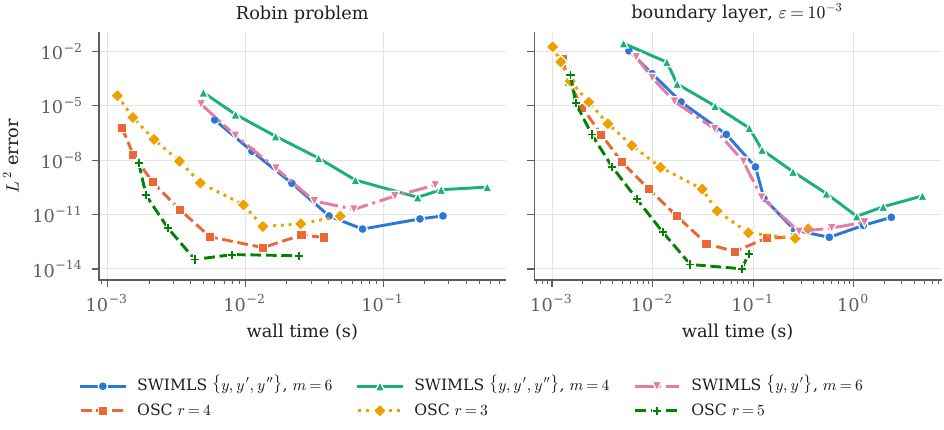}\\[1ex]
\includegraphics[width=\textwidth]{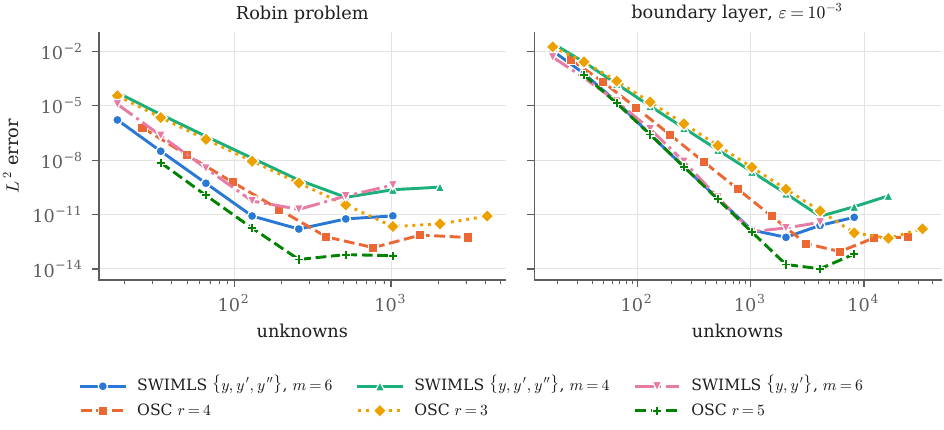}
\caption{1-D $L^2$ error against wall time (top) and unknowns (bottom), Robin and layer
problems: SWIMLS collocation and OSC of degree $r=3,4,5$. \src{Q-E10}}\label{fig:osc}
\end{figure}

\paragraph{Against orthogonal spline collocation.} Table~\ref{tab:osc} and
Figure~\ref{fig:osc} compare with orthogonal spline collocation (OSC) by $C^1$ piecewise
polynomials of degree $r=3,4,5$ at Gauss points (\src{Q-E10}); cubic OSC has the same unknowns
as SWIMLS. At $10^{-10}$, SWIMLS with the embedded variant and $m=6$ needs $4.5$--$5.2$ times
fewer unknowns than cubic OSC, $1.6$--$1.9$ times fewer than $r=4$, and $1.0$--$1.3$ times as
many as $r=5$. OSC is nevertheless the stronger method in 1-D: at $10^{-10}$ it is about $4$ times
faster in wall time with $r=3$ and $10$--$20$ times with $r=4,5$ (the SWIMLS assembly is plain Python and the OSC assembly vectorized, so part of this is
implementation), it superconverges at the nodes, and its round-off floor is $6$--$11$ times
lower for $r=4$ and about $50$ times lower for $r=5$. The case for SWIMLS is therefore not
efficiency against OSC in 1-D, but that the same construction, with Hermite data and no mesh
and no quadrature, carries over to nodes on a disk (Section~\ref{sec:2d}), where OSC in its
standard form, a tensor-product method on rectangles, does not apply directly.

\begin{table}[ht]
\centering
\caption{1-D, SWIMLS collocation (bump weight, supports of Table~\ref{tab:support}, Gauss
points; $\{y,y',y''\}$ is the embedded variant) against OSC of degree $r$: wall time,
unknowns, non-zeros per row and non-zeros of the factor ($L+U$ of the sparse LU factorization) to reach
$L^2$ errors $10^{-8}$ and $10^{-10}$, and the best $L^2$ and nodal errors. \src{Q-E10}}\label{tab:osc}
\resizebox{\textwidth}{!}{\begin{tabular}{lrrrrrrrrrr}
\toprule
method & $t_{10^{-8}}$ (s) & unknowns & nnz/row & factor & $t_{10^{-10}}$ (s) & unknowns & nnz/row & factor & best $L^2$ & best nodal \\
\midrule
\multicolumn{11}{l}{\emph{Robin problem}} \\
SWIMLS $\{y,y',y''\}$, $m=4$ & 0.036 & 139 & 6 & 1\,236 & 0.17 & 496 & 6 & 4\,452 & $8.9\cdot10^{-11}$ & $1.4\cdot10^{-10}$ \\
SWIMLS $\{y,y',y''\}$, $m=6$ & 0.013 & 41 & 8 & 407 & 0.028 & 87 & 8 & 865 & $1.6\cdot10^{-12}$ & $1.8\cdot10^{-12}$ \\
SWIMLS $\{y,y'\}$, $m=4$ & 0.051 & 173 & 8 & 1\,725 & -- & -- & -- & -- & $1.3\cdot10^{-10}$ & $1.6\cdot10^{-10}$ \\
SWIMLS $\{y,y'\}$, $m=6$ & 0.014 & 56 & 11 & 780 & 0.029 & 118 & 12 & 1\,652 & $1.9\cdot10^{-11}$ & $2.2\cdot10^{-11}$ \\
OSC $r=3$ & 0.0033 & 126 & 4 & 751 & 0.0074 & 395 & 4 & 2\,362 & $2.2\cdot10^{-12}$ & $3.6\cdot10^{-12}$ \\
OSC $r=4$ & 0.0016 & 57 & 5 & 390 & 0.0027 & 140 & 5 & 969 & $1.5\cdot10^{-13}$ & $4.8\cdot10^{-14}$ \\
OSC $r=5$ & 0.0017 & 34 & 6 & 263 & 0.0019 & 67 & 6 & 531 & $3.3\cdot10^{-14}$ & $5.8\cdot10^{-15}$ \\
\midrule
\multicolumn{11}{l}{\emph{boundary layer, $\varepsilon=10^{-3}$}} \\
SWIMLS $\{y,y',y''\}$, $m=4$ & 0.17 & 711 & 6 & 5\,062 & 0.58 & 2\,233 & 6 & 16k & $8.0\cdot10^{-12}$ & $2.8\cdot10^{-11}$ \\
SWIMLS $\{y,y',y''\}$, $m=6$ & 0.092 & 224 & 8 & 2\,237 & 0.13 & 493 & 8 & 4\,930 & $5.6\cdot10^{-13}$ & $9.2\cdot10^{-13}$ \\
SWIMLS $\{y,y'\}$, $m=4$ & 0.19 & 730 & 8 & 7\,296 & 0.67 & 2\,407 & 8 & 24k & $1.2\cdot10^{-11}$ & $3.6\cdot10^{-11}$ \\
SWIMLS $\{y,y'\}$, $m=6$ & 0.078 & 250 & 12 & 3\,502 & 0.12 & 505 & 12 & 7\,066 & $1.1\cdot10^{-12}$ & $5.0\cdot10^{-12}$ \\
OSC $r=3$ & 0.0097 & 819 & 4 & 4\,909 & 0.035 & 2\,587 & 4 & 16k & $4.9\cdot10^{-13}$ & $5.5\cdot10^{-13}$ \\
OSC $r=4$ & 0.0048 & 371 & 5 & 2\,587 & 0.011 & 929 & 5 & 6\,494 & $9.1\cdot10^{-14}$ & $3.5\cdot10^{-14}$ \\
OSC $r=5$ & 0.0036 & 225 & 6 & 1\,788 & 0.0066 & 483 & 6 & 3\,859 & $1.0\cdot10^{-14}$ & $4.0\cdot10^{-15}$ \\
\bottomrule
\end{tabular}
}
\end{table}

\subsection{Round-off floor}
The floor lies at $10^{-11}$--$10^{-12}$ for $m=6$ and at $3\cdot10^{-13}$ for embedded $m=8$
(Table~\ref{tab:orders}). Past it the error grows, roughly like $\varepsilon_{\rm mach}h^{-2}$ (factors $1.4$--$5$ per
halving of $h$, with outliers): the
entries of a collocation row are $O(h^{-2})$ and cancel almost completely, so their float64
errors are amplified. The floor is set mainly by the float64 evaluation of the entries: with
the complete entries computed in $40$-digit arithmetic and only stored in float64 the error
drops $14$--$520$ times (Hermite $m=6$, $n=257$: $1.2\cdot10^{-10}\to2.3\cdot10^{-13}$;
embedded: $6.0\cdot10^{-12}\to9.8\cdot10^{-14}$), and keeping them in long double gains a
further $9$--$250$ times, down to $3\cdot10^{-15}$ (\src{E14}). Computing only the shape
functions in $40$ digits, with the operator assembled in float64, helps less (up to $7$
times, \src{E3}).

\subsection{Layers, closures and meshes}
On the layer problem with $\varepsilon=10^{-3}$ the errors decrease monotonically, and all
schemes approach their asymptotic order once the layer is resolved, $h\lesssim\sqrt\varepsilon$
(Table~\ref{tab:orders}).
Resonances (Section~\ref{sec:resonance}) occur only for points in the unsafe bands, and the
layer solves at the predicted $\omega^*$ are $75$--$5.8\cdot10^3$ times worse than at Gauss
points (\src{E22}). The boundary enlargement used in 2-D gains nothing for 1-D collocation
with the supports of Table~\ref{tab:support}: the single support is fastest or within about
$10\%$ at $10^{-8}$ and $10^{-10}$ in every case but one: for the Hermite variant with $m=4$ on
the Robin problem the single support stops at $1.3\cdot10^{-10}$, and only the rule reaches
$10^{-10}$ (Table~\ref{tab:rule1d}, \src{Q-E9}). Boundary closures and non-uniform
meshes are discussed in
Sections~\ref{sec:modes} and Remark~\ref{rem:nonuniform}.

\subsection{Collocation versus Galerkin on the same trial space}\label{sec:galerkin}
A natural objection to collocation is that Galerkin methods on the same trial space are
better founded. We compared, on the same SWIMLS trial space and the same compact supports,
the strong-form Galerkin method: the residual of the equation is tested against the shape
functions of the free unknowns, on $G$ Gauss points per interval ($G\times G$ per cell in 2-D;
details in Appendix~\ref{app:galerkin}). It needs second derivatives of the trial functions,
like collocation, but no boundary terms. All numbers are from the folder \texttt{numerics/}
of \cite{swimlsbvps}.
\begin{itemize}
\item \emph{1-D} (Table~\ref{tab:gal1d}, \src{Q-E8}, supports of Table~\ref{tab:support}). Collocation is the
  fastest method at every target ($10^{-6}$, $10^{-8}$, $10^{-10}$, Robin and layer problems,
  $m=4,6$), $1.1$--$2.1$ times ahead of the best strong form, with the fewest non-zero entries
  per row. The strong form with $G=4$ needs $1.5$--$1.6$ times fewer nodes for the embedded
  variant with $m=4$ and $1.2$ times fewer with $m=6$, at $1.5$--$1.75$ times the non-zeros per
  row. $G=2$ reproduces collocation (when its square test matrix is non-singular, Appendix~\ref{app:galerkin}).
\item \emph{Square, same support} ($3.0h$ for both, Table~\ref{tab:galsquare}, \src{Q-E7d}). The strong form needs about
  $20\%$ fewer unknowns at a given error, but takes $2.5$--$2.8$ times the time, with three times
  the non-zeros per row and $1.6$ times as many non-zeros stored by its factorization ($L+U$ of an LU
  factorization against $L$ of a Cholesky factorization; factor against factor, about $0.8$ times); its best error is $1.7\cdot10^{-13}$
  against $2.4\cdot10^{-14}$ for collocation.
\item \emph{The boundary enlargement} (Tables~\ref{tab:galsquare} and~\ref{tab:galrule}, \src{Q-E7c}). With supports that grow near the
  boundary, the strong form stalls at $2.6\cdot10^{-12}$, while collocation is unaffected:
  a support that jumps between neighbouring quadrature points makes the trial space
  non-smooth across them, which only an integral method sees. In 1-D the same enlargement
  makes the strong form $45$--$580$ times worse.
\item \emph{Disk} (Table~\ref{tab:galdisk}, \src{Q-E7b}). The quadrature must resolve the compact shape functions below
  the scale $h$: a background quadrature on the curved P3 mesh converged only one level finer
  than $h$, with $62$--$118$ quadrature points per node. The strong form is then $19$--$28$
  times slower than collocation at $10^{-8}$ and $10^{-10}$, and slower than P3 finite elements
  at every target.
\end{itemize}
The weak form, compared in 1-D with the same bump weight (Table~\ref{tab:weak1d}, \src{Q-E16}), is more
accurate per node but not faster. At equal $n$ ($9$--$129$), integrated almost exactly, it is up to $650$ times more
accurate than embedded collocation with the single support, the ratio falling as $n$ grows; at worst
(smooth problem, $m=6$) it is only $1.3$ times more accurate on the Hermite space and $2$ times less
accurate on the embedded space. With variationally consistent integration (VCI)
\cite{ChenHillmanRuter2013} on the Hermite space it is $3.7$--$17$ times more accurate; on the embedded
space VCI has no edge. At equal time collocation is level or ahead: to reach
$10^{-8}$ and $10^{-10}$ the best Galerkin method (always VCI on the Hermite space) takes $0.85$--$1.74$ times
the time of embedded single-support collocation and $1.05$--$1.74$ times that of the best collocation,
which is faster in all eight cases, with $2.2$--$3.2$ times fewer non-zeros per row (Table~\ref{tab:weak1d}). The weak form needs
settings that collocation does not. It cannot use the boundary rule: the shape functions become
discontinuous and it stalls at $10^{-3}$--$10^{-5}$. It therefore runs at the smallest support at which
every local fit is solvable, $0.25h$ larger than in Table~\ref{tab:support} except for the embedded
variant with $m=4$, because, unlike collocation, it evaluates the trial space between an end node and
the first collocation point. Near-exact integration needs $64$--$96$ Gauss points per interval in most
cases, because the support edges, where the bump is not analytic, fall inside the node intervals. These
choices, the quadrature count chosen per case and a VCI rule tuned on the test problems all favour
Galerkin. With the Gaussian weight the picture was similar (\src{Q-E2, Q-E3}). Collocation is the method
for the trial spaces, quadrature settings and targets tested here:
strong-form Galerkin on this space does not pay for its quadrature, and weak-form Galerkin buys accuracy
per node with wider rows and heavier quadrature and at best matches collocation in time.

\subsection{Two dimensions}\label{sec:2d}
\paragraph{The 2-D scheme.} The unknowns are $u$ and $\nabla u$ at the nodes; the data of
the embedded variant add $\Delta u=f$. As in 1-D (Section~\ref{sec:scheme}), the weight exponent is
$\alpha=2$ for the Hermite variant and $\alpha=4$ for the embedded one, so that every datum is reproduced
at its node \cite{paper1}. The trial space is the 2-D SWIMLS interpolant of
\cite{paper1} with the tensor bump. Nodes: on the square a Cartesian grid; on the disk the
Cartesian grid of spacing $h$ inside the disk (nodes closer than $0.3h$ to the circle
dropped) plus nodes on the circle at spacing about $h$; no mesh and no cut cells. The equation
is collocated on a cloud of spacing $h/2$, so there are more equations than unknowns, and the
boundary data are imposed as hard constraints at the boundary nodes; the least-squares system
is solved by the semi-normal equations with a sparse Cholesky factorization and iterative
refinement. Sections~\ref{sec:parity}--\ref{sec:resonance} are 1-D results and do not cover
this scheme as it stands. The 2-D and 3-D experiments are a proof of concept against mesh-based
baselines (finite differences and finite elements of several degrees) on smooth Poisson problems;
a comparison with other meshfree collocation methods, such as RBF finite differences with
polynomials, is left to future work.

\begin{figure}[ht]
\centering
\includegraphics[width=\textwidth]{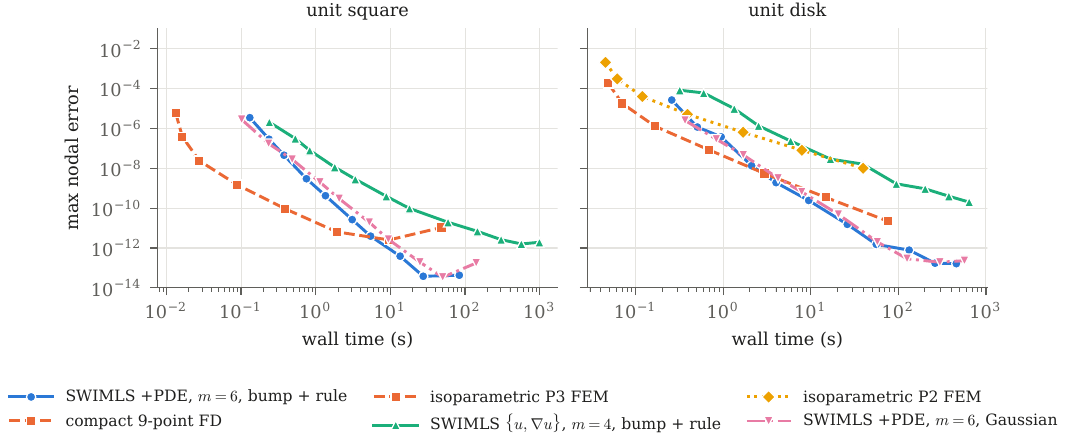}\\[1ex]
\includegraphics[width=\textwidth]{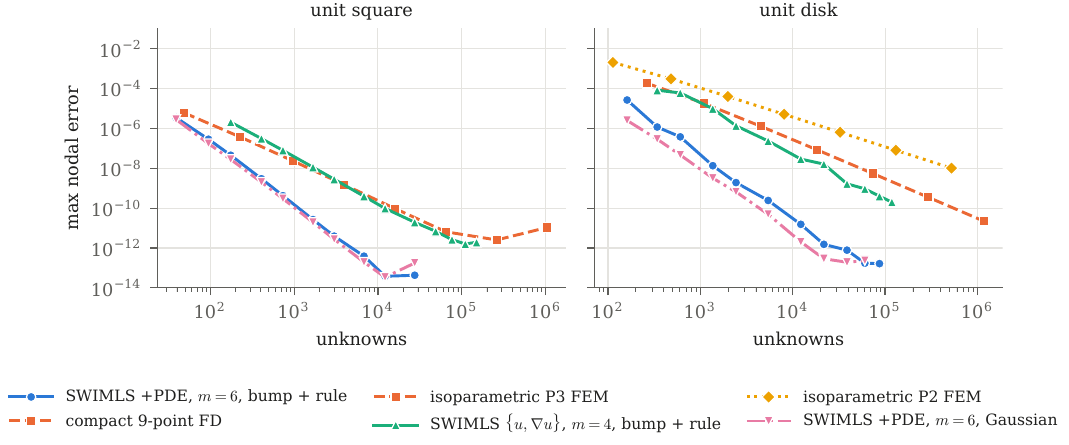}
\caption{2-D maximum nodal error against wall time (top) and unknowns (bottom) on the square
and the disk: SWIMLS with the tensor bump and the boundary rule ($m=4,6$) and with the
Gaussian weight ($m=6$), the compact 9-point finite-difference scheme, and isoparametric P2 and
P3 finite elements. \src{Q-E6}}\label{fig:2d}
\end{figure}

\paragraph{Error versus work.} On the square we compare with the compact 9-point finite-difference scheme, on the disk with
isoparametric P2 and P3 finite elements, by wall time to a target error (sparse Cholesky for
all; the SWIMLS assembly is plain Python and dominates its time, the baselines are vectorized,
so wall time favours the baselines); Figure~\ref{fig:2d}. \src{Q-E6}

\begin{table}[ht]
\centering\footnotesize
\resizebox{\textwidth}{!}{\begin{tabular}{lrrrrrrrr}
\hline
 & \multicolumn{4}{c}{run above $10^{-10}$} & \multicolumn{4}{c}{run at or below $10^{-10}$} \\
method & unknowns & $e_{\rm fix}$ & $t$ (s) & & unknowns (cond.) & $e_{\rm fix}$ & $t$ (s) & $t_{10^{-10}}$ nodal / fixed (s)\\
\hline
SWIMLS $m{=}6$ + PDE & 5\,422 & $2.7\cdot10^{-10}$ & 1.37 & & 12\,230 & $1.7\cdot10^{-11}$ & 3.19 & 1.8 / 1.85 \\
P3 (NGSolve) & 133\,732 & $1.5\cdot10^{-9}$ & 6.04 & & 508\,231 (395\,023) & $9.7\cdot10^{-11}$ & 16.1 & 29.7 / 15.9 \\
P4 & 15\,119 & $4.6\cdot10^{-9}$ & 0.21 & & 61\,959 (38\,574) & $9.4\cdot10^{-11}$ & 0.891 & 1.39 / 0.872 \\
P5 & 4\,826 & $8.9\cdot10^{-9}$ & 0.05 & & 23\,686 (12\,196) & $6.9\cdot10^{-11}$ & 0.269 & 0.483 / 0.237 \\
P6 & 6\,979 & $4.1\cdot10^{-10}$ & 0.108 & & 34\,168 (15\,018) & $1.5\cdot10^{-12}$ & 0.593 & 0.212 / 0.166 \\
P7 & 2\,290 & $5.0\cdot10^{-9}$ & 0.0256 & & 9\,528 (3\,588) & $1.1\cdot10^{-11}$ & 0.0815 & 0.0715 / 0.0536 \\
P8 & 3\,005 & $6.6\cdot10^{-10}$ & 0.0213 & & 12\,473 (4\,157) & $7.1\cdot10^{-13}$ & 0.095 & 0.0357 / 0.0322 \\
$p$-version, maxh 0.5 & 1\,563 & $5.5\cdot10^{-10}$ & 0.011 & & 1\,867 (382) & $7.7\cdot10^{-11}$ & 0.0129 & 0.0133 / 0.0126 \\
P3 (skfem) & 294\,145 & $4.6\cdot10^{-10}$ & 15.2 & & 1\,178\,113 & $2.9\cdot10^{-11}$ & 78.8 & 32 / 37.8 \\
\hline
\end{tabular}
}
\caption{Disk: the runs bracketing the error $10^{-10}$ (maximum error $e_{\rm fix}$ on the common
set of $2\cdot10^4$ points) and the time to $10^{-10}$ obtained by log-log interpolation between them,
for the maximum nodal error and for $e_{\rm fix}$. Unknowns: total (after static condensation).
SWIMLS assembly compiled, NGSolve and skfem as stated in the text, one thread; $t$ is total wall time
including meshing and assembly. \src{Q-E12}}\label{tab:e12}
\end{table}
\begin{itemize}
\item \emph{Square.} Finite differences are $5$--$14$ times faster at $10^{-6}$--$10^{-10}$, but
  SWIMLS with the equation-defined datum and $m=6$ needs $14$ times fewer unknowns at
  $10^{-10}$ ($1131$ against $15607$), and reaches $3.8\cdot10^{-14}$ where finite
  differences stop at $2.5\cdot10^{-12}$. The degree $m=4$ is not competitive.
\item \emph{Disk} (nodes, no mesh). SWIMLS with $m=6$ reaches $10^{-10}$ in
  $13.1$ s against $31$ s for P3, with $78$ times fewer unknowns and a $12$ times smaller
  factor, and reaches $1.6\cdot10^{-13}$ (at $n\approx161$, $262$ s, $1.1$ GB, \src{Q-E6}; the separate
  run of Table~\ref{tab:galdisk} reaches it at $n=193$ in $459$ s) where P3 stops
  at $2.2\cdot10^{-11}$ within $7$ GB. These times are those of a plain-Python SWIMLS assembly
  against vectorized baselines. With a compiled assembly and against a tuned high-order finite
  element solver (NGSolve: curved elements of degree $p$, static condensation, sparse Cholesky),
  all on one thread of the same laptop, the times to $10^{-10}$ (log-log interpolation between the
  bracketing runs of Table~\ref{tab:e12}) are, for the maximum nodal error and for the maximum
  error on a common set of $2\cdot10^4$ points of the disk of radius $0.98$ shared by all methods:
  SWIMLS with $m=6$ $1.8$ and $1.85$ s with $7050$ and $7242$ unknowns; P3 elements $29.7$ and $15.9$ s
  with $8.4\cdot10^5$ ($6.5\cdot10^5$ after static condensation) and $5.0\cdot10^5$ ($3.9\cdot10^5$)
  unknowns; P4 $1.39$ and $0.87$ s; P5 $0.48$ and $0.24$ s; P8 $0.036$ and $0.032$ s; the
  $p$-version on a coarse mesh $0.013$ s. All reach $10^{-13}$--$10^{-14}$ (SWIMLS $9.4\cdot10^{-14}$).
  On this smooth problem SWIMLS is thus $16.5$ times faster than P3 by the nodal error, with $119$
  times fewer unknowns ($93$ after static condensation), and $8.6$ times faster by the error on the
  common set, with $69$ ($54$) times fewer; these are interpolated estimates from one benchmark.
  It is up to about twice as slow as P4, and slower than
  P5 and above and than the $p$-version. The common set stops at radius $0.98$ and does not probe the
  last boundary layer. \src{Q-E12}
\item \emph{The weight.} The Gaussian-damped weight reaches the same floor on the disk
  ($1.9$--$2.3\cdot10^{-13}$) with rows of about $200$ entries, against $47$ for the tensor
  bump, and needs more than twice the memory. A circular bump of radius $2h$ is $22$ times
  sensitive to the position of the collocation points relative to the nodes, because the
  disc contains only $11$--$14$ lattice nodes, a near-minimal and offset-dependent set for
  degree $6$; the tensor bump always contains a full $4\times4$ to $5\times5$ sub-grid and
  is insensitive (at most $1.1$ times; Table~\ref{tab:placement}, \src{Q-E6b, Q-E6c}).
\item \emph{The embedded variant} is, at $m=6$ and equal $n$, $1.3$--$2$ times more accurate
  than the Hermite variant with Robin data and a resolved layer ($\varepsilon=10^{-3}$), and
  $1.9$--$5$ times with Dirichlet data ($1.5$--$2.5$ at equal time in these three cases); on
  sharper layers the ratio ranges from $1$ to $5$. At $m=4$ it gains up to $2.3$ times with Robin
  data and the resolved layer, and loses on the sharper layers and with Dirichlet data, where the
  Hermite variant has an observed order of about $4.9$ between $n=33$ and $n=65$, against about $4.0$
  for the embedded variant; with Robin data both are at about $4.0$ (Table~\ref{tab:emb2d}, \src{Q-E11}).
  The two variants differ in the weight exponent ($\alpha=2$ and $4$) as well as in the Laplacian
  datum. The interpolation theory of \cite{paper1} gives the same order $m+1$ for both data
  sets, but equal order allows different error constants and cancellations; our one-dimensional
  theory does not cover the difference, and we leave it open.
  The 2-D gain is well below the 1-D gain on the Robin problem (about $7.7$ at $m=6$,
  Table~\ref{tab:orders}) and comparable to the 1-D gain on the layer problem ($1.2$--$3.3$).
\end{itemize}

\begin{table}[ht]
\centering
\caption{Disk, $m=6$: maximum nodal error on two collocation clouds (spacing $h/2$ and $h/3$)
and the spread between them, and the interior consistency error over offsets of the
collocation points relative to the nodes. \src{Q-E6b, Q-E6c}}\label{tab:placement}
\resizebox{\textwidth}{!}{\begin{tabular}{lrrrrrrrrr}
\toprule
weight & $n=49$, $h/2$ & $h/3$ & spread & $n=73$, $h/2$ & $h/3$ & spread & consistency, median & max & max/median \\
\midrule
tensor bump $2.25h$ + rule & $2.4\cdot10^{-10}$ & $2.5\cdot10^{-10}$ & 1.0 & $1.5\cdot10^{-11}$ & $1.8\cdot10^{-11}$ & 1.1 & $7.9\cdot10^{-9}$ & $4.5\cdot10^{-8}$ & 5.7 \\
circular bump $2.0h$ + rule & $2.4\cdot10^{-8}$ & $1.1\cdot10^{-9}$ & 21.5 & $2.3\cdot10^{-9}$ & $1.1\cdot10^{-10}$ & 21.6 & $3.9\cdot10^{-8}$ & $1.5\cdot10^{-6}$ & 38.5 \\
Gaussian, $c=0.875$ & $4.9\cdot10^{-11}$ & $1.8\cdot10^{-10}$ & 3.7 & $2.0\cdot10^{-12}$ & $1.6\cdot10^{-11}$ & 8.1 & $4.6\cdot10^{-9}$ & $1.4\cdot10^{-8}$ & 3.0 \\
\bottomrule
\end{tabular}
}
\end{table}

\begin{table}[ht]
\centering
\caption{Square, tensor bump with the boundary rule: maximum nodal error of the Hermite
variant (data $u,\nabla u$) and the embedded variant (adding $\Delta u$ from the equation);
ratio Hermite/embedded at equal $n$ and at equal time, and the best error reached. Weight exponent
$\alpha=2$ for the Hermite variant and $\alpha=4$ for the embedded variant. \src{Q-E11}}\label{tab:emb2d}
\resizebox{\textwidth}{!}{\begin{tabular}{llrrrrrrrrr}
\toprule
problem & $m$ & $n=33$: Hermite & embedded & ratio & $n=65$: Hermite & embedded & ratio & ratio, equal time & best Hermite & best embedded \\
\midrule
$\Delta u=f$, Dirichlet & $4$ & $2.8\cdot10^{-9}$ & $5.5\cdot10^{-8}$ & 0.052 & $9.7\cdot10^{-11}$ & $3.5\cdot10^{-9}$ & 0.028 & 0.059 & $9.7\cdot10^{-11}$ & $3.5\cdot10^{-9}$ \\
 & $6$ & $7.3\cdot10^{-12}$ & $3.9\cdot10^{-12}$ & 1.9 & $1.9\cdot10^{-13}$ & $3.8\cdot10^{-14}$ & 5 & 2.5 & $1.9\cdot10^{-13}$ & $3.8\cdot10^{-14}$ \\
$\Delta u=f$, Robin & $4$ & $2.8\cdot10^{-7}$ & $2.3\cdot10^{-7}$ & 1.2 & $1.8\cdot10^{-8}$ & $1.5\cdot10^{-8}$ & 1.2 & 1 & $1.8\cdot10^{-8}$ & $1.5\cdot10^{-8}$ \\
 & $6$ & $4.2\cdot10^{-10}$ & $2.5\cdot10^{-10}$ & 1.7 & $5.9\cdot10^{-12}$ & $3.0\cdot10^{-12}$ & 2 & 2 & $5.9\cdot10^{-12}$ & $3.0\cdot10^{-12}$ \\
$-\varepsilon\Delta u+u=f$, $\varepsilon=10^{-3}$ & $4$ & $2.8\cdot10^{-3}$ & $1.2\cdot10^{-3}$ & 2.3 & $1.2\cdot10^{-4}$ & $1.1\cdot10^{-4}$ & 1.1 & 2.3 & $1.7\cdot10^{-5}$ & $2.5\cdot10^{-5}$ \\
 & $6$ & $2.1\cdot10^{-4}$ & $1.4\cdot10^{-4}$ & 1.5 & $3.5\cdot10^{-6}$ & $2.7\cdot10^{-6}$ & 1.3 & 1.5 & $2.8\cdot10^{-7}$ & $2.1\cdot10^{-7}$ \\
$\varepsilon=10^{-4}$ & $4$ & $1.1\cdot10^{-1}$ & $1.1\cdot10^{0}$ & 0.1 & $2.6\cdot10^{-2}$ & $2.0\cdot10^{-1}$ & 0.13 & 0.087 & $8.4\cdot10^{-3}$ & $6.2\cdot10^{-2}$ \\
 & $6$ & $8.6\cdot10^{-2}$ & $7.8\cdot10^{-2}$ & 1.1 & $7.2\cdot10^{-3}$ & $7.2\cdot10^{-3}$ & 1 & 1.2 & $1.0\cdot10^{-3}$ & $1.3\cdot10^{-3}$ \\
$\varepsilon=10^{-5}$ & $4$ & $2.2\cdot10^{0}$ & $7.0\cdot10^{0}$ & 0.31 & $4.4\cdot10^{-1}$ & $5.5\cdot10^{0}$ & 0.078 & 0.3 & $1.3\cdot10^{-1}$ & $2.5\cdot10^{0}$ \\
 & $6$ & $2.7\cdot10^{0}$ & $5.4\cdot10^{-1}$ & 5.1 & $7.7\cdot10^{-1}$ & $2.9\cdot10^{-1}$ & 2.6 & 5.2 & $2.3\cdot10^{-1}$ & $1.5\cdot10^{-1}$ \\
\bottomrule
\end{tabular}
}
\end{table}

\paragraph{Against Shepard--Taylor collocation.}\label{sec:shepard} Replacing the SWIMLS reconstruction by
$\sum_j\bar w_j(x)T_j(x)$, with the same singular weight normalized to a partition of unity, the
same nodes and the same collocation points, isolates the effect of the moving fit
(Table~\ref{tab:shepard}). With the Hermite unknowns the Taylor polynomials are linear, the
approximant reproduces only $\Pi_1$, and collocation of a second-order equation does not converge,
in one and two dimensions. The embedded datum helps only where it completes the jet: in one
dimension $\{y,y',y''\}$ is the full $2$-jet and the order becomes $2$; in two dimensions
$\{u,\nabla u,\Delta u\}$ is not, the approximant does not reproduce $x^2$, and there is again no
convergence. Carrying the full jet of order $4$ as unknowns gives order $4$, at $5$ (1-D) and
$15$ (2-D) unknowns per node and with more collocation points ($6\times6$ per cell in 2-D; with
$4\times4$ the errors grow under refinement). Full jets of order $5$ and $6$, tried in 1-D, stalled between
$10^{-8}$ and $10^{-6}$ under refinement; we did not pursue this. At equal order the gap is smaller than at equal
unknowns per node: in 2-D at $n=33$ the full $4$-jet gives $1.3\cdot10^{-8}$ against $2.8\cdot10^{-9}$ for
SWIMLS with $m=4$, with $15$ instead of $3$ unknowns per node; in 1-D the factor is about $100$ at $n=41$.
SWIMLS with $m=6$ reaches order $6$ from the same Hermite data and is $3.5$ orders of magnitude more
accurate in 2-D at $n=33$ and more than five in 1-D at $n=41$. With full jets and a Galerkin
formulation, partition of unity methods do reach full order, at $\binom{m+d}{d}$ unknowns per node and
with the quadrature cost of Appendix~\ref{app:galerkin}. SWIMLS reaches order $m$ with Hermite data
because the degree comes from the neighbours, not from the node.
This is what only SWIMLS offers here: the degree $m$ is a free parameter of the fit, independent of
the data carried at a node, and the nodal data need not form a complete jet ($\{u,\nabla u,\Delta u\}$
suffices for order $6$ in Table~\ref{tab:shepard}), whereas Shepard--Taylor reproduces $\Pi_k$ only
when every node carries its full $k$-jet.

\begin{table}[ht]
\centering\small
\caption{SWIMLS against Shepard--Taylor collocation with the same weight, nodes and collocation
points; maximum nodal error. ``u/n'': unknowns per node. For Shepard--Taylor the support with the
smallest error on the finest grid among those run ($c\in\{1,1.5,2,3\}$ in 1-D, $\{1.25,1.75,2.25,3\}$ in 2-D;
the full $4$-jet only for $c\le2$ in 1-D and $c=1.75$ at $n=33$ in 2-D) is shown; it needs no boundary rule.
1-D: Robin problem, bump weight. 2-D: the Poisson problem on the
square, tensor bump weight; SWIMLS with half-width $1.75h$ ($m=4$) or $2.25h$ ($m=6$) and the boundary rule.
\src{E28}, \src{E30}, \src{Q-E6}.}\label{tab:shepard}
\resizebox{\textwidth}{!}{%
\begin{tabular}{llccccc}
\hline
 & method & u/n & \multicolumn{3}{c}{nodal error} & order\\
\hline
1-D & & & $n=41$ & $81$ & $161$ & \\
 & SWIMLS Hermite, $m=4$ & 2 & $4.1\cdot10^{-7}$ & $2.4\cdot10^{-8}$ & $1.5\cdot10^{-9}$ & 4.1\\
 & SWIMLS embedded, $m=6$ & 2 & $1.9\cdot10^{-10}$ & $5.8\cdot10^{-12}$ & $3.7\cdot10^{-12}$ & 5.8--5.9 (then floor)\\
 & Shepard--Taylor, $\{y,y'\}$ & 2 & $1.6\cdot10^{1}$ & $1.7\cdot10^{1}$ & $1.7\cdot10^{1}$ & --\\
 & Shepard--Taylor, $\{y,y',y''\}$ embedded & 2 & $6.0\cdot10^{-3}$ & $1.5\cdot10^{-3}$ & $3.7\cdot10^{-4}$ & 2.0\\
 & Shepard--Taylor, full $4$-jet & 5 & $4.3\cdot10^{-5}$ & $2.3\cdot10^{-6}$ & $2.9\cdot10^{-7}$ & 4.2, 3.0\\
\hline
2-D & & & $n=9$ & $17$ & $33$ & \\
 & SWIMLS Hermite, $m=4$ & 3 & $2.1\cdot10^{-6}$ & $8.0\cdot10^{-8}$ & $2.8\cdot10^{-9}$ & 4.8\\
 & SWIMLS embedded, $m=6$ & 3 & $4.6\cdot10^{-8}$ & $4.2\cdot10^{-10}$ & $3.9\cdot10^{-12}$ & 6.8\\
 & Shepard--Taylor, $\{u,\nabla u\}$ & 3 & $1.9\cdot10^{-2}$ & $1.9\cdot10^{-2}$ & $2.0\cdot10^{-2}$ & --\\
 & Shepard--Taylor, $\{u,\nabla u,\Delta u\}$ embedded & 3 & $1.1\cdot10^{-2}$ & $1.3\cdot10^{-2}$ & $1.4\cdot10^{-2}$ & --\\
 & Shepard--Taylor, full $4$-jet & 15 & $2.8\cdot10^{-6}$ & $2.0\cdot10^{-7}$ & $1.3\cdot10^{-8}$ & 3.9\\
\hline
\end{tabular}}
\end{table}

\subsection{Three dimensions}\label{sec:3d}
The construction carries over unchanged: the tensor bump in three variables with the boundary
rule, the Hermite data $\{u,\nabla u\}$ ($m=4$) or the embedded data $\{u,\nabla u,\Delta u\}$
($m=6$), collocation on a cloud of spacing $h/2$, and hard Dirichlet constraints at the boundary
nodes. We solve $\Delta u=f$ with $u=\sin(2x+1)\cosh y\,e^{z/2}$ on the unit cube (grid nodes)
and on the unit ball (grid nodes inside, quasi-uniform nodes on the sphere, no mesh);
Table~\ref{tab:3d}. \src{Q-E13}
\begin{itemize}
\item \emph{Observed rates.} On the cube the observed rates between successive grids are
  $4.7$--$4.9$ for $m=4$ and $6.7$--$6.9$ for $m=6$ on the finer grids, close to the 2-D ones, with the error at $1000$ random points within
  about $1.2$ times the nodal error. On the ball the error is $4$--$17$ times larger at equal $h$;
  $m=6$ converges at $5.7$--$6.9$ on the finer grids, while $m=4$ converges irregularly (successive rates $1.8$--$5.9$, a fitted order of $4.4$),
  as on the disk. The runs stop on resource estimates (the next run would exceed the available memory or time), and the
  one-dimensional theory gives no rate for these least-squares solves.
\item \emph{Degree.} $m=6$ pays per unknown: $1.1\cdot10^{-10}$ with $29\,602$ unknowns on the
  cube against $1.3\cdot10^{-8}$ with $83\,106$ for $m=4$, and $1.5\cdot10^{-8}$ against
  $3.5\cdot10^{-6}$ on the ball.
\item \emph{Cost.} Rows have $100$--$270$ nonzeros, and the sparse Cholesky factor
  ($1.4$--$2.8\cdot10^8$ nonzeros at $3$--$8\cdot10^4$ unknowns) limits the runs; the 3-D
  assembly is plain Python, so the times in Table~\ref{tab:3d} are indicative only. We make no
  efficiency claim against finite elements in 3-D.
\end{itemize}

\begin{table}[ht]
\centering
\caption{3-D: SWIMLS collocation for $\Delta u=f$ on the unit cube and the unit ball; maximum
nodal error, observed order, error at $1000$ random points, unknowns, nonzeros per row and of
the Cholesky factor, time (plain-Python assembly, indicative) and memory. \src{Q-E13}}\label{tab:3d}
\resizebox{\textwidth}{!}{\begin{tabular}{lrrrrrrrr}
\toprule
$h$ & unknowns & nnz/row & factor & nodal error & order & error at points & time (s) & memory (GB) \\
\midrule
\multicolumn{9}{l}{\emph{unit cube, Hermite $\{u,\nabla u\}$, $m=4$}} \\
0.25 & 162 & 70 & 13k & $1.1\cdot10^{-4}$ & -- & $1.6\cdot10^{-4}$ & 2.8 & 0.086 \\
0.167 & 650 & 76 & 130k & $2.0\cdot10^{-5}$ & 4.2 & $3.1\cdot10^{-5}$ & 6.8 & 0.1 \\
0.125 & 1\,666 & 81 & 602k & $5.5\cdot10^{-6}$ & 4.6 & $5.9\cdot10^{-6}$ & 16 & 0.14 \\
0.1 & 3\,402 & 85 & 1.9M & $1.9\cdot10^{-6}$ & 4.7 & $2.0\cdot10^{-6}$ & 32 & 0.2 \\
0.0833 & 6\,050 & 88 & 4.8M & $8.1\cdot10^{-7}$ & 4.8 & $9.6\cdot10^{-7}$ & 50 & 0.31 \\
0.0625 & 14\,850 & 92 & 19M & $2.0\cdot10^{-7}$ & 4.8 & $2.4\cdot10^{-7}$ & 124 & 0.8 \\
0.05 & 29\,602 & 94 & 55M & $6.8\cdot10^{-8}$ & 4.9 & $8.2\cdot10^{-8}$ & 256 & 1.7 \\
0.0417 & 51\,842 & 96 & 127M & $2.8\cdot10^{-8}$ & 4.9 & $3.1\cdot10^{-8}$ & 499 & 3.1 \\
0.0357 & 83\,106 & 98 & 256M & $1.3\cdot10^{-8}$ & 4.9 & $1.4\cdot10^{-8}$ & 965 & 5.4 \\
\midrule
\multicolumn{9}{l}{\emph{unit cube, embedded $\{u,\nabla u,\Delta u\}$, $m=6$}} \\
0.25 & 162 & 109 & 13k & $2.0\cdot10^{-6}$ & -- & $5.8\cdot10^{-6}$ & 12 & 0.093 \\
0.167 & 650 & 156 & 209k & $3.0\cdot10^{-7}$ & 4.8 & $5.2\cdot10^{-7}$ & 31 & 0.12 \\
0.125 & 1\,666 & 185 & 1.1M & $5.1\cdot10^{-8}$ & 6.1 & $8.1\cdot10^{-8}$ & 66 & 0.21 \\
0.1 & 3\,402 & 208 & 4M & $1.2\cdot10^{-8}$ & 6.5 & $1.4\cdot10^{-8}$ & 122 & 0.39 \\
0.0833 & 6\,050 & 225 & 11M & $3.5\cdot10^{-9}$ & 6.7 & $3.7\cdot10^{-9}$ & 211 & 0.74 \\
0.0625 & 14\,850 & 250 & 43M & $5.0\cdot10^{-10}$ & 6.8 & $5.2\cdot10^{-10}$ & 536 & 1.9 \\
0.05 & 29\,602 & 267 & 138M & $1.1\cdot10^{-10}$ & 6.9 & $1.2\cdot10^{-10}$ & 1222 & 4.1 \\
\midrule
\multicolumn{9}{l}{\emph{unit ball, Hermite $\{u,\nabla u\}$, $m=4$}} \\
0.333 & 438 & 69 & 90k & $3.8\cdot10^{-3}$ & -- & $4.6\cdot10^{-3}$ & 2.4 & 0.09 \\
0.25 & 1\,014 & 76 & 404k & $1.8\cdot10^{-3}$ & 2.6 & $2.1\cdot10^{-3}$ & 5.4 & 0.11 \\
0.2 & 2\,159 & 87 & 1.5M & $6.2\cdot10^{-4}$ & 4.8 & $6.0\cdot10^{-4}$ & 11 & 0.16 \\
0.167 & 3\,457 & 86 & 3.2M & $3.6\cdot10^{-4}$ & 3.0 & $2.8\cdot10^{-4}$ & 19 & 0.21 \\
0.125 & 8\,545 & 93 & 13M & $6.4\cdot10^{-5}$ & 5.9 & $6.8\cdot10^{-5}$ & 52 & 0.54 \\
0.1 & 16\,805 & 97 & 37M & $2.7\cdot10^{-5}$ & 3.8 & $2.2\cdot10^{-5}$ & 120 & 1.1 \\
0.0833 & 28\,478 & 97 & 78M & $9.3\cdot10^{-6}$ & 5.9 & $8.2\cdot10^{-6}$ & 241 & 1.9 \\
0.0714 & 45\,772 & 99 & 156M & $7.1\cdot10^{-6}$ & 1.8 & $5.2\cdot10^{-6}$ & 497 & 3.4 \\
0.0625 & 68\,333 & 100 & 276M & $3.5\cdot10^{-6}$ & 5.2 & $2.3\cdot10^{-6}$ & 1096 & 5.5 \\
\midrule
\multicolumn{9}{l}{\emph{unit ball, embedded $\{u,\nabla u,\Delta u\}$, $m=6$}} \\
0.333 & 438 & 134 & 95k & $7.7\cdot10^{-5}$ & -- & $1.3\cdot10^{-4}$ & 10 & 0.096 \\
0.25 & 1\,014 & 156 & 473k & $1.7\cdot10^{-5}$ & 5.2 & $2.4\cdot10^{-5}$ & 22 & 0.13 \\
0.2 & 2\,159 & 185 & 1.9M & $5.4\cdot10^{-6}$ & 5.2 & $5.4\cdot10^{-6}$ & 48 & 0.23 \\
0.167 & 3\,457 & 186 & 4.3M & $1.3\cdot10^{-6}$ & 7.9 & $1.4\cdot10^{-6}$ & 80 & 0.33 \\
0.125 & 8\,545 & 207 & 20M & $2.0\cdot10^{-7}$ & 6.5 & $2.2\cdot10^{-7}$ & 209 & 0.88 \\
0.1 & 16\,805 & 217 & 62M & $4.3\cdot10^{-8}$ & 6.9 & $4.6\cdot10^{-8}$ & 478 & 2 \\
0.0833 & 28\,478 & 221 & 137M & $1.5\cdot10^{-8}$ & 5.7 & $1.7\cdot10^{-8}$ & 988 & 3.6 \\
\bottomrule
\end{tabular}
}
\end{table}

\section{Conclusions}\label{sec:conclusions}
Collocation on the SWIMLS Hermite--Birkhoff trial space is a meshfree method with, in one
dimension on uniform grids, the theory of a mesh-based one. Its unknowns are those of Hermite spline collocation; its nodal error
has an explicit leading term that vanishes for even degree at symmetric points (the parity
theorem); with compactly supported weights its matrices are banded, locality is exact, and
stability on a finite interval reduces, through an exact factorization, to two banded
half-line problems with a computable index. The same unit-grid computations give the
smallest working support (an end count), the unsafe collocation points at grid-scale
layers, and the closures that a non-zero index requires. In the experiments the method
reaches the round-off floor with few unknowns; in 2-D, with nodes and no mesh on a disk, it
reaches $10^{-10}$ an order of magnitude faster than cubic finite elements and about a factor of two slower than
quartic ones, while higher-order and $p$-version finite elements are faster on this smooth
problem; the construction extends to 3-D with high observed rates; and in the tested settings
strong-form Galerkin methods on the same space do not pay for their quadrature, while weak-form Galerkin in 1-D is more accurate
per node but at best level with collocation in time. In 1-D, orthogonal spline collocation of
degree $5$ needs about as many unknowns and is faster, with superconvergence at the nodes and
a lower floor; the case for the method is the construction that carries over to 2-D, not 1-D
efficiency.

\paragraph{What is proved and what is verified.} Proved: the parity theorem under the
locality, stability and unisolvency assumptions; locality for the bump weight under the
counting condition; stability on the infinite grid for $py''+ry$ with $r/p<0$ constant
under (S1)--(S2); the factorization, the reduction to half-line operators and the index
obstruction on a finite interval; the reduction of the singularities at $\theta=0,\pi$ of
symmetric pairs to scalar functions of one point; winding number zero for symmetric pairs with invertible symbol.
Proved for a smooth support profile, which includes the single support of the 1-D experiments
(Proposition~\ref{prop:lower}), not for the pointwise boundary rule: stability with lower-order terms by collective compactness. Verified numerically: the conditions
(S1)--(S2), the winding numbers and the unsafe sets on the unit grid, for the configurations
used; injectivity of the half-line operators in the index-$0$ cases (direct numerical end-rank tests for
four Gauss configurations, supported by finite-section singular values over the tested sizes); real crossings at $0<\theta<\pi$ and complex $\theta$ at finite $\lambda$;
the rule for asymmetric pairs in Section~\ref{sec:resonance}; the fixed-$\lambda$ criterion of
Remark~\ref{rem:finite-lower}; the least-squares version of the parity theorem; and the 2-D
and 3-D schemes, to which the analysis does not apply as it stands.

\paragraph{Open problems and future work.}
\begin{itemize}
\item \emph{Supports.} Supports varying in space and in shape (anisotropic, elliptic,
  adaptive), node clustering in layers driven by an error indicator, and the trade-off between
  support size, local conditioning and cost; supports fitted to the domain by R-functions,
  and exact boundary conditions through Rvachev's solution structures.
\item \emph{Problems.} The biharmonic plate with clamped edges; Robin and mixed conditions on
  curved boundaries; a clamped beam, a vanishing leading coefficient, nonlinear problems by
  Newton's method and adaptive node insertion in 1-D; variable and anisotropic coefficients,
  convection-dominated problems and graded node sets in 2-D; efficiency against finite
  elements in 3-D, and problems where meshing, not solving, dominates the cost.
\item \emph{Accuracy and cost.} Removing the round-off floor by extended-precision assembly;
  compiled assembly in 3-D, and iterative or domain-decomposition solvers for large $n$ (the
  sparse Cholesky factor limits the 3-D runs); the
  placement sensitivity of the circular bump in 2-D (near-minimal node sets in the support).
\item \emph{Theory.} A least-squares parity theorem; proofs of the asymmetric-pair rule and of
  the unit-grid conditions for families of $m$ and $c$; a jitter estimate along the lines of
  Remark~\ref{rem:nonuniform}.
\item \emph{Other uses.} Iterated deferred correction and its analysis, and deferred
  correction in 2-D (one step in 1-D is Remark~\ref{rem:defcorr}); initial value problems by compact-support marching, where the half-line analysis of
  Section~\ref{sec:finite} becomes a root condition; eigenvalue problems; the method of lines;
  dense output; data with measured derivatives.
\end{itemize}

\appendix
\section{Galerkin discretizations on the SWIMLS trial space}\label{app:galerkin}
Let $\{\phi_{j,q}\}$ be the SWIMLS shape functions of the free unknowns and $L$ the differential
operator. The \emph{strong-form Galerkin} method solves
\[
  \sum_{e}\sum_{g=1}^{G}w_g\,\phi_{k,r}(\xi_g^e)\,\bigl(Lu_h-f\bigr)(\xi_g^e)=0
  \qquad\text{for all free unknowns }(k,r),
\]
with $G$ Gauss points $\xi_g^e$ and weights $w_g$ per interval $e$ ($G\times G$ per cell of a
background grid in 2-D, or a quadrature on a curved triangulation for the disk), and the
boundary conditions imposed through the nodal unknowns, as in collocation. This is the
\emph{square} system; the \emph{least-squares} variant appends the collocation boundary rows
and solves the normal equations. For $G=2$ in 1-D there are as many test functions as Gauss
points; if the test matrix $(w_g\phi_{k,r}(\xi_g))$ is non-singular, the strong form forces the
residual to vanish at every Gauss point, which is collocation (the measured errors coincide).
So $G\ge3$ is needed for a different method; $G=3$ needed $3$--$4$ times the unknowns of
$G=4$ for the same error (\src{Q-E1, Gaussian weight; Q-E7, tensor bump}), and $G=4$ is the case reported. The weak form with Gauss quadrature and with variationally consistent integration
\cite{ChenHillmanRuter2013} is compared with the bump weight in Table~\ref{tab:weak1d} (\src{Q-E16});
the earlier runs with the Gaussian weight (\src{Q-E2, Q-E3}) gave a similar picture.
Tables~\ref{tab:gal1d}--\ref{tab:rule1d} give the comparisons of
Section~\ref{sec:galerkin}; the raw data are in the folder \texttt{numerics/} of \cite{swimlsbvps}.

\begin{table}[ht]
\centering
\caption{1-D, bump weight: collocation against strong-form Galerkin with $G=4$; time,
number of nodes $n$ and non-zeros per row to reach $L^2$ errors $10^{-8}$ and $10^{-10}$, and the
best $L^2$ error. \src{Q-E8}}\label{tab:gal1d}
\resizebox{\textwidth}{!}{\begin{tabular}{lrrrrrrr}
\toprule
method & $t_{10^{-8}}$ (s) & $n$ & nnz/row & $t_{10^{-10}}$ (s) & $n$ & nnz/row & best $L^2$ error \\
\midrule
\multicolumn{8}{l}{\emph{Robin problem, $m=4$}} \\
collocation, $\{y,y',y''\}$ & 0.035 & 69 & 6 & 0.13 & 248 & 6 & $8.9\cdot10^{-11}$ \\
collocation, $\{y,y'\}$ & 0.044 & 86 & 8 & -- & -- & -- & $1.3\cdot10^{-10}$ \\
strong $G=4$, $\{y,y',y''\}$ & 0.051 & 44 & 10 & -- & -- & -- & $1.3\cdot10^{-10}$ \\
strong $G=4$, $\{y,y'\}$ & 0.069 & 62 & 14 & 0.27 & 255 & 14 & $8.9\cdot10^{-11}$ \\
\midrule
\multicolumn{8}{l}{\emph{Robin problem, $m=6$}} \\
collocation, $\{y,y',y''\}$ & 0.019 & 20 & 8 & 0.033 & 43 & 8 & $1.6\cdot10^{-12}$ \\
collocation, $\{y,y'\}$ & 0.014 & 28 & 11 & 0.03 & 59 & 12 & $1.9\cdot10^{-11}$ \\
strong $G=4$, $\{y,y',y''\}$ & 0.017 & 17 & 12 & 0.034 & 35 & 14 & $1.8\cdot10^{-12}$ \\
strong $G=4$, $\{y,y'\}$ & 0.023 & 23 & 20 & 0.046 & 48 & 21 & $1.4\cdot10^{-13}$ \\
\midrule
\multicolumn{8}{l}{\emph{boundary layer, $\varepsilon=10^{-3}$, $m=4$}} \\
collocation, $\{y,y',y''\}$ & 0.17 & 356 & 6 & 0.53 & 1\,117 & 6 & $8.0\cdot10^{-12}$ \\
collocation, $\{y,y'\}$ & 0.16 & 365 & 8 & 0.53 & 1\,203 & 8 & $1.2\cdot10^{-11}$ \\
strong $G=4$, $\{y,y',y''\}$ & 0.22 & 236 & 10 & 0.78 & 734 & 10 & $8.2\cdot10^{-12}$ \\
strong $G=4$, $\{y,y'\}$ & 0.26 & 291 & 14 & 0.97 & 959 & 14 & $6.7\cdot10^{-12}$ \\
\midrule
\multicolumn{8}{l}{\emph{boundary layer, $\varepsilon=10^{-3}$, $m=6$}} \\
collocation, $\{y,y',y''\}$ & 0.059 & 112 & 8 & 0.16 & 247 & 8 & $5.6\cdot10^{-13}$ \\
collocation, $\{y,y'\}$ & 0.077 & 125 & 12 & 0.13 & 253 & 12 & $1.1\cdot10^{-12}$ \\
strong $G=4$, $\{y,y',y''\}$ & 0.1 & 93 & 14 & 0.21 & 207 & 14 & $7.7\cdot10^{-13}$ \\
strong $G=4$, $\{y,y'\}$ & 0.11 & 113 & 21 & 0.23 & 245 & 22 & $8.6\cdot10^{-13}$ \\
\bottomrule
\end{tabular}
}
\end{table}

\begin{table}[ht]
\centering
\caption{1-D, bump weight: weak-form Galerkin against collocation.
Time and non-zeros per row to reach $L^2$ errors $10^{-8}$ and $10^{-10}$; the best Galerkin method is
always VCI on the Hermite space, at the smallest solvable support. ``Best collocation'' is the fastest
collocation run to the target among single support and boundary rule, with Hermite (her) or embedded
(emb) unknowns; ``ratio G/C'' is the time of the best Galerkin run over that of embedded single-support
collocation and over that of the best collocation. Last
column: Galerkin over collocation $L^2$ error at equal $n=9$--$129$, for VCI with $G=4$ on the Hermite
space and for near-exact integration ($G$ up to $96$) on either space. Non-zeros per row: those of the system
matrix divided by its number of rows, for the first run that reaches the target (for collocation they tend to
$6$ for $m=4$ and $8$ for $m=6$ as $n$ grows, the values rounded in Tables~\ref{tab:osc}, \ref{tab:gal1d} and~\ref{tab:rule1d}). \src{Q-E16}}\label{tab:weak1d}
\resizebox{\textwidth}{!}{\begin{tabular}{llrrrlrrrrrrl}
\toprule
problem & $m$ & target & \multicolumn{2}{c}{collocation, embedded, single} & \multicolumn{3}{c}{best collocation} & \multicolumn{2}{c}{best Galerkin} & \multicolumn{2}{c}{ratio G/C} & equal $n$: VCI\,$G{=}4$ / exact \\
\cmidrule(lr){4-5}\cmidrule(lr){6-8}\cmidrule(lr){9-10}\cmidrule(lr){11-12}
 & & & time [s] & nnz/row & variant & time [s] & nnz/row & time [s] & nnz/row & emb.\ single & best & error ratio \\
\midrule
smooth (Robin) & 4 & $10^{-8}$ & 0.032 & 6.0 & single (emb) & 0.032 & 6.0 & 0.036 & 17.3 & 1.13 & 1.13 & 0.081--0.085 / 0.0015--0.034 \\
smooth (Robin) & 4 & $10^{-10}$ & 0.115 & 6.0 & rule (her) & 0.080 & 8.0 & 0.098 & 17.3 & 0.85 & 1.22 & 0.081--0.085 / 0.0015--0.034 \\
smooth (Robin) & 6 & $10^{-8}$ & 0.009 & 7.7 & single (emb) & 0.009 & 7.7 & 0.016 & 20.4 & 1.74 & 1.74 & 0.06--0.18 / 0.0036--2 \\
smooth (Robin) & 6 & $10^{-10}$ & 0.017 & 7.8 & single (emb) & 0.017 & 7.8 & 0.030 & 23.1 & 1.74 & 1.74 & 0.06--0.18 / 0.0036--2 \\
layer $\varepsilon = 10^{-3}$ & 4 & $10^{-8}$ & 0.169 & 6.0 & rule (emb) & 0.142 & 6.0 & 0.149 & 17.8 & 0.88 & 1.05 & 0.065--0.18 / 0.019--0.22 \\
layer $\varepsilon = 10^{-3}$ & 4 & $10^{-10}$ & 0.452 & 6.0 & rule (emb) & 0.442 & 6.0 & 0.549 & 18.0 & 1.21 & 1.24 & 0.065--0.18 / 0.019--0.22 \\
layer $\varepsilon = 10^{-3}$ & 6 & $10^{-8}$ & 0.049 & 7.9 & single (emb) & 0.049 & 7.9 & 0.064 & 25.2 & 1.33 & 1.33 & 0.093--0.27 / 0.028--0.25 \\
layer $\varepsilon = 10^{-3}$ & 6 & $10^{-10}$ & 0.118 & 8.0 & rule (emb) & 0.109 & 8.0 & 0.143 & 25.6 & 1.21 & 1.31 & 0.093--0.27 / 0.028--0.25 \\
\bottomrule
\end{tabular}
}
\end{table}

\begin{table}[ht]
\centering
\caption{Square, embedded variant, $m=6$, tensor bump: strong-form Galerkin ($G=4$) against
collocation, with one support $3.0h$ throughout and with $2.25h$ and the boundary rule;
``factor'' is the number of non-zeros stored by the sparse factorization: $L$ of the Cholesky factorization for collocation (of $A^TA$) and for P3 FEM, $L+U$ of the LU factorization for the strong form, whose square system is not symmetric. \src{Q-E7d, Q-E7, Q-E6}}\label{tab:galsquare}
\resizebox{\textwidth}{!}{\begin{tabular}{lrrrrrrrrrr}
\toprule
method & $t_{10^{-8}}$ (s) & unknowns & nnz/row & factor & $t_{10^{-10}}$ (s) & unknowns & nnz/row & factor & best error & $t_\text{best}$ (s) \\
\midrule
\multicolumn{11}{l}{\emph{single support $3.0h$}} \\
strong form, $G=4$ & 2.3 & 295 & 211 & 79k & 13 & 1\,580 & 283 & 1.1M & $1.7\cdot10^{-13}$ & 140 \\
collocation & 0.91 & 375 & 74 & 51k & 4.6 & 1\,979 & 94 & 688k & $2.4\cdot10^{-14}$ & 111 \\
\midrule
\multicolumn{11}{l}{\emph{$2.25h$ + boundary rule (the paper's setting)}} \\
strong form, $G=4$ & 1.6 & 252 & 158 & 54k & 6.5 & 979 & 199 & 453k & $2.6\cdot10^{-12}$ & 56 \\
collocation & 0.55 & 280 & 45 & 25k & 2.1 & 1\,131 & 52 & 218k & $3.8\cdot10^{-14}$ & 28 \\
\bottomrule
\end{tabular}
}
\end{table}

\begin{table}[ht]
\centering
\caption{Square, embedded variant, $m=6$: maximum nodal error (non-zeros per row) with and
without the boundary rule. \src{Q-E7c}}\label{tab:galrule}
\resizebox{\textwidth}{!}{\begin{tabular}{lrrrrr}
\toprule
$n$ & strong $G=4$, rule $2.25h$ & strong $G=4$, single $3.0h$ & strong $G=2$, single $3.0h$ & collocation, single $3.0h$ & collocation, rule $2.25h$ \\
\midrule
25 & $1.6\cdot10^{-11}$ (199) & $8.4\cdot10^{-11}$ (283) & $1.6\cdot10^{-10}$ (283) & $1.6\cdot10^{-10}$ (89) & $2.7\cdot10^{-11}$ (52) \\
33 & $3.2\cdot10^{-12}$ (209) & $1.6\cdot10^{-11}$ (302) & $3.0\cdot10^{-11}$ (302) & $3.0\cdot10^{-11}$ (94) & $3.9\cdot10^{-12}$ (54) \\
49 & $2.6\cdot10^{-12}$ (220) & $8.2\cdot10^{-13}$ (322) & $2.6\cdot10^{-12}$ (322) & $2.8\cdot10^{-12}$ (98) & $3.9\cdot10^{-13}$ (56) \\
65 & $4.8\cdot10^{-12}$ (226) & $1.7\cdot10^{-13}$ (332) & $4.5\cdot10^{-13}$ (332) & $4.7\cdot10^{-13}$ (101) & $3.8\cdot10^{-14}$ (57) \\
\bottomrule
\end{tabular}
}
\end{table}

\begin{table}[ht]
\centering
\caption{Disk, embedded variant, $m=6$, tensor bump: strong-form Galerkin against collocation
and isoparametric P3 finite elements. ``factor'' is the number of non-zeros stored by the sparse factorization: $L$ of the Cholesky factorization for collocation (of $A^TA$) and for P3 FEM, $L+U$ of the LU factorization for the strong form, whose square system is not symmetric. With $2.25h$ and the boundary rule the strong form is nearly dense:
the rule enlarges the support at $0.2$--$0.4\%$ of the quadrature points. About two thirds of them are
within a few hundredths of $h$ of a node, where its conditioning test fires and grows the support, some up
to its cap (half-width $\approx9h$); since the strong form couples all pairs of nodes that a quadrature point
sees, a node is coupled on average to $82\%$, $84\%$ and $49\%$ of the nodes ($n=17,25,33$), against
$61$--$71$ nodes without these points. The rest are at the curved boundary, grow to at most $2.6h$ and add
$0$, $0$ and $2$ node pairs.
\src{Q-E7b, Q-E6; density: \texttt{e7b\_density.py}}}\label{tab:galdisk}
\resizebox{\textwidth}{!}{\begin{tabular}{lrrrrrrrrrr}
\toprule
method & $t_{10^{-8}}$ (s) & unknowns & nnz/row & factor & $t_{10^{-10}}$ (s) & unknowns & nnz/row & factor & best error & $t_\text{best}$ (s) \\
\midrule
strong form, single $3.0h$ & 66 & 1\,156 & 284 & 763k & 246 & 4\,207 & 324 & 5M & $2.8\cdot10^{-11}$ & 380 \\
strong form, $2.25h$ + rule & 73 & 1\,269 & 1215 & 1.6M & -- & -- & -- & -- & $1.2\cdot10^{-10}$ & 355 \\
collocation, $2.25h$ + rule & 2.3 & 1\,492 & 45 & 305k & 13 & 7\,050 & 47 & 2.6M & $1.6\cdot10^{-13}$ & 459 \\
isoparametric P3 FEM & 2.2 & 54\,292 & 17 & 2.3M & 31 & 551\,581 & 17 & 32M & $2.2\cdot10^{-11}$ & 76 \\
\bottomrule
\end{tabular}
}
\end{table}

\begin{table}[ht]
\centering
\caption{1-D collocation, bump weight: a single support against the boundary rule (support
enlarged near the ends); $L^2$ errors, time and nodes to reach $10^{-8}$ and $10^{-10}$, and
the largest enlargement $\delta/\delta_0$. \src{Q-E9}}\label{tab:rule1d}
\resizebox{\textwidth}{!}{\begin{tabular}{lrrrrrrrrr}
\toprule
support & $n=65$ & $n=257$ & $t_{10^{-8}}$ (s) & $n$ & $t_{10^{-10}}$ (s) & $n$ & nnz/row & best $L^2$ & max $\delta/\delta_0$ \\
\midrule
\multicolumn{10}{l}{\emph{Robin, $\{y,y',y''\}$, $m=4$}} \\
single $c$, $c=1.25$ & $1.3\cdot10^{-8}$ & $8.9\cdot10^{-11}$ & 0.046 & 69 & 0.12 & 248 & 6 & $8.9\cdot10^{-11}$ & 1.00 \\
rule, single $c$, $c=1.25$ & $1.4\cdot10^{-8}$ & $1.1\cdot10^{-10}$ & 0.054 & 71 & -- & -- & 6 & $1.1\cdot10^{-10}$ & 1.52 \\
\midrule
\multicolumn{10}{l}{\emph{Robin, $\{y,y'\}$, $m=4$}} \\
single $c$, $c=2$ & $3.2\cdot10^{-8}$ & $1.3\cdot10^{-10}$ & 0.045 & 86 & -- & -- & 8 & $1.3\cdot10^{-10}$ & 1.00 \\
rule, interior $c$, $c=1.75$ & $4.9\cdot10^{-8}$ & $1.7\cdot10^{-10}$ & 0.081 & 95 & 0.27 & 295 & 8 & $1.1\cdot10^{-11}$ & 1.75 \\
rule, single $c$, $c=2$ & $2.6\cdot10^{-8}$ & $8.0\cdot10^{-11}$ & 0.044 & 81 & 0.12 & 244 & 8 & $8.0\cdot10^{-11}$ & 1.52 \\
\midrule
\multicolumn{10}{l}{\emph{Robin, $\{y,y',y''\}$, $m=6$}} \\
single $c$, $c=2$ & $8.3\cdot10^{-12}$ & $5.8\cdot10^{-12}$ & 0.011 & 20 & 0.023 & 43 & 8 & $1.6\cdot10^{-12}$ & 1.00 \\
rule, interior $c$, $c=1.75$ & $1.3\cdot10^{-11}$ & $7.3\cdot10^{-12}$ & 0.025 & 23 & 0.049 & 47 & 8 & $5.6\cdot10^{-12}$ & 1.75 \\
rule, single $c$, $c=2$ & $7.4\cdot10^{-12}$ & $5.2\cdot10^{-12}$ & 0.014 & 21 & 0.025 & 43 & 8 & $1.4\cdot10^{-12}$ & 1.52 \\
\midrule
\multicolumn{10}{l}{\emph{Robin, $\{y,y'\}$, $m=6$}} \\
single $c$, $c=3$ & $5.6\cdot10^{-11}$ & $1.1\cdot10^{-10}$ & 0.015 & 28 & 0.054 & 59 & 12 & $1.9\cdot10^{-11}$ & 1.00 \\
rule, interior $c$, $c=2.5$ & $2.3\cdot10^{-9}$ & $5.1\cdot10^{-11}$ & 0.053 & 51 & 0.1 & 108 & 12 & $2.8\cdot10^{-11}$ & 2.01 \\
rule, single $c$, $c=3$ & $6.2\cdot10^{-10}$ & $1.1\cdot10^{-10}$ & 0.025 & 41 & 0.052 & 97 & 12 & $2.8\cdot10^{-11}$ & 1.75 \\
\midrule
\multicolumn{10}{l}{\emph{layer, $\{y,y',y''\}$, $m=4$}} \\
single $c$, $c=1.25$ & $9.7\cdot10^{-6}$ & $3.7\cdot10^{-8}$ & 0.19 & 356 & 0.55 & 1\,117 & 6 & $8.0\cdot10^{-12}$ & 1.00 \\
rule, single $c$, $c=1.25$ & $9.8\cdot10^{-6}$ & $3.7\cdot10^{-8}$ & 0.18 & 356 & 0.65 & 1\,117 & 6 & $8.0\cdot10^{-12}$ & 1.52 \\
\midrule
\multicolumn{10}{l}{\emph{layer, $\{y,y'\}$, $m=4$}} \\
single $c$, $c=2$ & $1.3\cdot10^{-5}$ & $3.8\cdot10^{-8}$ & 0.17 & 365 & 0.64 & 1\,203 & 8 & $1.2\cdot10^{-11}$ & 1.00 \\
rule, interior $c$, $c=1.75$ & $1.0\cdot10^{-5}$ & $5.2\cdot10^{-8}$ & 0.39 & 389 & 1.3 & 1\,235 & 8 & $1.2\cdot10^{-11}$ & 1.75 \\
rule, single $c$, $c=2$ & $7.4\cdot10^{-6}$ & $4.5\cdot10^{-8}$ & 0.17 & 379 & 0.58 & 1\,221 & 8 & $1.2\cdot10^{-11}$ & 1.52 \\
\midrule
\multicolumn{10}{l}{\emph{layer, $\{y,y',y''\}$, $m=6$}} \\
single $c$, $c=2$ & $2.6\cdot10^{-7}$ & $7.9\cdot10^{-11}$ & 0.06 & 112 & 0.12 & 247 & 8 & $5.6\cdot10^{-13}$ & 1.00 \\
rule, interior $c$, $c=1.75$ & $4.8\cdot10^{-7}$ & $7.0\cdot10^{-11}$ & 0.13 & 118 & 0.25 & 243 & 8 & $2.8\cdot10^{-13}$ & 1.75 \\
rule, single $c$, $c=2$ & $3.8\cdot10^{-7}$ & $7.2\cdot10^{-11}$ & 0.059 & 115 & 0.14 & 243 & 8 & $5.4\cdot10^{-13}$ & 1.52 \\
\midrule
\multicolumn{10}{l}{\emph{layer, $\{y,y'\}$, $m=6$}} \\
single $c$, $c=3$ & $5.2\cdot10^{-7}$ & $8.9\cdot10^{-11}$ & 0.095 & 125 & 0.12 & 253 & 12 & $1.1\cdot10^{-12}$ & 1.00 \\
rule, interior $c$, $c=2.5$ & $6.4\cdot10^{-6}$ & $9.5\cdot10^{-10}$ & 0.18 & 180 & 0.36 & 357 & 12 & $6.5\cdot10^{-13}$ & 2.01 \\
rule, single $c$, $c=3$ & $3.5\cdot10^{-6}$ & $6.6\cdot10^{-10}$ & 0.11 & 169 & 0.19 & 339 & 12 & $1.8\cdot10^{-12}$ & 1.75 \\
\bottomrule
\end{tabular}
}
\end{table}

\clearpage
\section*{Acknowledgments}
The author gratefully acknowledges the AI tools named below: with their help, an idea from 2003
that had waited more than twenty years became, in a few months, the theory of~\cite{paper1} and
the solvers presented here. The questions, the direction of the work and the final judgment on
every result remained the author's.

\section*{Origin of the work}
The method studied in this article grew out of the author's doctoral work on meshless methods
at Oxford Brookes University: in 2003 the author used compactly supported smooth weights
multiplied by a singular factor to impose essential and, pointwise, natural boundary conditions,
and then studied the resulting interpolation of values and derivatives in its own right; this
article returns to that original setting. This work was not published. The work presented here
was carried out in 2026.

\section*{Declaration of generative AI use}
During the preparation of this work the author used generative AI tools: Claude (Anthropic) as an
assistant for derivations, numerical experiments, literature searches and drafting; Codex
(OpenAI) as the main reviewer; and, to a lesser extent, Gemini (Google) as a second reviewer.
Every number in the tables and figures is produced by the scripts in the public repository
\cite{swimlsbvps} (public-swimls-bvps, release arxiv-v1, tagged at submission), whose README
states how each was checked. The author takes full responsibility for the content of the article.

\section*{Competing interests}
The author has filed a US provisional patent application (No.~64/187,586, October 29, 2026)
related to the methods studied in this article. The code is available under the PolyForm
Noncommercial License~1.0.0.

\bibliographystyle{amsplain}

\begin{thebibliography}{99}
\bibitem{deBoorSwartz} C.~de Boor and B.~Swartz, \emph{Collocation at Gaussian points}, SIAM
J. Numer. Anal. \textbf{10} (1973), no.~4, 582--606, doi:10.1137/0710052.
\bibitem{Anselone1971} P.~M.~Anselone, \emph{Collectively Compact Operator Approximation
Theory and Applications to Integral Equations}, Prentice-Hall Series in Automatic Computation,
Prentice-Hall, Englewood Cliffs, NJ, 1971.
\bibitem{Anselone1967} P.~M.~Anselone, \emph{Collectively Compact Operator Approximations},
Technical Report CS-TR-67-76, Computer Science Department, Stanford University, 1967.
\bibitem{BoettcherSilbermann1999} A.~B\"ottcher and B.~Silbermann, \emph{Introduction to Large
Truncated Toeplitz Matrices}, Universitext, Springer, New York, 1999,
doi:10.1007/978-1-4612-1426-7.
\bibitem{GohbergFeldman1974} I.~Gohberg and I.~A.~Feldman, \emph{Convolution Equations and
Projection Methods for Their Solution}, Translations of Mathematical Monographs, vol.~41, Amer.
Math. Soc., Providence, RI, 1974, doi:10.1090/mmono/041.
\bibitem{Jaffard1990} S.~Jaffard, \emph{Propri\'et\'es des matrices ``bien localis\'ees'' pr\`es
de leur diagonale et quelques applications}, Ann.\ Inst.\ H.\ Poincar\'e Anal.\ Non Lin\'eaire
\textbf{7} (1990), no.~5, 461--476, doi:10.1016/S0294-1449(16)30287-6.
\bibitem{Silbermann1981} B.~Silbermann, \emph{Lokale Theorie des Reduktionsverfahrens f\"ur
Toeplitzoperatoren}, Math.\ Nachr.\ \textbf{104} (1981), 137--146, doi:10.1002/mana.19811040111.
\bibitem{Vainikko1976} G.~Vainikko, \emph{Funktionalanalysis der Diskretisierungsmethoden},
Teubner-Texte zur Mathematik, Teubner, Leipzig, 1976.
\bibitem{TraskMaxeyHu2016} N.~Trask, M.~Maxey, and X.~Hu, \emph{Compact moving least squares: an
optimization framework for generating high-order compact meshless discretizations}, J. Comput.
Phys. \textbf{326} (2016), 596--611, doi:10.1016/j.jcp.2016.08.045.

\bibitem{AtluriChoKim1999} S.~N. Atluri, J.~Y. Cho, and H.-G. Kim, \emph{Analysis of thin beams, using the
meshless local {P}etrov--{G}alerkin method, with generalized moving least squares interpolations},
Comput. Mech. \textbf{24} (1999), no.~5, 334--347, doi:10.1007/s004660050456.

\bibitem{KomargodskiLevin2006} Z.~Komargodski and D.~Levin, \emph{Hermite type moving-least-squares
approximations}, Comput. Math. Appl. \textbf{51} (2006), no.~8, 1223--1232,
doi:10.1016/j.camwa.2006.04.005.

\bibitem{Kreiss1972} H.-O.~Kreiss, \emph{Difference approximations for boundary and eigenvalue
problems for ordinary differential equations}, Math. Comp. \textbf{26} (1972), no.~119, 605--624, doi:10.1090/S0025-5718-1972-0373296-3.

\bibitem{DemkoMossSmith1984} S.~Demko, W.~F.~Moss, and P.~W.~Smith, \emph{Decay rates for inverses
of band matrices}, Math. Comp. \textbf{43} (1984), no.~168, 491--499, doi:10.1090/S0025-5718-1984-0758197-9.

\bibitem{HuChenHu2011} H.-Y.~Hu, J.-S.~Chen, and W.~Hu, \emph{Error analysis of collocation method
based on reproducing kernel approximation}, Numer. Methods Partial Differential Equations
\textbf{27} (2011), no.~3, 554--580, doi:10.1002/num.20539.

\bibitem{Collatz1960} L.~Collatz, \emph{The Numerical Treatment of Differential Equations}, 3rd ed.,
Grundlehren Math. Wiss., vol.~60, Springer, Berlin, 1960, doi:10.1007/978-3-642-88434-4.

\bibitem{Lele1992} S.~K. Lele, \emph{Compact finite difference schemes with spectral-like resolution},
J. Comput. Phys. \textbf{103} (1992), no.~1, 16--42, doi:10.1016/0021-9991(92)90324-R.

\bibitem{paper1} D.~Figueiras-Garcia, \emph{Exact reproduction of Hermite--Birkhoff data by
singular-weight moving least squares}, arXiv:2612.08061 [math.NA], 2026. Code:
\url{https://github.com/davidfgarcia/public-hermite-birkhoff}, release v0.2.3,
\url{https://doi.org/10.5281/zenodo.25168589}.



\bibitem{BialeckiFairweather2001}
B.~Bialecki and G.~Fairweather, \emph{Orthogonal spline collocation methods for
partial differential equations}, J. Comput. Appl. Math. \textbf{128} (2001),
no.~1--2, 55--82, doi:10.1016/S0377-0427(00)00509-4.

\bibitem{DouglasDupont1974}
J.~Douglas, Jr. and T.~Dupont, \emph{Collocation methods for parabolic equations in a
single space variable: based on $C^1$-piecewise-polynomial spaces}, Lecture Notes in
Mathematics, vol.~385, Springer-Verlag, Berlin, 1974, doi:10.1007/BFb0057337.


\bibitem{Kansa1990}
E.~J. Kansa, \emph{Multiquadrics---a scattered data approximation scheme with
applications to computational fluid-dynamics---II. Solutions to parabolic, hyperbolic
and elliptic partial differential equations}, Comput. Math. Appl. \textbf{19} (1990),
no.~8--9, 147--161, doi:10.1016/0898-1221(90)90271-K.

\bibitem{Fasshauer1997}
G.~E. Fasshauer, \emph{Solving partial differential equations by collocation with
radial basis functions}, Surface Fitting and Multiresolution Methods
(A.~Le~M\'ehaut\'e, C.~Rabut, and L.~L. Schumaker, eds.), Vanderbilt University Press,
Nashville, TN, 1997, pp.~131--138.

\bibitem{Schaback2007}
R.~Schaback, \emph{Convergence of unsymmetric kernel-based meshless collocation
methods}, SIAM J. Numer. Anal. \textbf{45} (2007), no.~1, 333--351,
doi:10.1137/050633366.

\bibitem{LingSchaback2008}
L.~Ling and R.~Schaback, \emph{Stable and convergent unsymmetric meshless collocation
methods}, SIAM J. Numer. Anal. \textbf{46} (2008), no.~3, 1097--1115,
doi:10.1137/06067300X.


\bibitem{Onate1996}
E.~O\~nate, S.~Idelsohn, O.~C. Zienkiewicz, and R.~L. Taylor, \emph{A finite point
method in computational mechanics. Applications to convective transport and fluid
flow}, Internat. J. Numer. Methods Engrg. \textbf{39} (1996), no.~22, 3839--3866,
doi:10.1002/(SICI)1097-0207(19961130)39:22\textless 3839::AID-NME27\textgreater 3.0.CO;2-R.

\bibitem{AtluriZhu1998}
S.~N. Atluri and T.~Zhu, \emph{A new meshless local Petrov--Galerkin (MLPG) approach in
computational mechanics}, Comput. Mech. \textbf{22} (1998), no.~2, 117--127,
doi:10.1007/s004660050346.


\bibitem{FornbergFlyer2015}
B.~Fornberg and N.~Flyer, \emph{Solving PDEs with radial basis functions}, Acta Numer.
\textbf{24} (2015), 215--258, doi:10.1017/S0962492914000130.

\bibitem{WrightFornberg2006} G.~B. Wright and B.~Fornberg, \emph{Scattered node compact finite
difference-type formulas generated from radial basis functions}, J. Comput. Phys. \textbf{212}
(2006), no.~1, 99--123, doi:10.1016/j.jcp.2005.05.030.

\bibitem{BelytschkoLuGu1994}
T.~Belytschko, Y.~Y. Lu, and L.~Gu, \emph{Element-free Galerkin methods}, Internat. J.
Numer. Methods Engrg. \textbf{37} (1994), no.~2, 229--256, doi:10.1002/nme.1620370205.

\bibitem{DolbowBelytschko1999} J.~Dolbow and T.~Belytschko, \emph{Numerical integration of the {G}alerkin
weak form in meshfree methods}, Comput. Mech. \textbf{23} (1999), no.~3, 219--230,
doi:10.1007/s004660050403.

\bibitem{ChenHillmanRuter2013}
J.-S. Chen, M.~Hillman, and M.~R\"uter, \emph{An arbitrary order variationally
consistent integration for Galerkin meshfree methods}, Internat. J. Numer. Methods
Engrg. \textbf{95} (2013), no.~5, 387--418, doi:10.1002/nme.4512.

\bibitem{Netuzhylov2006}
H.~Netuzhylov, \emph{Meshfree collocation solution of boundary value problems via interpolating
moving least squares}, Commun. Numer. Methods Eng. \textbf{22} (2006), no.~8, 893--899,
doi:10.1002/cnm.858.

\bibitem{Netuzhylov2008}
H.~Netuzhylov, \emph{Enforcement of boundary conditions in meshfree methods using interpolating
moving least squares}, Eng. Anal. Bound. Elem. \textbf{32} (2008), no.~6, 512--516,
doi:10.1016/j.enganabound.2007.10.010.

\bibitem{NetuzhylovThesis}
H.~Netuzhylov, \emph{A space-time meshfree collocation method for coupled problems on
irregularly-shaped domains}, Dr.-Ing. dissertation, Technische Universit\"at Braunschweig, 2008,
ISBN 978-3-00-026744-4, \url{http://www.digibib.tu-bs.de/?docid=00024422}.

\bibitem{Sonar2005} T.~Sonar, \emph{Difference operators from interpolating moving least squares
and their deviation from optimality}, ESAIM Math. Model. Numer. Anal. \textbf{39} (2005), no.~5,
883--908, doi:10.1051/m2an:2005039.

\bibitem{NetuzhylovSonarYomsatieankul2007} H.~Netuzhylov, T.~Sonar, and W.~Yomsatieankul,
\emph{Finite difference operators from moving least squares interpolation}, ESAIM Math. Model.
Numer. Anal. \textbf{41} (2007), no.~5, 959--974, doi:10.1051/m2an:2007042.

\bibitem{DellAccioDiTommasoFrancomano2024}
F.~Dell'Accio, F.~Di Tommaso, and E.~Francomano, \emph{Multinode {S}hepard method for
two-dimensional elliptic boundary problems on different shaped domains}, J. Comput. Appl.
Math. \textbf{448} (2024), 115896, doi:10.1016/j.cam.2024.115896.

\bibitem{BabuskaMelenk1997}
I.~Babu\v{s}ka and J.~M. Melenk, \emph{The partition of unity method}, Internat. J. Numer.
Methods Engrg. \textbf{40} (1997), no.~4, 727--758,
doi:10.1002/(SICI)1097-0207(19970228)40:4\textless727::AID-NME86\textgreater3.0.CO;2-N.
\bibitem{DellAccioDiTommasoSurvey}
F.~Dell'Accio and F.~Di Tommaso, \emph{Scattered data interpolation by {S}hepard's like methods:
classical results and recent advances}, Dolomites Res. Notes Approx. \textbf{9} (2016), Special
Issue, 32--44, doi:10.14658/pupj-drna-2016-Special\_Issue-5.
\bibitem{Farwig1986}
R.~Farwig, \emph{Rate of convergence of {S}hepard's global interpolation formula}, Math. Comp.
\textbf{46} (1986), no.~174, 577--590, doi:10.1090/S0025-5718-1986-0829627-0.


\bibitem{GKS1972}
B.~Gustafsson, H.-O. Kreiss, and A.~Sundstr\"om, \emph{Stability theory of difference
approximations for mixed initial boundary value problems. II}, Math. Comp. \textbf{26}
(1972), no.~119, 649--686, doi:10.1090/S0025-5718-1972-0341888-3.

\bibitem{BeamWarming1993} R.~M. Beam and R.~F. Warming, \emph{The asymptotic spectra of banded {T}oeplitz
and quasi-{T}oeplitz matrices}, SIAM J. Sci. Comput. \textbf{14} (1993), no.~4, 971--1006,
doi:10.1137/0914059.


\bibitem{AscherMattheijRussell1995}
U.~M. Ascher, R.~M.~M. Mattheij, and R.~D. Russell, \emph{Numerical solution of
boundary value problems for ordinary differential equations}, Classics in Applied
Mathematics, vol.~13, Society for Industrial and Applied Mathematics (SIAM),
Philadelphia, PA, 1995, reprint of the 1988 original (Prentice-Hall),
doi:10.1137/1.9781611971231.

\bibitem{MontardiniSangalliTamellini2017} M.~Montardini, G.~Sangalli, and L.~Tamellini,
\emph{Optimal-order isogeometric collocation at {G}alerkin superconvergent points}, Comput. Methods
Appl. Mech. Engrg. \textbf{316} (2017), 741--757, doi:10.1016/j.cma.2016.09.043.

\bibitem{AuricchioEtAl2010} F.~Auricchio, L.~Beir\~ao da Veiga, T.~J.~R. Hughes, A.~Reali, and
G.~Sangalli, \emph{Isogeometric collocation methods}, Math. Models Methods Appl. Sci. \textbf{20}
(2010), no.~11, 2075--2107, doi:10.1142/S0218202510004878.

\bibitem{Pereyra1967} V.~Pereyra, \emph{Iterated deferred corrections for nonlinear operator equations},
Numer. Math. \textbf{10} (1967), no.~4, 316--323, doi:10.1007/BF02162030.

\bibitem{Skeel1982} R.~D. Skeel, \emph{A theoretical framework for proving accuracy results for deferred
corrections}, SIAM J. Numer. Anal. \textbf{19} (1982), no.~1, 171--196, doi:10.1137/0719009.

\bibitem{LancasterSalkauskas1981}
P.~Lancaster and K.~\v{S}alkauskas, \emph{Surfaces generated by moving least squares methods}, Math. Comp. \textbf{37} (1981), no.~155, 141--158, doi:10.1090/S0025-5718-1981-0616367-1.

\bibitem{Levin1998}
D.~Levin, \emph{The approximation power of moving least-squares}, Math. Comp. \textbf{67} (1998), no.~224, 1517--1531, doi:10.1090/S0025-5718-98-00974-0.

\bibitem{MirzaeiSchabackDehghan2012}
D.~Mirzaei, R.~Schaback, and M.~Dehghan, \emph{On generalized moving least squares and diffuse derivatives}, IMA J. Numer. Anal. \textbf{32} (2012), no.~3, 983--1000, doi:10.1093/imanum/drr030.

\bibitem{swimlsbvps} D.~Figueiras-Garcia, \emph{public-swimls-bvps: SWIMLS collocation for boundary
value problems}, software and experiments, release arxiv-v1 (tagged at submission),
\url{https://github.com/davidfgarcia/public-swimls-bvps/tree/arxiv-v1},
\url{https://doi.org/10.5281/zenodo.25169593}.

\end{thebibliography}

\end{document}